\documentclass[11pt,reqno]{amsart}
\usepackage{amssymb,amsmath,amsfonts,amsthm,enumerate,stmaryrd,upgreek}
\usepackage{mathrsfs}
\usepackage{graphicx}

\usepackage[left=.75 in, right=.75 in,top=.75 in, bottom=.75 in]{geometry}
\usepackage{nameref,hyperref,cleveref}
\numberwithin{equation}{section}

\usepackage{color}
\usepackage{pgf, tikz, pgfplots}
\usetikzlibrary{arrows.meta}

\usepackage{array,booktabs,tabularx}
\newcolumntype{Y}{>{\raggedright\arraybackslash}X}

\providecommand{\abs}[1]{\left\vert#1\right\vert}
\providecommand{\norm}[1]{\left\Vert#1\right\Vert}

\providecommand{\br}[1]{\langle #1 \rangle}

\providecommand{\ip}[1]{\left(#1 \right)}

\def\nab{\nabla}
\def\p_t{\partial_t}
\def\hal{\frac{1}{2}}
\def\ep{\varepsilon}

\def\p{\partial}

\def\sg{\mathbb{D}}

\def\H1{{_0}H^1((-\ell,\ell))}

 \def\bcr{\begin{color}{red}}
\def\bcb{\begin{color}{blue}}
\def\bcc{\begin{color}{magenta}}
\def\ec{\end{color}}

\providecommand{\abs}[1]{\left\vert#1\right\vert}
\providecommand{\norm}[1]{\left\Vert#1\right\Vert}

\providecommand{\br}[1]{\langle #1 \rangle}

\def\hal{\frac{1}{2}}
\def\ep{\varepsilon}

\def\nab{\nabla}
\def\p_t{\partial_t}
\def\p{\partial}

\def\sg{\mathbb{D}}

\def\SH0{\mathcal{H}^0((-\ell,\ell))}

\newcommand{\m}{\mathrm}

\def\H{\mathcal{H}}

\def\L{\mathcal{L}}

\def\N{\mathbb{N}}

\def\R{\mathbb{R}}

\def\W{\mathcal{W}}

\def\st{\;\vert\;}

\def\XXint#1#2#3{{\setbox0=\hbox{$#1{#2#3}{\int}$ }
\vcenter{\hbox{$#2#3$ }}\kern-.6\wd0}}

\DeclareMathOperator{\tr}{tr}

\DeclareMathOperator{\diverge}{div}

\DeclareMathOperator{\ran}{ran}

\DeclareMathOperator{\Sec}{Sec}

\newtheorem{lem}{Lemma}[section]
\newtheorem{cor}[lem]{Corollary}
\newtheorem{prop}[lem]{Proposition}
\newtheorem{thm}[lem]{Theorem}
\newtheorem{remark}[lem]{Remark}

\newtheorem{dfn}[lem]{Definition}

\title[]{Anisotropic planetary fluids}

\author{Ian Tice}
\address{
Department of Mathematical Sciences\\
Carnegie Mellon University\\
Pittsburgh, PA 15213, USA
}
\email[I. Tice]{iantice@andrew.cmu.edu}
\thanks{I. Tice was supported by an NSF Grant (DMS \#2508400) and acknowledges the support of the Institut Henri Poincar\'e (UAR 839 CNRS-Sorbonne Universit\'e), and LabEx CARMIN (ANR-10-LABX-59-01).}



\begin{document}

\begin{abstract} 
We develop mathematical models of planetary fluids based on rational continuum
mechanics. To incorporate the direction-dependent viscosity effects observed in shallow
geophysical flows without relying on ad hoc modifications to the Navier-Stokes system,
we model the fluid as a material continuum with an effective local symmetry group given
by $O_n(3) = \{R \in O(3) \mid Rn = n \}$, the stabilizer of the planetary surface
normal $n$. We derive thermodynamically consistent anisotropic viscous stress tensors
and heat fluxes for both incompressible and compressible fluids, and we identify novel
viscosity mechanisms not present in the ad hoc modifications. We then use the resulting
anisotropic fluid models to formulate free boundary problems with shallow layers of
fluid lying above a rigid rotating planetary body, with shallowness measured by a
dimensionless parameter $\varepsilon >0$. To evaluate formal asymptotic limits as
$\varepsilon\to 0$, we pull the free boundary problems back to a fixed vector bundle
over an $\varepsilon$-independent domain. The limits split into three distinct regimes.
Regimes (I) and (II) yield geometric PDE systems governed by covariant differential
operators over the curved planetary surface: (I) an $O(1)$ gravity limit produces a
system in which the free surface does not contribute a hydrostatic bulk force, while
(II) an $O(\varepsilon^{-1})$ gravity limit over a gravitational equipotential restores
this bulk contribution. Regime (III) executes a localized expanding-geometry limit over
an effective geopotential surface, collapsing the geometric operators to recover a
generalized Euclidean primitive system with an $f$-plane Coriolis approximation. Across
all three limits, the free boundary formulation avoids the depth-integrated horizontal
constraints and nonlocal Lagrange multipliers inherent to rigid lid models.
\end{abstract}

\maketitle

\section{Introduction}

\subsection{Overview}

In this paper we study planetary fluids, by which we mean layers of fluid (both incompressible oceans and compressible atmospheres) evolving above the rigid surface of a planetary body. These flows are characterized by two prominent features.  The first is their shallowness: the ratio of the characteristic depth of the fluid to the planetary radius is small.  For Earth, this ratio is on the order of $10^{-3}$ for the atmosphere and $10^{-4}$ for the ocean. The second feature relates to viscosity: while viscous effects are known to play important roles in oceanic and atmospheric flows, the impact of the molecular viscosity of water or air is effectively negligible at planetary scales.  Instead, fluid dissipation is driven by macroscopic mixing generated by unresolved, small-scale fluid motions.  Because gravity stratifies the fluid and planetary rotation imposes strong vertical coherence, this macroscopic mixing is intensely directional, with horizontal momentum diffusing orders of magnitude faster than vertical momentum.

A common approach employed in the mathematical derivation of these models is to modify the Navier-Stokes system by prescribing an anisotropic viscous force with distinct horizontal and vertical viscosity coefficients, which are  viewed as phenomenological parameters.  With this directional viscosity established, an ansatz is introduced to rescale vertically, reformulating the shallow physical domain as an idealized, flat Euclidean space with a small aspect ratio. Provided the anisotropic viscosity coefficients are assumed to scale coherently with this aspect ratio, one can then execute a formal limit.  In this shallow-domain regime, the vertical momentum equation collapses to hydrostatic balance, yielding the primitive equations, a prominent system used to model the ocean and atmosphere in geophysical fluid dynamics (GFD).  As a consequence of their simplified structure, the primitive equations serve as a standard baseline for climate modeling \cite{griffies_04, washington_parkinson_05} as well as numerical weather prediction \cite{richardson_22, kalnay_03, vallis_2017}.  Over the past decades, this system has also attracted substantial attention in the PDE literature. Starting with the pioneering work of Lions, Temam, and Wang \cite{lions_temam_wang_92, lions_temam_wang_92b, lions_temam_wang_93_cma, lions_temam_wang_94_jmpa}, a large body of work has addressed the analytic structure of the equations and their mathematical derivation \cite{azerad_guillen_01, bresch_guillen_masmoudi_rodriguez_03,  cao_titi_07, ju_07, kukavica_ziane_07, hieber_kashiwabara_16, li_titi_19, tang_necasova_25}.

Despite their applied utility and interesting analytic structure, a fundamental mathematical tension lies at the heart of the primitive equations.  The classical rational mechanics approach to continuum modeling posits that fluids possess a full $O(3)$ material  symmetry group.   Subject to the axiom of material frame-indifference, this forces the fluid's viscous stress tensor to be isotropic, which is incompatible with the observed horizontal-vertical viscosity splitting.  By relying on the aforementioned ad hoc anisotropic modifications to bypass this, the standard derivations of the primitive equations lose contact with the axiomatic approach of rational mechanics.  This is not merely a philosophical defect; it creates immediate technical obstacles in formulating free boundary problems, which are natural since the interfaces separating the ocean, the atmosphere, and outer space are all free and evolve in time.   Without a stress tensor derived directly from a thermodynamic dissipation principle, one cannot rigorously formulate dynamic boundary conditions at the fluid's free surface, impose physically consistent bottom friction laws, or establish energy-dissipation identities that respect the second law of thermodynamics.

The primary objective of this paper is to work toward resolving this tension by establishing a theory of \emph{anisotropic planetary fluids} within the framework of rational continuum mechanics.  Rather than making ad hoc changes to existing isotropic models, we propose that a planetary fluid should be defined a priori as a distinct material continuum with an effective material symmetry group that is locally broken by the unit normal vector $n$ to the planetary surface.  That is, the local symmetry group is restricted to the stabilizer subgroup $O_n(3) = \{R \in O(3) \mid Rn = n\}$.   With these general, axiomatically derived equations of motion in hand, we then mirror the standard derivation procedure outlined above, executing a trio of shallow-domain limits under different geometric and scaling assumptions.  While the underlying geometry of the planetary surface is fixed, we impose different assumptions on it across the three regimes:  treating it purely geometrically, assuming it is a level-set for the gravitational potential, or assuming it is a level-set of the effective geopotential (the sum of gravitational and centrifugal potentials).

\subsection{A rational mechanics approach to anisotropic planetary fluids}

Local symmetry-breaking is a well-understood phenomenon in solid mechanics, where it is used to model materials possessing a preferred internal direction, such as crystals, fiber-reinforced composites, and electromagnetically-polarized media (see, for example, \cite{zheng_94,boehler_79,boehler_87,dorfmann_ogden_14}). In these settings, material anisotropy is handled rigorously by utilizing representation theorems for tensor-valued functions after introducing a structural tensor (such as $n$ or $n \otimes n$) to track the preferred direction in a frame-indifferent manner. By extending these invariant-theoretic techniques from elastic solids to the dissipative stress tensor of fluids, we can construct a thermodynamically consistent theory of viscous flow that respects the broken symmetry of the planetary environment.  This approach shares a philosophical lineage with the Ericksen-Leslie theory of nematic liquid crystals \cite{ericksen_60,leslie_66}, which models microstructural anisotropy via a local director field. However, unlike liquid crystals where the director is a dynamic variable subject to internal torques and an asymmetric stress tensor, the distinguished direction $n$ in a planetary fluid is an environmentally ``frozen'' macroscopic constraint, yielding a symmetric viscous stress.  It is important here to distinguish material frame-indifference from material symmetry.  Material frame-indifference remains fully intact: under an orthogonal change of observer $Q \in O(3)$, the distinguished direction transforms as $n \mapsto Qn$ and the viscous stress transforms covariantly as $V \mapsto QVQ^T$.  The group $O_n(3)$ instead describes the material symmetries that remain after the structural direction $n$ is held fixed.   We carry out this program systematically in Section \ref{sec_On3_symmetry} for both incompressible fluids, allowing for homogeneous and inhomogeneous density distributions, and compressible fluids, with and without thermodynamic coupling.

In any case, the equations of mass and momentum balance can be written as 
\begin{equation}
 \p_t \rho + \diverge(\rho u) =0 \text{ and } \rho(\p_t u + u \cdot \nab u) = -\nab P + \diverge V + f
\end{equation}
for $\rho$ the fluid density, $u$ its velocity, $P$ its pressure (the nature of which changes between the compressible and incompressible models), $f$ an applied bulk force, and $V$ the viscous stress tensor (which must be symmetric for the sake of angular momentum balance).  It is the precise form of $V$ that is determined by the principles of rational mechanics.  In the incompressible case it is given by 
\begin{equation}\label{intro_Vinc}
 V_{\m{inc}} =  \mu \mathring{\sg}_\tau u + \alpha \left( (\Pi \sg u n) \otimes n + n \otimes (\Pi \sg u n)\right)  - \frac{\beta}{2} (n \cdot \sg u n) \Pi + \beta ( n \cdot \sg u n  )  n\otimes n
\end{equation}
for 
\begin{equation}
 \Pi = I - n \otimes n, \; \sg u = \nab u + (\nab u)^T, \; \sg_\tau u = \Pi \sg u \Pi, \text{ and } \mathring{\sg}_\tau u = \sg_\tau u - \hal \tr(\sg_\tau u) \Pi,
\end{equation}
where $\mu, \alpha,\beta \ge 0$ are the incompressible viscosity coefficients.  With the understanding that $n$ defines the ``vertical'' direction, the coefficient $\mu$ damps purely horizontal trace-free shear, $\alpha$ damps transverse vertical shear, and $\beta$ damps purely vertical stretching.  Indeed, this is evident in examining the incompressible pointwise viscous dissipation rate
\begin{equation}
\hal  V_{\m{inc}} : \sg u = \frac{\mu}{2} \abs{\mathring{\sg}_\tau u}^2 + \alpha \abs{\Pi \sg u n}^2 + \frac{3\beta}{4} (n \cdot \sg u n)^2 \ge 0.
\end{equation}
In the compressible case the tensor is given by
\begin{multline}\label{intro_Vcomp}
 V_{\m{comp}} = \mu \mathring{\sg}_\tau u + \alpha \left((\Pi \sg u n) \otimes n + n \otimes (\Pi \sg u n)\right) \\
 + \left( \beta_\tau \tr(\sg_\tau u) + \gamma_\tau (n \cdot \sg u n) \right) \Pi + \left( \beta_n \tr(\sg_\tau u) + \gamma_n (n \cdot \sg u n) \right) n \otimes n
\end{multline}
where $\mu, \alpha, \beta_\tau, \gamma_\tau, \beta_n, \gamma_n$ are the six compressible viscosity coefficients. The coefficient $\mu$ damps purely horizontal trace-free shear and $\alpha$ damps transverse vertical shear, while the remaining parameters govern the bulk response: $\beta_\tau$ damps horizontal dilation, $\gamma_n$ damps vertical stretching, and $\gamma_\tau$ and $\beta_n$ act as cross-viscosities that couple horizontal and vertical expansion.  The compressible pointwise viscous dissipation rate is 
\begin{equation}
\hal  V_{\m{comp}} : \sg u = \frac{\mu}{2} \abs{\mathring{\sg}_\tau u}^2 + \alpha \abs{\Pi \sg u n}^2 + \frac{\beta_\tau}{2} (\tr(\sg_\tau u))^2 + \frac{(\gamma_\tau + \beta_n)}{2} (n \cdot \sg u n) \tr(\sg_\tau u) + \frac{\gamma_n}{2} (n \cdot \sg u n)^2 \ge 0,
\end{equation}
provided we assume the thermodynamic consistency conditions $\mu, \alpha, \beta_\tau, \gamma_n \ge 0$ and that $4\beta_\tau \gamma_n \ge (\gamma_\tau + \beta_n)^2$.

The utility of the $O_n(3)$ framework extends beyond producing distinct horizontal and vertical viscosity coefficients.  First, the invariant-theoretic derivation gives the complete list of linear viscous mechanisms compatible with the prescribed material symmetry, rather than selecting particular force terms at the level of the momentum equations.  This prevents the omission of admissible couplings such as the vertical stretching viscosity in the incompressible stress and the horizontal-vertical cross viscosities in the compressible stress.   Second, because the constitutive tensors are expressed intrinsically in terms of $n$ and $\Pi=I-n\otimes n$, their defining formulas remain meaningful even when $n$ varies in space.  Third, the pointwise dissipation inequality reduces thermodynamic admissibility to explicit algebraic conditions on the viscosity coefficients.  Fourth, specifying the constitutive stress rather than only its divergence simultaneously determines the viscous force in the bulk, the traction at a free or rigid boundary, and the corresponding contribution to the energy-dissipation-power balance.  

To make some of these consequences explicit at the level of the momentum equations, we now compute the divergences of the stresses in the simplest flat configuration. We do this in the simplest case of constant $n = e_3$, introducing the corresponding differential operators  $\nab_\tau = \Pi\nab$, $\diverge_\tau = \diverge(\Pi \cdot)$, and 
$\Delta_\tau = \diverge_\tau \nab_\tau$.  For an incompressible velocity field $u$, decomposing  $u = u_\tau + u_3 e_3$ for $u_\tau = \Pi u$ yields
\begin{equation}
\diverge V_{\m{inc}} =  \mu \Delta_\tau u_\tau + \alpha \p_3^2 u_\tau + (\alpha-\beta) \nab_\tau \p_3 u_3 
+ \left[\alpha \Delta_\tau u_3  + (2\beta - \alpha)\p_3^2 u_3 \right]  e_3
\end{equation}
and 
\begin{multline}
\diverge V_{\m{comp}} =  \mu \Delta_\tau u_\tau + \alpha \p_3^2 u_\tau + 2\beta_\tau \nab_\tau (\diverge_\tau u_\tau) + (\alpha + 2\gamma_\tau) \nab_\tau \p_3 u_3  \\
+ \left[ \alpha \Delta_\tau u_3  + 2\gamma_n \p_3^2 u_3  + (\alpha + 2\beta_n) \p_3 (\diverge_\tau u_\tau) \right] e_3.
\end{multline}
Note here that the terms in brackets give the vertical components and the terms outside give the horizontal components. This structural difference demonstrates that these anisotropic tensors can indeed give rise to viscous forces that act with different strengths in the horizontal and vertical directions.  It is worth emphasizing that in the literature (see, for instance, \cite{azerad_guillen_01,bresch_guillen_masmoudi_rodriguez_03,ersoy_ngom_sy_11,li_titi_19,tang_necasova_25}) the primitive equations have typically been derived by assuming the ad hoc viscous force anisotropy $\mu_\tau \Delta_\tau u + \mu_n \p_3^2 u$ in the momentum balance equation of the Navier-Stokes system, but the viscous forces derived from the anisotropic rational mechanics approach do not support an expression of this form except in the isotropic case.  Additionally, the ad hoc approach is not properly $O_n(3)$-equivariant (i.e. arising from an $O_n(3)$-equivariant stress tensor) and only introduces two distinct viscosity coefficients, which fails to identify four viscous mechanisms in the compressible case and one in the incompressible case.  Moreover, the rational mechanics approach naturally handles the case of non-constant $n$.

To the best of our knowledge, this unified rational mechanics derivation of incompressible and compressible planetary fluid models with effective material symmetry $O_n(3)$ has not previously appeared in the literature. There are, however, several related constitutive models in the geophysical literature.  Wajsowicz \cite{wajsowicz_93} derived an anisotropic incompressible stress tensor equivalent to \eqref{intro_Vinc}, up to normalization, using tensor representations from anisotropic elasticity. Smith and McWilliams \cite{smith_mcwilliams_03} constructed horizontal viscosity tensors using a structural tensor associated with a spatially varying preferred horizontal direction. Becker \cite{becker_01} developed a symmetric horizontal diffusion stress within an atmospheric primitive-equation model and examined its angular momentum and energy balances.

\subsection{The hierarchy of asymptotic regimes}

With the anisotropic Navier-Stokes systems in hand, we next turn to the task of deriving effective equations in the shallow limit, which we quantify with a dimensionless shallowness parameter $0<\ep \ll 1$. We emphasize two crucial points before beginning the discussion of the limits.  First, our goal is to derive \emph{formal limits} for the purposes of identifying the effective equations of motion. In this paper we entirely ignore the more challenging mathematical question of rigorously justifying the validity of these limits for solutions in particular function spaces.  Second, sending $\ep \to 0$ does not produce a single monolithic primitive system.  Instead, the formal limit bifurcates into distinct asymptotic regimes, dictated  by the underlying geometry of the fluid domain and the asymptotic scaling of the ambient gravitational and centrifugal potentials relative to $\ep$.  These are summarized in Table \ref{tab:regime_hierarchy}.  In what follows we will describe the hierarchy of limiting systems separately.  For the sake of brevity, we will mostly focus our attention here on the limiting equations in the incompressible case with homogeneous density; references to the location in the paper of the corresponding compressible and inhomogeneous incompressible cases will be stated clearly.

\begin{table}[htbp]
\centering
\caption{Hierarchy of shallow domain limits.}
\label{tab:regime_hierarchy}
\scriptsize
\renewcommand{\arraystretch}{1.35}
\begin{tabularx}{\textwidth}{@{}lYYYY@{}}
\toprule
Limit
& Geometry and scaling
& Level-set hypothesis
& Limiting mechanics
& Free surface and stationary state
\\
\midrule
Regime I
& $\mathcal B^\ep=\mathcal B$ and $\varphi_{\mathcal B}^\ep=O(1)$
& None required to take the limit.
& Covariant operators on curved $\Gamma_\Sigma[\eta]$; vertical momentum collapses without gravity; free surface does not contribute hydrostatic force.

& $\eta$ coupling is purely geometric.  A stationary state exists only when $\Sigma$ is an effective geopotential level set, with $\eta$ arbitrary.
\\
Regime II
& $\mathcal B^\ep=\mathcal B$ and  $\varphi_{\mathcal B}^\ep  =\ep^{-1}\varphi_{\mathcal B}^0$
& $\Sigma$ is a level set of   $\varphi_{\mathcal B}^0$.
& Covariant operators on curved $\Gamma_\Sigma[\eta]$; vertical momentum yields hydrostatic balance via spatially varying gravity; free surface does contribute hydrostatic force.
& $\eta$ is fully coupled. At equilibrium  $\eta=(C-\varphi_A^0)/\m{g}_{\mathcal B}^0$.
\\
Regime III
& $\mathcal B^\ep=\ep^{-1}\mathcal B$ and $\Phi^\ep(x)=\ep^{-2}\Phi(\ep x)$
& $\Sigma$ is a level set of $\Phi=\varphi_{\mathcal B}+\varphi_A$.
& Euclidean operators on flat $\mathcal T^0_{m_0}[\eta]$; vertical momentum yields hydrostatic balance via constant effective gravity; rotation reduces to the $f$-plane approximation.
& $\eta$ is fully coupled. At equilibrium $\eta$ is constant.
\\
\bottomrule
\end{tabularx}
\end{table}

\subsubsection{The flat slab: anisotropic testing ground}
In Section \ref{sec_flat_geometry} we carry out the $\ep \to 0$ program in the simplest configuration: a shallow layer of fluid lying above a flat plane with upper free boundary given as the graph of a function $\ep \eta$.  

In this case the constant vector $n=e_3$ defines the vertical direction.  We assume that the vertical velocity component scales like $\ep$ and, in the incompressible problem, that
\begin{equation}
 \mu=\mu_0,  \alpha = \ep^2\alpha_0,  \beta = \beta_0, \text{ and }
 g = \ep^{-1}g_0. 
\end{equation}
The corresponding compressible scalings are recorded in \eqref{NS_comp_flat_visc_scaling}.  It is then relatively straightforward to rescale by $\ep^{-1}$ in the vertical variable and formally send $\ep \to 0$ in both the incompressible and compressible cases.  This yields versions of the primitive equations (see \eqref{NS_inc_flat_Limit} for the incompressible case and \eqref{NS_comp_flat_Limit} for the compressible case) in which the vertical momentum equation collapses and leaves horizontal momentum balance.  For example, in the incompressible case with homogeneous density and no non-gravitational forces, we can ultimately eliminate the pressure entirely and reduce the bulk system to (writing  $u = u_\tau + u_n n$ and  $\p_n = n \cdot \nab$):
\begin{equation}\label{intro_sys_flat}
    \begin{cases}
    \diverge_\tau u_\tau + \p_n u_n = 0   \\ 
    \rho ( \p_t u_\tau + u_\tau \cdot \nab_\tau u_\tau + u_n \p_n u_\tau ) + \rho g_0 \nab_\tau \eta    - \mu_0 \Delta_\tau u_\tau - \alpha_0 \p_n^2 u_\tau + 3\beta_0 \nab_\tau \p_n u_n = 0 
    \end{cases}
\end{equation}
where  the free surface function $\eta$ couples to $u$ via the kinematic equation
\begin{equation}\label{intro_sys_flat_kinematic}
\p_t \eta + u_\tau\vert_{x_n = \eta} \cdot \nab_\tau \eta = u_n\vert_{x_n = \eta}.
\end{equation}
Note that the vertical velocity $u_n$ can also be eliminated by integrating the first equation in \eqref{intro_sys_flat} and using boundary conditions, which then leaves a coupled integro-differential system for $\eta$ and $u_\tau$.  We have chosen to retain $u_n$ here (and in the rest of the introduction) to preserve the simpler differential notation. 

We emphasize two crucial differences between this primitive system and the standard one (e.g. \cite{azerad_guillen_01, lions_temam_wang_92}). First, the $\beta_0$ viscosity force survives in the limit and induces a viscous term that damps vertical expansion, or equivalently (due to the incompressibility condition $\p_n u_n = -\diverge_\tau u_\tau$) horizontal compression. In the horizontal momentum equation, this manifests precisely as $-3\beta_0 \nab_\tau (\diverge_\tau u_\tau)$, which acts as an effective 2D bulk viscosity damping horizontal velocity divergence.  While this mechanism is absent in classical analytical derivations of the primitive equations, it has appeared already in the computational literature under the monikers ``divergence damping'' or ``acoustic filtering,'' where it was introduced as an ad hoc modification of the horizontal momentum equations to suppress high-frequency gravity waves and numerical noise (see, for example, \cite{jablonowski_williamson_11, skamarock_klemp_92}). Thus, the rational mechanics route demonstrates that what is frequently treated as an artificial numerical filter is, in fact, a rigorous dissipation mechanism provided by the broken $O_n(3)$ material symmetry.  Second, the free surface formulation eliminates the pressure, which in the rigid lid formulation survives as a Lagrange multiplier, and instead leads to a coupling between $u_\tau$ and $\eta$ akin to what one sees in the viscous Saint Venant system (see, for instance, \cite{bresch_09}). We note that such a coupling has appeared before in the 2D inviscid version of the primitive equations \cite{ikz_2012}, which sidesteps the technical problem of handling the viscous stress tensor in the boundary conditions by neglecting viscosity.   A coupling of this form can also be found in the viscous equations studied in \cite{li_liang_2022}, where the ad hoc viscosity splitting is enforced in the stress tensor, at the expense of breaking both symmetry and $O(3)$-equivariance.

\subsubsection{Planetary bodies and Regime I: the purely geometric limit}
\begin{figure}[ht]
    \centering
    \begin{tikzpicture}[scale=1.2]
        \def\Rx{3.5}  
        \def\Ry{2.5}  
        \def\fluid{0.25} 
        
        \shade[ball color=gray!40] (0,0) ellipse ({\Rx} and {\Ry});
        \draw[thick, darkgray] (0,0) ellipse ({\Rx} and {\Ry});
        
        \draw[thick, dashed, darkgray] (\Rx,0) arc (0:180:{\Rx} and 0.5);
        \draw[thick, darkgray] (-\Rx,0) arc (180:360:{\Rx} and 0.5);
        
        \filldraw[cyan!30, draw=blue, thick, fill opacity=0.4] 
            plot[domain=0:360, samples=120, smooth cycle] 
            ({(\Rx + \fluid + 0.06*sin(8*\x))*cos(\x)}, {(\Ry + \fluid + 0.06*cos(10*\x))*sin(\x)});
        
        \draw[blue, dashed, opacity=0.5] 
            plot[domain=0:180, samples=80, smooth] 
            ({(\Rx + \fluid)*cos(\x)}, {0.6*sin(\x) + 0.03*sin(\x)*sin(12*\x)});
        \draw[blue, opacity=0.5] 
            plot[domain=180:360, samples=80, smooth] 
            ({(\Rx + \fluid)*cos(\x)}, {0.6*sin(\x) + 0.03*sin(\x)*sin(12*\x)});

        \filldraw[black] (0,0) circle (1.5pt) node[below right] {$0$};

        \draw[thick, dashed] (0,-\Ry-1) -- (0,-\Ry);
        \draw[->, thick] (0,\Ry) -- (0,\Ry+1.8) node[right] {$\omega$};
        
        \draw[->, thick, >=stealth] (-0.6, \Ry+1.0) arc (180:360:0.6 and 0.2);
        
        \node at (-1.5, -1) {\Large $\mathcal{B}$};
        
        \coordinate (SigmaPt) at ({( \Rx ) * cos(45)}, {( \Ry ) * sin(45)});
        \draw[<-] (SigmaPt) -- ++(1.5, 0.8) node[right] {$\Sigma$};
        \filldraw[black] (SigmaPt) circle (1pt);
        
        \coordinate (FluidPt) at ({(\Rx + \fluid + 0.06*sin(8*20))*cos(20)}, {(\Ry + \fluid + 0.06*cos(10*20))*sin(20)});
        \draw[<-, blue, thick] (FluidPt) -- ++(1.8, 0.4) node[right, text=blue] {$\Sigma[\ep \eta]$};
        \filldraw[blue] (FluidPt) circle (1pt);

        
        \coordinate (Parcel) at ({(\Rx + \fluid/2)*cos(150)}, {(\Ry + \fluid/2)*sin(150)});
        \filldraw[black] (Parcel) circle (1.5pt);
        
        \draw[->, thick, green!50!black] (Parcel) -- ++(0.7, 1.0) node[above right, inner sep=2pt] {$u$};
        
        \draw[->, thick, orange] (Parcel) -- ++(-1.6, 0) node[left] {$-\rho \nab \varphi_A$};
        
        \draw[->, thick, violet] (Parcel) -- ++(-0.6, -0.6) node[below left] {$-2\rho \omega \times u$};

        \coordinate (GravityParcel) at ({(\Rx + \fluid/2)*cos(70)}, {(\Ry + \fluid/2)*sin(70)});
        \filldraw[black] (GravityParcel) circle (1.5pt);
        
        \draw[->, thick, red!80!black] (GravityParcel) -- ++({-1.3*cos(70)}, {-1.3*sin(70)}) 
            node[right, inner sep=3pt] {$-\rho \nab \varphi_{\mathcal{B}}$};
        
    \end{tikzpicture}
    \caption{The stationary planetary body $\mathcal{B}$ in the co-rotating coordinates with a shallow layer of planetary fluid above its surface $\Sigma$, bounded above by the graphical surface $\Sigma[\ep \eta]$.  The rotation vector $\omega$ is plotted to indicate the rotation in the rotating coordinates.  Rotation manifests in the co-rotating coordinates as the Coriolis force and centrifugal force, which are plotted as the purple (with the velocity in green) and orange vectors, respectively.  The gravitational force is shown in red.}
    \label{fig:intro_corotating_planet}
\end{figure}
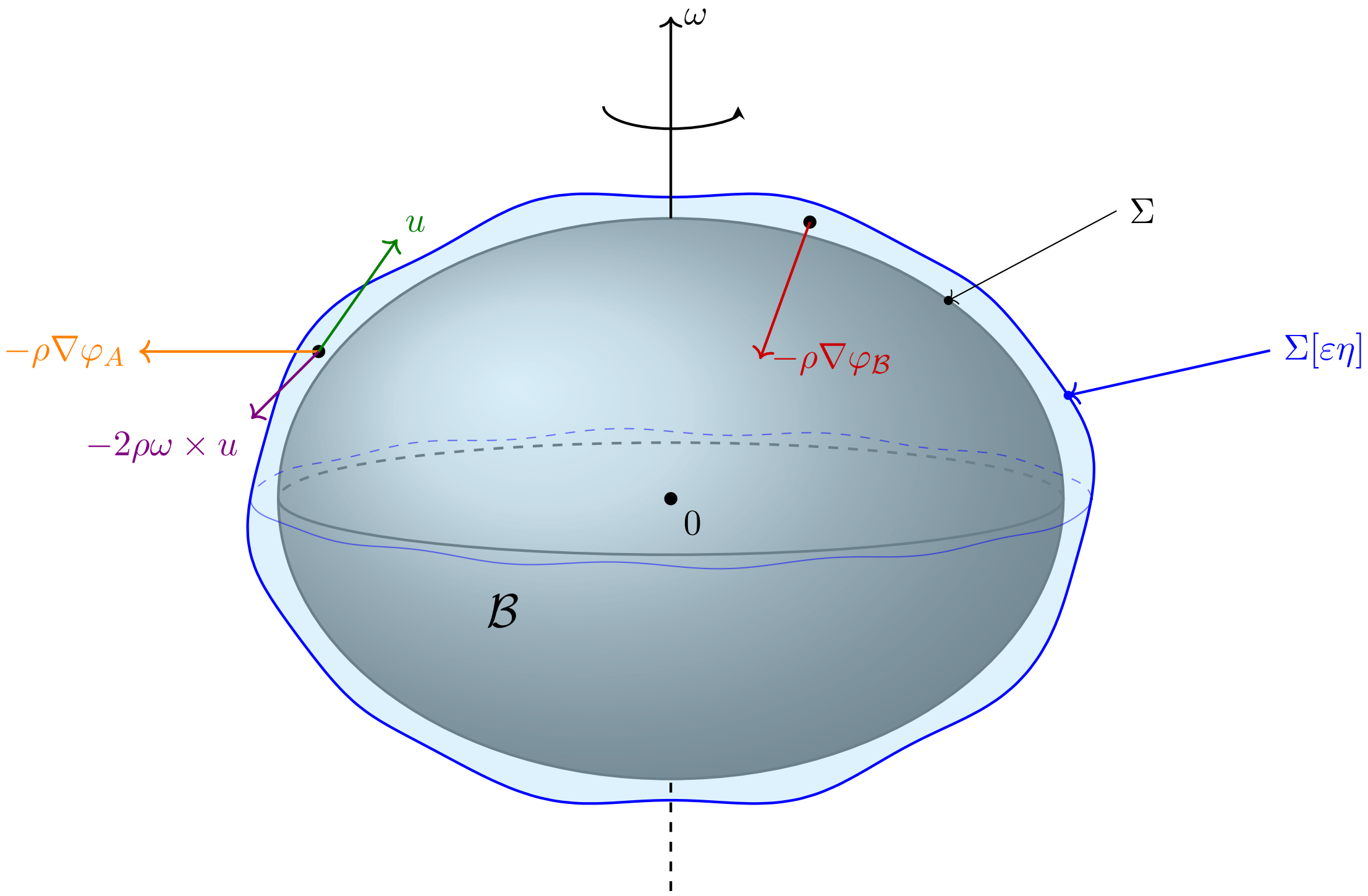

While the flat slab fluid model of Section \ref{sec_flat_geometry} cleanly demonstrates the role of geometry-induced anisotropy, it fails to capture more delicate effects such as curvature of the planetary surface, rigid rotation of the planet, and spatially varying geopotentials and preferred direction vectors that one might want to include in a more robust model of a planetary fluid.  We begin the development of a hierarchy of such  models in Section \ref{sec_planetary_fluid} by describing the kinematics of a compact planetary body $\mathcal{B} \subset \R^3$ with compact, simply connected surface $\Sigma = \p \mathcal{B}$, rotating about its center of mass.  It is convenient to describe this rotation with an antisymmetric matrix $A \in \R^{3\times 3}_{\m{asym}}$ satisfying $Ax = \omega \times x$ for the planetary angular velocity $\omega$, and this induces a centrifugal potential $\varphi_A(x) = -\hal \abs{Ax}^2$.  We also introduce the gravitational potential induced by a density distribution on $\mathcal{B}$, which is denoted $\varphi_{\mathcal{B}}$.  The normal to the planet's surface, $\nu_\Sigma$ (extended into a tubular neighborhood of the surface), is assumed to define the distinguished direction breaking the effective symmetry of the planetary fluid, and we record the resulting anisotropic Navier-Stokes system in a co-rotating coordinate system (i.e. a coordinate system in which $\mathcal{B}$ is at rest) in \eqref{NS_inc_corotating} for incompressible fluids and \eqref{NS_comp_corotating} for compressible ones.  In the co-rotating coordinates the rotation gives rise to both a Coriolis force $-2\rho A u$ and a centrifugal force $-\rho \nab \varphi_A$.  See Figure \ref{fig:intro_corotating_planet} for a graphical depiction of the co-rotating coordinate system.

In order to take a shallow-domain limit of these co-rotating equations, it is convenient to reformulate the problem in a rescaled ``cylindrical'' coordinate system that parameterizes a tubular neighborhood of $\Sigma$, which we assume contains the entire shallow fluid layer for $\ep$ small enough. More precisely, we define the cylindrical domain  $\Gamma_\Sigma[\eta] = \{ (m,z) \st m \in \Sigma \text{ and } 0 < z < \eta(m,t) \}$, where $\eta$ describes the unscaled free surface. This domain is mapped into the physical tubular neighborhood via the  diffeomorphism $\m{N}_\ep(m,z) = m + \ep z \nu_\Sigma(m)$. Pulling back with this diffeomorphism, the $O(\ep)$ physical fluid depth is stretched to $O(1)$, introducing a singular $\ep^{-1}$ scaling in the ``vertical'' derivatives. In anticipation of sending $\ep \to 0$, we reformulate the co-rotating anisotropic Navier-Stokes systems as equations in an $\ep$-independent vector bundle over $\Gamma_\Sigma[\eta]$, namely $E = E^\tau \oplus E^n$, with $E^n$ corresponding to the ``vertical'' subbundle relative to $n$ and $E^\tau$ corresponding to the ``horizontal''  (see Proposition \ref{bundle_identification} for details).  While the bundle $E$ is fixed, we have to define a family of $\ep$-dependent differential operators on it in order to properly reformulate the equations.  This culminates in the $\ep$-rescaled systems of equations \eqref{NS_inc_uni} in the incompressible case and \eqref{NS_comp_uni} in the compressible case. These systems are admittedly unwieldy, but this precise, structurally verbose description is necessary to properly execute the shallow limit.

In Section \ref{sec_regime_I} we study the first regime of our hierarchy, which is characterized by a pure shallow-domain limit in which the planetary body $\mathcal{B}$, its mass density and the resulting gravitational potential $\varphi_{\mathcal{B}}$, and its rotation rate are independent of $\ep$. However, we must rescale the vertical velocity and viscosity coefficients exactly as in the flat slab case.  In the limit as $\ep \to 0$, the effective geopotential $\varphi_{\mathcal{B}} + \varphi_A$ remains $O(1)$ and fails to balance the $O(\ep^{-1})$ vertical gradients in the vertical momentum equation, which collapses to $\p_n p - 2\beta_0 \p_n^2 u_n = 0$ in the incompressible case.  Just as in the flat configuration, applying the normal stress boundary condition allows us to eliminate the pressure, leading to the following system in $E$ for an incompressible fluid with homogeneous density  and no external mechanical forcing: 
\begin{equation}\label{intro_sys_regime_I} 
    \begin{cases}
    \diverge_\tau u_\tau + \p_n u_n = 0   \\ 
    \rho ( \p_t u_\tau + (D_\tau u_\tau) u_\tau + u_n \p_n u_\tau + 2P_{E^\tau}(Au_\tau) \big) + \rho \nab_\tau (\varphi^0_{\mathcal{B}} + \varphi^0_A) \\
    \hspace{4em} - \mu_0 \diverge_\tau ( \mathring{\sg}_\tau u_\tau ) - \alpha_0 \p_n^2 u_\tau + 3\beta_0 \nab_\tau \p_n u_n = 0,
    \end{cases}
\end{equation}
where $P_{E^\tau}$ denotes orthogonal projection onto $E^\tau$,  $\varphi^0_{\mathcal{B}}$ and $\varphi^0_A$ denote the potentials restricted to $\Sigma$, and $D_\tau$ is the horizontal covariant derivative. The free surface function $\eta$ still couples to the velocity via the usual kinematic equation
\begin{equation}\label{intro_sys_regime_I_kinetic} 
    \p_t \eta + g_E(u_\tau\vert_{z = \eta}, \nab_\tau \eta) = u_n\vert_{z = \eta}.
\end{equation}
The fully detailed version of \eqref{intro_sys_regime_I} can be found in \eqref{NS_inc_limit_REGIME_I}, and its compressible analog is in \eqref{NS_comp_limit_REGIME_I}.

Comparing \eqref{intro_sys_regime_I} to the flat slab limit \eqref{intro_sys_flat}  reveals a key structural difference: the free surface $\eta$ does not explicitly appear in the horizontal momentum equation.  This relegates $\eta$ to a purely geometric role, coupling to  $u_\tau$ through the determination of the domain and the kinematic and boundary equations.  The vertical velocity $u_n$ may be eliminated from the system by solving for it in terms of $u_\tau$ and $\eta$ via the incompressibility condition.    We prove at the end of Section \ref{sec_regime_I} that the  limiting equations of Regime I only admit stationary solutions when $\Sigma$ is a level-set of the effective geopotential, in which case the velocity is trivial and the free surface is arbitrary.  This arbitrariness is a principal feature of the purely geometric regime: the $O(1)$ gravitational field is simply too weak to constrain the fluid geometry.  To recover the fully coupled surface wave dynamics expected in realistic planetary models, we are thus led to pursue the strong gravity scalings of the subsequent regimes.

\subsubsection{Regime II: large gravity and hydrostatic free surface coupling}

In Section \ref{sec_regime_II}  we study the second regime of our hierarchy, which is characterized by the same $\ep$-independent planetary geometry and rotation assumptions as in Regime I, but enforces a large gravitational field.  This promotion of gravity from $O(1)$ strength to $O(\ep^{-1})$ is achieved by assuming that $G \rho_{\mathcal{B}}$ scales like $\ep^{-1}$, where $G$ is the gravitational constant and $\rho_{\mathcal{B}}$ is the planetary mass density.  The resulting gravitational potential then scales like $\varphi_{\mathcal{B}}^\ep = \ep^{-1} \varphi_{\mathcal{B}}^0$, which allows a gravitational term to survive in the limit of the vertical momentum equation.  However, in order to prevent gravity from generating an $O(\ep^{-1})$ contribution to the horizontal momentum equations, we are forced to impose a nontrivial constraint on the planet: we must assume that $\Sigma$ is a level-set of the gravitational potential so that $\nab_\tau \varphi^\ep_{\mathcal{B}}$ vanishes.  This assumption is not vacuous: for example, it is satisfied when $\mathcal{B}$ is a ball with constant mass density.  
Hopf's lemma then implies that the local effective gravity $\m{g}_{\mathcal{B}}^0 = \p_n \varphi_{\mathcal{B}}^0$ is strictly positive  on $\Sigma$, though it may vary spatially on $\Sigma$.  Crucially, this means that the distinguished direction field $\nu_\Sigma$ is everywhere parallel to the leading contribution to the gravitational force.  

Under these assumptions and the same viscosity scalings as before, we can take a coherent limit as $\ep \to 0$.  The limits are recorded for the incompressible problem in \eqref{NS_inc_limit_REGIME_II} and for the compressible problem in \eqref{NS_comp_limit_REGIME_II}.  In Regime II the vertical momentum equation collapses to $\p_n p + \rho \m{g}_{\mathcal{B}}^0 - 2\beta_0 \p_n^2 u_n = 0$ in the incompressible case.  Once more, we can use this and boundary conditions to eliminate the pressure; in the incompressible and homogeneous case without external forcing, this yields the following system in the bundle $E$:  
\begin{equation}\label{intro_sys_regime_II} 
    \begin{cases}
    \diverge_\tau u_\tau + \p_n u_n = 0   \\ 
    \rho ( \p_t u_\tau + (D_\tau u_\tau) u_\tau + u_n \p_n u_\tau + 2P_{E^\tau}(Au_\tau) ) + \rho \nab_\tau (\m{g}^0_{\mathcal{B}}\eta + \varphi^0_A) \\
    \hspace{4em} - \mu_0 \diverge_\tau ( \mathring{\sg}_\tau u_\tau ) - \alpha_0 \p_n^2 u_\tau + 3\beta_0 \nab_\tau \p_n u_n = 0,
    \end{cases}
\end{equation}
coupled to the kinematic equation \eqref{intro_sys_regime_I_kinetic}.

Comparing \eqref{intro_sys_regime_II} to \eqref{intro_sys_regime_I} highlights a crucial  shift in the dynamics of Regime II: the term $\rho \nab_\tau (\m{g}^0_{\mathcal{B}} \eta)$ in the horizontal momentum equation induces a robust coupling between $u_\tau$ and $\eta$.  This stronger coupling also resolves the arbitrary stationary geometry issue pointed out in Regime I.  Indeed, as we prove at the end of Section \ref{sec_regime_II}, the stationary solutions in Regime II are characterized by trivial velocity but a free surface determined by gravity and rotation via 
\begin{equation}
 \eta(m) = \frac{C + \hal \abs{A m}^2 }{\m{g}_{\mathcal{B}}^0(m)}  
\end{equation}
for a constant $C \in \R$ that can be computed via the fluid volume.  For instance, in the canonical example in which  $\Sigma$ is a sphere and $g^0_\mathcal{B}$ is constant, this corresponds to a classic equatorial bulge with the maximal fluid depth occurring at points farthest from the axis of rotation.  We conclude Section \ref{sec_regime_II} by proving that in the compressible case the stationary density profiles are similarly determined by gravity and rotation, but with a vertical stratification induced above any point $m \in \Sigma$.

\subsubsection{Regime III: expanding geometry and the $f$-plane approximation}

\begin{figure}[ht]
    \centering
    \begin{tikzpicture}[scale=0.95]

        \tikzset{
            declare function={
                wave(\t) = 0.18*sin(12*\t) + 0.08*sin(24*\t);
                slabwave(\x) = wave(-7.5 * \x);
            }
        }

        \def\Rx{8.5}
        \def\Ry{6.0}
        \def\ang{45} 
        
        \coordinate (C) at (0,0);
        \pgfmathsetmacro{\Nang}{atan2(\Rx*sin(\ang), \Ry*cos(\ang))}

        \fill[gray!15] (C) -- (\Rx, 0) arc (0:90:\Rx\space and \Ry) -- cycle;
        \draw[line width=1.2pt, darkgray] (\Rx, 0) arc (0:90:\Rx\space and \Ry);
        
        \draw[line width=1.5pt, darkgray] (C) -- (\Rx+1.5, 0) node[right] {Equatorial plane};
        \draw[line width=1.5pt, darkgray] (C) -- (0, \Ry+1.5);
        
        \filldraw[black] (C) circle (2pt) node[below left] {$0$};

        \draw[->, thick, blue] (0, \Ry+1.5) -- (0, \Ry+3.0) node[right] {$\omega$};

        \node[darkgray] at (3.5, 2.5) {\Large $\mathcal{B}^\ep$};
        
        \node[darkgray, right] at ({0.2}, {\Ry - 0.4}) {\large $\Sigma^\ep$};

        \def\fluid{1.0}
        
        \fill[cyan!20, opacity=0.6] 
            (\Rx, 0) arc (0:90:\Rx\space and \Ry) -- 
            (0, \Ry+\fluid) --
            plot[domain=90:0, samples=150, smooth] 
            ({(\Rx + \fluid + wave(\x-\ang)) * cos(\x)}, {(\Ry + \fluid + wave(\x-\ang)) * sin(\x)}) -- 
            (\Rx+\fluid, 0) -- cycle;
            
        \draw[blue!70, thick] plot[domain=0:90, samples=150, smooth] 
            ({(\Rx + \fluid + wave(\x-\ang)) * cos(\x)}, {(\Ry + \fluid + wave(\x-\ang)) * sin(\x)}) ;
            
        
        \foreach \a in {25, 35, 55, 65} {
            \pgfmathsetmacro{\na}{atan2(\Rx*sin(\a), \Ry*cos(\a))}
            \coordinate (P) at (\a:\Rx\space and \Ry);
            \draw[dashed, gray, thick] (P) -- ++(\na:\fluid+0.8);
        }

        \coordinate (m0) at (\ang:\Rx\space and \Ry);
        \filldraw[black] (m0) circle (2pt) node[below left] {$\ep^{-1} m_0$};

        \begin{scope}[shift={(m0)}, rotate=\Nang-90]
            \def\W{3.2}
            \def\H{1.4} 
            
            \draw[line width=1.5pt, violet] (-\W, 0) -- (\W, 0);
            
            \fill[violet!20, opacity=0.7] (-\W, 0) -- (\W, 0) -- (\W, \H) -- 
                plot[domain=\W:-\W, samples=100, smooth] (\x, {\H + slabwave(\x)}) -- cycle;
                
            \draw[thick, violet] plot[domain=-\W:\W, samples=100, smooth] (\x, {\H + slabwave(\x)}) ;
            
            \foreach \x in {-2.5, -1.5, -0.5, 0.5, 1.5, 2.5} {
                \draw[dotted, violet!80!black, thick] (\x, 0) -- (\x, \H+0.5);
            }
            
            \draw[->, line width=1.5pt, orange] (0,0) -- (0, \H+1.1) node[above] {$n = \nu_{\Sigma}(m_0)$};
            
            \node[violet!80!black] at (2.2, \H/2) {\Large $\mathcal{T}^0_{m_0}[\eta]$};
            
            \coordinate (SlabP1) at (-1.5, {\H + slabwave(-1.5)});
            \coordinate (SlabP2) at (1.5, {\H + slabwave(1.5)});
            \filldraw[violet!80!black] (SlabP1) circle (1.5pt) ;
            \filldraw[violet!80!black] (SlabP2) circle (1.5pt);
        \end{scope}

        \pgfmathsetmacro{\angA}{\ang - 7.5*(-1.5)} 
        \pgfmathsetmacro{\angB}{\ang - 7.5*(1.5)}  
        
        \coordinate (PhysP1) at ({(\Rx + \fluid + wave(\angA-\ang)) * cos(\angA)}, {(\Ry + \fluid + wave(\angA-\ang)) * sin(\angA)});
        \coordinate (PhysP2) at ({(\Rx + \fluid + wave(\angB-\ang)) * cos(\angB)}, {(\Ry + \fluid + wave(\angB-\ang)) * sin(\angB)});

    \end{tikzpicture}
    \caption{A two-dimensional depiction of the flat coordinate system $\mathcal{T}^0_{m_0}[\eta]$ lying over the point $\ep^{-1} m_0 \in \Sigma^\ep$.  The orange vector $n$ gives the constant distinguished direction in $\mathcal{T}^0_{m_0}[\eta]$.  The dashed lines lying above $\Sigma^\ep$ are mapped to the dotted lines in $\mathcal{T}^0_{m_0}[\eta]$.}
    \label{fig:regime_III_cross_sec}
\end{figure}
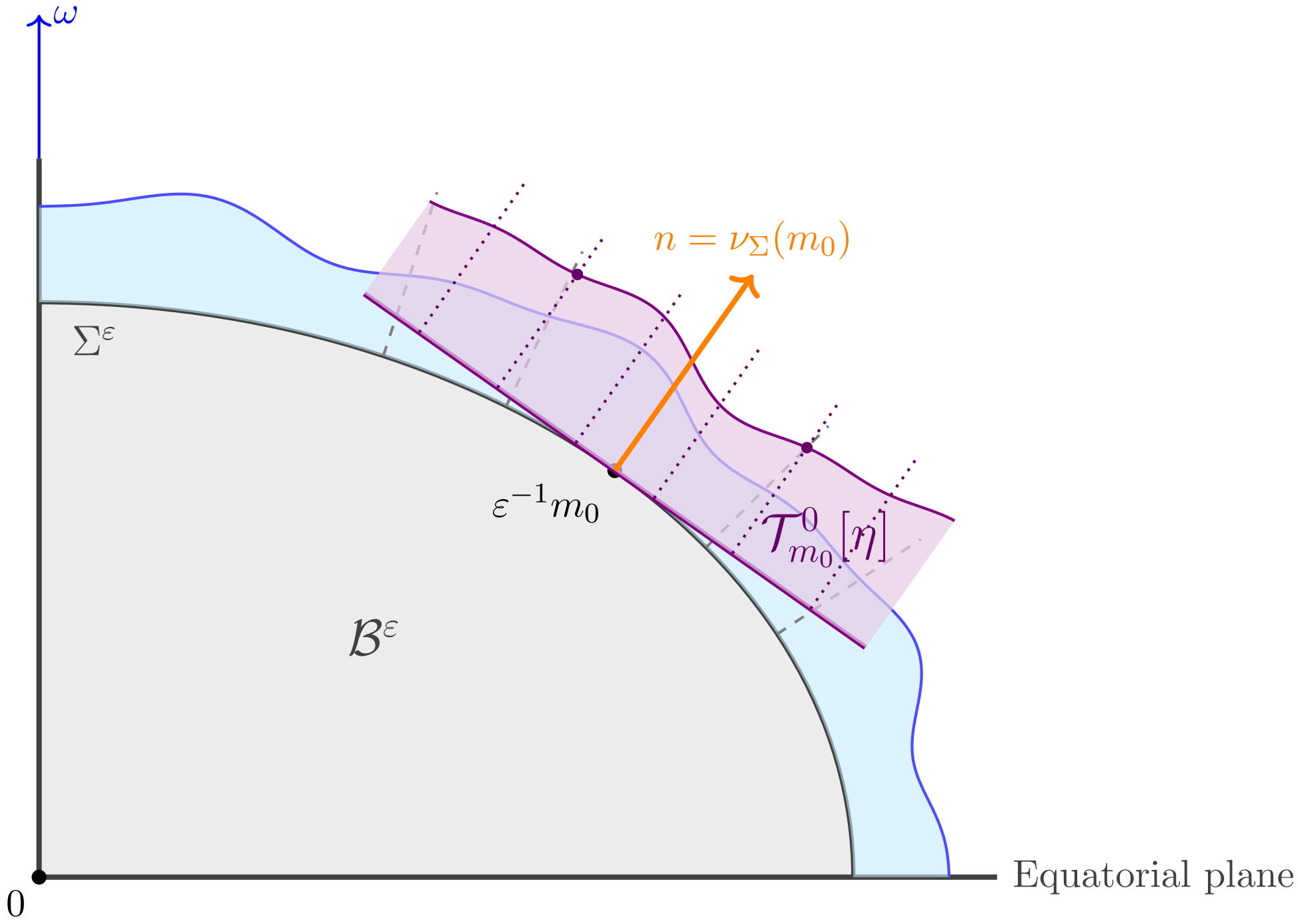

While Regime II successfully recovers a free surface contribution to the momentum equation lost in Regime I, the resulting equations are still heavily geometric in nature, as they are phrased in the bundle $E$ with strong coupling to the geometry of the manifold $\Sigma$.  The purpose of the third regime is to identify a framework in which we can derive a limiting system in Euclidean space with standard differential operators.  Rather than holding the planetary surface $\Sigma$ fixed, we assume the entire planetary body expands homothetically like $\mathcal{B}^\ep = \ep^{-1} \mathcal{B}$ with surface $\Sigma^\ep = \ep^{-1} \Sigma$ and distinguishing direction field $\nu_{\Sigma^\ep}$.  We then fix a reference point $m_0 \in \Sigma$ and  parameterize a neighborhood of $m_0$ in $\Sigma$ via the exponential map $\exp_{m_0} : B_{m_0}(0,L_0) \to \Sigma$, where $L_0 >0$ is less than the injectivity radius at $m_0$ and $B_{m_0}(0,R) \subset T_{m_0} \Sigma$ is the ball of radius $R$ in the tangent space.  In particular, the choice of $L_0$ means that $\exp_{m_0}$ maps $B_{m_0}(0,L_0)$ diffeomorphically onto its image in $\Sigma$.   In turn, since $\Sigma^\ep$ expands, we can map the expanding ball $B_{m_0}(0,\ep^{-1} L_0)$ diffeomorphically into a neighborhood of $\ep^{-1} m_0 \in \Sigma^\ep$ via the  scaled exponential map $q_\ep(v) = \ep^{-1} \exp_{m_0}(\ep v)$.  Using this, we begin Section \ref{sec_regime_III} by pulling the equations  \eqref{NS_inc_uni} and \eqref{NS_comp_uni}  back into the flat cylindrical set $\mathcal{T}^\ep_{m_0}[\eta] = \{x = x_\tau + x_n n \in \R^3 \st x_\tau \in B_{m_0}(0,\ep^{-1} L_0) \text{ and } 0 < x_n < \eta(x_\tau,t) \}$.  As $\ep \to 0$ this set expands to the  $\mathcal{T}^0_{m_0}[\eta] = \{ x_\tau + x_n n \in T_{m_0}\Sigma \oplus \R n \st 0 < x_n < \eta(x_\tau, t) \}$, which geometrically corresponds to the tangent space blow-up of the tubular neighborhood of $\Sigma$ at $m_0$, yielding a flat fluid slab lying over the tangent plane $T_{m_0}\Sigma$.  See Figure \ref{fig:regime_III_cross_sec} for a graphical depiction.

To preserve an appropriate gravitational scaling we assume that the planetary density scales like $\rho_{\mathcal{B}^\ep}(x) = \rho_{\mathcal{B}}(\ep x)$.  Writing $\varphi_{\mathcal{B}^\ep}$ for the gravitational field generated by $\mathcal{B}^\ep$, we then have that $\varphi_{\mathcal{B}^\ep}(x) = \ep^{-2} \varphi_{\mathcal{B}}(\ep x)$.  On the other hand, we trivially have that $\varphi_A(x) = \ep^{-2} \varphi_A(\ep x)$, so if we define the effective geopotential associated to $\Sigma^\ep$ to be $\Phi^\ep = \varphi_{\mathcal{B}^\ep} + \varphi_A$, then $\Phi^\ep(x) = \ep^{-2} \Phi(\ep x)$, where $\Phi := \Phi^1$ is the geopotential associated to $\Sigma$.   In turn, the effective gravitational field $\nab \Phi^\ep$  satisfies  $\nab \Phi^\ep(x) = \ep^{-1} \nab \Phi(\ep x)$, and in order to prevent this from contributing a divergent term to the horizontal momentum equations, we must assume that $\Sigma^\ep$ is a level-set of $\Phi^\ep$, which is equivalent to $\Sigma$ being a level-set of $\Phi$.  Crucially, this means that in Regime III the distinguished direction field $\nu_{\Sigma^\ep}$ aligns everywhere with the effective gravitational field $\nab \Phi^\ep$, in contrast with the pure-gravity alignment of Regime II.  This assumption is not vacuous: for instance, the classical Maclaurin ellipsoids studied in \cite{chandrasekhar_69} are homogeneous rotating bodies with bounding surfaces that are level-sets of the effective geopotential.

Under these assumptions and the same vertical velocity and viscosity scalings as before, we can take a coherent limit as $\ep \to 0$. The limits are recorded for the incompressible problem in \eqref{NS_inc_limit_REGIME_III} and for the compressible problem in \eqref{NS_comp_limit_REGIME_III}.  In this limit all curvature terms disappear, the differential operators return to Euclidean, and the effective gravitational acceleration reduces to $-\m{g}^0 \nu_{\Sigma}(m_0)$ for $\m{g}^0 = \nab \Phi(m_0) \cdot \nu_\Sigma(m_0) \in \R$.  In Lemma \ref{effective_gravity_positivity} we identify some sufficient conditions on $\rho_{\mathcal{B}}$ and $A$ that guarantee $\m{g}^0 >0$, but this may fail in general, as seen in Remark \ref{gravity_sign_flip}.  In deriving the limits we will simply assume that $\m{g}^0 >0$ for the sake of physical consistency.  The physical parameter $f_0 = 2 \omega \cdot \nu_{\Sigma}(m_0)$ (recalling that $Ax = \omega \times x$) is called the local Coriolis parameter, as it appears in the limit of the Coriolis terms.   We also define $n = \nu_{\Sigma}(m_0)$ to be the constant distinguished direction in the flat slab $\mathcal{T}^0_{m_0}[\eta]$.  In Regime III the vertical momentum equation collapses to $\p_n p + \rho \m{g}^0 - 2\beta_0 \p_n^2 u_n = 0$ in the incompressible case.  Once more, we can use this and boundary conditions to eliminate the pressure; in the incompressible and homogeneous case without external forcing, this yields the following system in $\mathcal{T}_{m_0}^0[\eta]$:
\begin{equation}\label{intro_sys_regime_III} 
    \begin{cases}
    \diverge_\tau u_\tau + \p_n u_n = 0   \\ 
    \rho ( \p_t u_\tau + u_\tau \cdot \nab_\tau u_\tau + u_n \p_n u_\tau + f_0 u_\tau^\perp ) + \rho \m{g}^0 \nab_\tau \eta  - \mu_0 \Delta_\tau u_\tau - \alpha_0 \p_n^2 u_\tau + 3\beta_0 \nab_\tau \p_n u_n = 0, 
    \end{cases}
\end{equation}
coupled to the kinematic equation \eqref{intro_sys_flat_kinematic}.

Comparing \eqref{intro_sys_regime_III} to the flat slab limit \eqref{intro_sys_flat} reveals that Regime III recovers the Euclidean mechanics of Section \ref{sec_flat_geometry}, with $n = \nu_{\Sigma}(m_0)$, the gravitational term $g$ replaced by the effective gravity $\m{g}^0$, and with the extra Coriolis term $f_0 u_\tau^\perp$ added to the equations. The appearance of this latter term is consistent with the classical $f$-plane approximation, which isolates the vertical projection of the rotation via the ad hoc ``traditional approximation'' (see, for example, Section 2.2.4 in \cite{vallis_2017}).  An interesting feature of our framework is that this term arises naturally in the shallow limit.  At the end of Section \ref{sec_regime_III} we prove that stationary solutions in Regime III are characterized by trivial velocity but a completely flat free surface, $\eta = H$ for a constant $H>0$. In the compressible case we also show that the stationary density profiles are determined by $\m{g}^0$ and vertically stratified.

\subsection{Further remarks}

We conclude the introduction with a few extra remarks about the results that follow in the paper.  

\begin{itemize}
 \item \emph{Anisotropic heat flux:}  In all of the compressible models with thermodynamic coupling we have a temperature variable $\theta$.  This has its own evolution equation in which a heat flux term plays a prominent role.  The form of the heat flux is also bound by the $O_n(3)$-equivariance and is determined by rational mechanics arguments, resulting in an anisotropic flux with two thermal conductivity coefficients $\kappa_n$ and $\kappa_\tau$. 
 
 \item  \emph{Viscosity coefficients:}  In Sections \ref{sec_flat_geometry}--\ref{sec_low_mach} we have taken the viscosity coefficients to be constant for the sake of simplicity.  However, the results of the derivations in Section \ref{sec_On3_symmetry} allow for a more general dependence on the density $\rho$ or, in the compressible case, the temperature $\theta$.

 \item  \emph{Stress and heat sources:}  We allow the fluids to be acted upon by external sources of pressure and stress, $P_{\m{ext}}$ and $T_{\m{ext}}$, at the free interface. In the compressible case we also allow for heat sources $H_{\m{ext},\pm}$ at both the rigid and free interfaces.  When appropriately scaled with $\ep$ these can survive in the limiting equations as $\ep \to 0$. 
 
 \item  \emph{Energy-dissipation-power balance:}  All of the shallow domain limiting equations we derive retain a divergence-form structure and can be thought of as balance laws.  These yield instructive equations showing how energy, dissipation, and power (and heat) sources balance for solutions to the limiting systems.  We have recorded these in every regime and in both the incompressible and compressible cases. 
 
 \item  \emph{Rigid boundary conditions:}  Throughout the paper, we model the fluid-solid interaction at the rigid bottom via a Navier-slip boundary condition, parameterized by a slip coefficient $\lambda = \ep \lambda_0 > 0$.  All of our derived limits also readily accommodate the  no-slip  condition by taking the limit $\lambda_0 \to \infty$ in the equations.  The only exception is in the energy-dissipation relations with no-slip; for these, rather than formally sending $\lambda_0 \to \infty$ one should simply disregard the integral term with $\lambda_0$ as a coefficient in order to obtain the correct equation.

 \item  \emph{Multiple layers:} We have focused entirely on the equations of motion for single fluid layers.  However, our techniques may readily be adapted to handle multiple layers (such as an incompressible ocean lying below a compressible atmosphere) by introducing an internal free boundary and appropriate stress jump conditions (see, for instance, \cite{gurtin_fried_anand_10}).  The $\ep \to 0$ limiting equations in each regime may then be easily derived from the results here.  
 
 \item \emph{Rigid lids:} Our anisotropic fluid models from Section \ref{sec_On3_symmetry} could also be used to formulate fluid problems in fixed domains.  Doing so in a shallow flat slab and sending $\ep \to 0$ would then yield a version of the classical primitive equations with the pressure acting as a Lagrange multiplier, but with the new $\beta_0$ viscosity mechanism.

 \item \emph{Boussinesq approximation:}  Buoyancy effects are frequently added to models of planetary fluids by way of low Mach number limits of the compressible Navier-Stokes system.  For instance, both the Boussinesq and anelastic approximations may be obtained in this way (see, for instance, \cite{vallis_2017}).  In Section \ref{sec_low_mach} we briefly detail how to formally derive Boussinesq approximations to the compressible equations resulting from Regime III, namely \eqref{NS_comp_limit_REGIME_III}.  These are recorded in \eqref{Boussinesq_limit}. Notably, the Boussinesq approximation requires the free surface to remain completely flat, reducing the dynamic free boundary formulation to a fixed rigid slab.  It is worth noting a structural subtlety here: executing the Boussinesq limit on the fully co-rotating equations \eqref{NS_comp_corotating} prior to sending $\ep \to 0$ appears to yield mathematically distinct limits.  We leave the resolution of this limit commutativity problem for future study.
 
\end{itemize}

\section{Fluids with $O_n(3)$ symmetry groups}\label{sec_On3_symmetry}

In this section, we systematically derive the constitutive relations for a fluid in which the effective material symmetry is locally broken by a distinguished spatial direction, modeled by a unit vector field $n$.   Pointwise, the local material symmetry is restricted to the stabilizer subgroup $O_n(3) = \{R \in O(3) \st Rn = n\}$.  Associated to this field, we define the orthogonal projectors $M = n \otimes n$ and $\Pi = I - M$.  For the reader's convenience, we begin with a brief overview of the rational mechanics approach to deriving equations.  We then algebraically characterize all linear, $O_n(3)$-equivariant maps. By applying these pointwise representations to the classical Eulerian balance laws and thermodynamic dissipation principles, we then determine the structural forms of the stress tensor and heat flux for both purely mechanical and thermodynamically coupled anisotropic fluids.

\subsection{The rational mechanics perspective}

The fundamental tool employed in rational mechanics to model a continuum is a mapping from a material body manifold into an ambient physical space.  In the classical setting, this ambient space is modeled as a Euclidean point space, an affine space equipped with an inner product \cite{truesdell_noll_04, gurtin_fried_anand_10} (this formulation can be extended to general Riemannian manifolds as well: see \cite{marsden_hughes_83}). This metric structure naturally singles out a preferred class of isometric charts (Cartesian observer frames).  Since the transition maps between any two such charts are rigid body motions, the structure group of the ambient space reduces to the orthogonal group $O(3)$.  The evolution of the body is described by a one-parameter family of maps (parameterized by time) into the ambient space, known as the deformation or flow map.  

To describe the physical state of the system, various mechanical and thermodynamic quantities are introduced, and classical balance laws governing mass, momentum, and energy are written down in some fixed Cartesian frame.   To account for the internal contact forces of the material interacting with itself, the Cauchy stress tensor is introduced.  What results is a system of balance laws: a system of partial differential equations and inequalities involving these various quantities. However, this system is underdetermined, possessing more unknowns than equations. To close the system, constitutive relations must be imposed. 

Constitutive relations specify how the stress and other undetermined quantities depend on the specific nature of the material. When viewed from the intrinsic perspective of the body itself (the Lagrangian description), these could, in principle, be arbitrary functions depending on the current state of the material and its past. However, since the balance laws are typically phrased in a fixed Cartesian frame (usually referred to as an Eulerian coordinate chart), we must formulate the constitutive relations there as functions of quantities measured in that frame.  This presents a serious subtlety: there is no preferred frame (chart) in the ambient space, so we must worry about consistency of the formulation across changes of frame.  This ambiguity is handled by two main guiding principles.

The first principle is \emph{objectivity}, also known as \emph{material frame-indifference}.  It addresses this subtlety by requiring that the constitutive relations remain independent of the choice of observer's frame.  Precisely, it demands that constitutive relations are given by material response functions that are strictly $O(3)$-equivariant, and that their domains consist only of tensorial quantities that transform equivariantly.  Crucially, while objectivity enforces this equivariance to ensure that constitutive laws are observer-independent, it places no constraints on which objective quantities may be included in the domain of the response functions.  Specifying these quantities, in essence, defines the type of material. Objectivity is a remarkably rigid constraint and severely limits the functional form of the material response; indeed, the celebrated representation theorems, culminating in the work of Wang \cite{wang_70_part1,wang_70_part2,wang_71_corr} but developed over decades by Weyl \cite{weyl_46}, Rivlin and Spencer \cite{spencer_rivlin_59}, Pipkin and Rivlin \cite{pipkin_rivlin_59}, Spencer \cite{spencer_71}, and others, demonstrate that such functions must reduce to a relatively simple basis of generators and invariants.

Objectivity is fundamentally an extrinsic principle, dealing with how constitutive relations are formulated within the ambient space. In contrast, the second principle, \emph{effective material symmetry}, is concerned with the intrinsic structure of the material or its local environment, which is not obliged to respect the full $O(3)$ symmetry of the ambient space. Internal symmetry breaking may arise intrinsically from structural restrictions in the body's un-deformed state (such as molecular alignment or crystal lattices), or extrinsically from environmental anisotropy (where applied background fields induce a preferred directionality). Mathematically, this symmetry breaking is handled by specifying a subgroup $G \subseteq O(3)$ at each point in the body, representing the set of admissible symmetries, and mandating that the local material response functions are only $G$-equivariant.

At first glance, these two principles seem to be in direct contradiction. This tension is resolved by the isotropization theorem, proved in various forms by Wineman and Pipkin \cite{wineman_pipkin_64}, Boehler  \cite{boehler_79, boehler_87}, Liu \cite{liu_82}, and Zhang and Rychlewski \cite{zhang_rychlewski_90}.  The theorem shows that an anisotropic $G$-equivariant response function can be realized as an $O(3)$-equivariant (isotropic) function, provided the domain of the function is augmented by specific ``structural tensors'' that encode the structure of $G$.  In other words, objectivity is rescued at the cost of expanding the domain of the response function. For instance, in the context of discrete crystal lattices, these variables take the form of high-order harmonic tensors; see Zheng \cite{zheng_94}.  In the context of environmental anisotropy induced by electromagnetic fields, the domain is simply augmented by the tensor $M = n \otimes n$, where $n$ is the distinguished unit direction of the background field; see Dorfmann and Ogden \cite{dorfmann_ogden_14}.  However, since a planetary fluid distinguishes ``up'' from ``down'' via gravity, its local symmetry group $O_n(3)$ is polar, requiring the domain to be augmented by $n$ itself.

Summarizing up to this point: to model a particular material one selects the objective tensorial quantities to include in the domains of the response functions and then appeals to the principles of objectivity and effective material symmetry to determine the most general form of these functions, which are then plugged back into the balance laws to close the system of PDEs.  This does not complete the program, though.  The final ingredient is known as the Coleman-Noll procedure \cite{coleman_noll_63}, which  imposes a final set of constraints on the response functions in order to ensure that the material model obeys the second law of thermodynamics.  This can also be enforced in purely mechanical (neglecting thermodynamics) materials by enforcing the principle of dissipation (see, for instance, \cite{gurtin_fried_anand_10}).  The Coleman-Noll procedure mandates that the second law (or dissipation principle) holds for all kinematically admissible motions, not just for the configuration corresponding to a particular solution to the PDEs.  Applying this procedure yields results such as algebraic constraints on the viscosity coefficients in the stress tensor or structural forms of heat fluxes.

Ultimately, the power of the rational mechanics framework lies in its structural universality.  By selecting the objective kinematic and thermodynamic quantities that determine the material response functions, one can systematically derive theories of solid and fluid mechanics.  However, it is important to remember that rational mechanics is an architectural framework, not a predictive physical theory:  it dictates how constitutive relations must be  formulated, but it is entirely silent on if or why specific terms (such as higher-order gradients or structural tensors) should be included in a model.  The physical justification must come from the system under investigation. For the planetary fluid models developed in this paper, the planet's surface normal  breaks the local symmetry, suggesting the inclusion of anisotropic viscosity.  

\subsection{Equivariant maps and their characterization}

We begin by establishing some linear algebraic notation.

\begin{dfn}
We write $\R^{d \times d}$ for the space of $d \times d$ real matrices, and we endow this space with the usual Frobenius (Euclidean) inner-product: $A: B = \sum_{i,j=1}^d A_{ij} B_{ij}$.  We write $\R^{d \times d}_{\m{sym}}$ and $\R^{d \times d}_{\m{asym}}$ for the spaces of $d \times d$ real symmetric and antisymmetric matrices, respectively.  We write $\R^{d \times d}_{\m{sym,0}} \subset \R^{d \times d}_{\m{sym}}$ for the subspace of trace-free symmetric matrices.  Given $S \in \R^{d \times d}_{\m{sym}}$ we write $S_0 = S - \frac{1}{d}(\tr S) I_{d \times d} \in \R^{d \times d}_{\m{sym,0}}$ for its trace-free part.  We then have the orthogonal decomposition 
\begin{equation}
 \R^{d \times d} = \R^{d\times d}_{\m{sym}} \oplus \R^{d \times d}_{\m{asym}} = (\R I_{d \times d}) \oplus \R^{d\times d}_{\m{sym,0}} \oplus \R^{d \times d}_{\m{asym}}.
\end{equation}
\end{dfn}

Next, we give a definition of equivariance in the precise form needed for our analysis. 

\begin{dfn}
Let $O(d) \subset \R^{d\times d}$ be the orthogonal group, and let $G \subseteq O(d)$ be a subgroup. Let $a,b,c \in \N$ with $a+b+c \ge 1$.
\begin{enumerate}
 \item We say that $f : (\R^{d\times d}_{\m{sym}})^a \times (\R^d)^b \times (\R)^c \to \R^{d\times d}_{\m{sym}}$ is $G$-equivariant if 
\begin{equation}
 f(RD_1 R^T,\dotsc, R D_a R^T, Rv_1,\dotsc, R v_b, s_1,\dotsc,s_c) = R f(D_1,\dotsc,D_a,v_1,\dotsc,v_b,s_1,\dotsc,s_c) R^T  
\end{equation}
for all $R \in G$, $D_1,\dotsc,D_a \in \R^{d\times d}_{\m{sym}}$, $v_1,\dotsc,v_b \in \R^d$, and $s_1,\dotsc,s_c \in \R$.  

\item We say that $g : (\R^{d\times d}_{\m{sym}})^a \times (\R^d)^b \times (\R)^c \to \R^{d}$ is $G$-equivariant if 
\begin{equation}
 g(RD_1 R^T,\dotsc, R D_a R^T, Rv_1,\dotsc, R v_b,s_1,\dotsc,s_c) = R g(D_1,\dotsc,D_a,v_1,\dotsc,v_b,s_1,\dotsc,s_c)  
\end{equation}
for all $R \in G$, $D_1,\dotsc,D_a \in \R^{d\times d}_{\m{sym}}$,  $v_1,\dotsc,v_b \in \R^d$, and $s_1,\dotsc,s_c \in \R$.

\item We say that $h : (\R^{d\times d}_{\m{sym}})^a \times (\R^d)^b \times (\R)^c \to \R$ is $G$-equivariant if 
\begin{equation}
 h(RD_1 R^T,\dotsc, R D_a R^T, Rv_1,\dotsc, R v_b,s_1,\dotsc,s_c) =  h(D_1,\dotsc,D_a,v_1,\dotsc,v_b,s_1,\dotsc,s_c)  
\end{equation}
for all $R \in G$, $D_1,\dotsc,D_a \in \R^{d\times d}_{\m{sym}}$,  $v_1,\dotsc,v_b \in \R^d$, and $s_1,\dotsc,s_c \in \R$.
\end{enumerate}

Note that if $D \in \R^{d \times d}_{\m{sym,0}}$ and $R \in O(d)$, then $\tr(R D R^T) = \tr(DR^T R) = \tr(D)= 0$.  This means that we may replace $\R^{d\times d}_{\m{sym}}$ with $\R^{d\times d}_{\m{sym,0}}$ in the definitions above to extend our definition of $G$-equivariance to this slightly restricted case.
\end{dfn}

At first glance it might seem that classifying such $G$-equivariant maps presents a delicate task.  It turns out, though, that there is a relatively simple and elegant solution obtained by appropriately augmenting the domain of the function.  This solution has been found and proved in various forms in the literature.  The earliest form we are aware of is the classification of polynomial maps due to Wineman and Pipkin \cite{wineman_pipkin_64} when $G$ is finite.  Boehler \cite{boehler_79} introduced a more general approach but still for specific symmetry groups.  The generalization to arbitrary subgroups and functions was carried out by Liu \cite{liu_82}, and subsequently formalized and further generalized by Zhang and Rychlewski \cite{zhang_rychlewski_90} and Rychlewski \cite{rychlewski_23}.  We also refer to the comprehensive review by Zheng \cite{zheng_94}.

The following theorem gives a specific form of the result sufficient for our needs in this paper.

\begin{thm}\label{isotropization_thm}
Let $a,b,c \in \N$ with $a+b+c \ge 1$.  Suppose that $\Phi : (\R^{d\times d}_{\m{sym}})^a \times (\R^d)^b \times (\R)^c \to X$, where $X \in \{\R^{d\times d}_{\m{sym}}, \R^d, \R\}$.
Fix $n \in \R^d$ with $\abs{n}=1$ and write $O_n(d) = \{R \in O(d) \st Rn =n \}$ for the stabilizer of $n$ in $O(d)$.    Then $\Phi$ is $O_n(d)$-equivariant if and only if there exists an $O(d)$-equivariant map $\hat{\Phi} : (\R^{d\times d}_{\m{sym}})^{a} \times (\R^d)^{b+1} \times (\R)^c \to X$ such that 
\begin{equation}
 \Phi(D_1,\dotsc,D_a,v_1,\dotsc,v_b,s_1,\dotsc,s_c) = \hat{\Phi}(D_1,\dotsc,D_a,n,v_1,\dotsc,v_b,s_1,\dotsc,s_c).
\end{equation}
\end{thm}
\begin{proof}
We only need to prove the forward implication, as the reverse is trivial.  Suppose $\Phi$ is $O_n(d)$-equivariant.   Then Theorem 2.1 of \cite{zhang_rychlewski_90} provides a map $\tilde{\Phi} : (\R^{d\times d}_{\m{sym}})^{a} \times \mathbb{S}^{d-1} \times  (\R^d)^{b} \times (\R)^c \to X$ such that 
\begin{equation}
 \Phi(D_1,\dotsc,D_a,v_1,\dotsc,v_b,s_1,\dotsc,s_c) = \tilde{\Phi}(D_1,\dotsc,D_a,n,v_1,\dotsc,v_b,s_1,\dotsc,s_c)
\end{equation}
and $\tilde{\Phi}$ is $O(d)$-equivariant (with the meaning of this slightly extended to allow the $\mathbb{S}^{d-1}$ factor).  Choose $\chi \in C^\infty([0,\infty))$ with $\chi =0$ in $[0,1/2)$ and $\chi(1) =1$, and define $\hat{\Phi}$ via 
\begin{equation}
\widehat{\Phi}(D_1,\dotsc,D_a,w,v_1,\dotsc,v_b,s_1,\dotsc,s_c)=
 \begin{cases}
 \chi(\abs{w}) \tilde{\Phi}(D_1,\dotsc,D_a,w/\abs{w},v_1,\dotsc,v_b,s_1,\dotsc,s_c  )  &\text{if }w\neq0,\\
 0   &\text{if }w=0.
 \end{cases} 
\end{equation}
This defines the desired $\hat{\Phi}$.
\end{proof}

\begin{remark}
The effective symmetry group $O_n(d)$ preserves the directed ray generated by $n$, and consequently  Theorem \ref{isotropization_thm} dictates that the structural tensor required for the isotropization is the vector $n$ itself.  This stands in contrast to transversely isotropic solids, which have a local symmetry group preserving only the unoriented line generated by $n$ (namely, $\{R \in O(d) \st Rn = \pm n\}$).  In this case Theorem 2.1 of \cite{zhang_rychlewski_90} would require the structural tensor to be $n \otimes n$.
\end{remark}

The next definition introduces a convenient decomposition of a matrix $D \in \R^{3 \times 3}_{\m{sym}}$ in terms of a distinguished direction $n \in \R^3$.

\begin{dfn}
Let $n \in \R^3$ with $\abs{n}=1$ and write $M = n \otimes n \in \R^{3 \times 3}_{\m{sym}}$ for the projection onto the line generated by $n$.   We also write $\Pi = I - M$ for the projection onto the subspace orthogonal to $n$. Given $D \in \R^{3 \times 3}_{\m{sym}}$, we will frequently decompose $D$ as 
\begin{equation}
  D = D_\tau + d \otimes n + n \otimes d + \delta n \otimes n
\end{equation}
for $D_\tau = \Pi D \Pi \in \R^{3 \times 3}_{\m{sym}}$, $d = \Pi Dn \in \R^3$, and $\delta = n \cdot Dn \in \R$.  In turn, we will also further decompose 
\begin{equation}
D_\tau = \mathring{D}_\tau + \frac{1}{2}\tr(D_\tau)\Pi,
\end{equation}
where $\mathring{D}_\tau = D_\tau - \frac{1}{2}\tr(D_\tau)\Pi \in \R^{3 \times 3}_{\m{sym,0}}$ is the transverse trace-free part of $D_\tau$.
\end{dfn}

We can now characterize the $O_n(3)$-equivariant linear maps from $\R^{3 \times 3}_{\m{sym}}$ to itself.

\begin{prop}\label{tensor_form_comp}
Let $n \in \R^3$ with $\abs{n}=1$, and write $M = n \otimes n \in \R^{3 \times 3}_{\m{sym}}$ and $O_n(3)$ for the stabilizer of $n$ in $O(3)$.  Suppose $V : \R^{3 \times 3}_{\m{sym}} \to \R^{3 \times 3}_{\m{sym}}$.   Then the following are equivalent.
\begin{enumerate}
 \item $V$ is $O_n(3)$-equivariant and  linear.
 \item There exist $\mu_0,\dotsc,\mu_5 \in \R$ such that 
\begin{equation}\label{tensor_form_comp_00}
 V(D) = \mu_0 D  + \mu_1 \tr(D) I + \mu_2 \tr(D) M +  \mu_3 (MD + D M)   + \mu_4 \tr(M D) I + \mu_5 \tr(MD) M.
\end{equation}
\end{enumerate}
Moreover, in either case we have that 
\begin{multline}\label{tensor_form_comp_01}
     V(D) : D = \mu_0 \abs{\mathring{D}_\tau}^2 + 2(\mu_0 + \mu_3)\abs{d}^2 
     + \left(\frac{1}{2}\mu_0 + \mu_1\right)(\tr D_\tau)^2 + (2\mu_1 + \mu_2 + \mu_4)\delta (\tr D_\tau)  \\
      + (\mu_0 + \mu_1 + \mu_2 + 2\mu_3 + \mu_4 + \mu_5)\delta^2,
\end{multline}
and $V(D):D \ge 0$ for all $D \in \R^{3 \times 3}_{\m{sym}}$ if and only if 
\begin{equation}\label{tensor_form_comp_02}
\begin{aligned}
    \mu_0 \ge 0, \quad \mu_0 + \mu_3 &\ge 0, \quad \mu_0 + 2\mu_1 \ge 0, \quad \mu_0 + \mu_1 + \mu_2 + 2\mu_3 + \mu_4 + \mu_5 \ge 0, \quad \text{and} \\
    2(\mu_0 + 2\mu_1)(\mu_0 + \mu_1 &+ \mu_2 + 2\mu_3 + \mu_4 + \mu_5) \ge (2\mu_1 + \mu_2 + \mu_4)^2.
\end{aligned}
\end{equation}
\end{prop}
\begin{proof}
Suppose that $V$ is $O_n(3)$-equivariant and linear.  Theorem \ref{isotropization_thm} shows that $V(D) = \hat{V}(D,n)$ for some $O(3)$-equivariant map $\hat{V}: \R^{3\times 3}_{\m{sym}} \times \R^{3 }  \to \R^{3 \times 3}_{\m{sym}}$.  Given $D \in \R^{3 \times 3}_{\m{sym}}$ and $v \in \R^3$, write the generator set 
\begin{equation}
 \mathbb{G}(D,v) = \{ I, D, D^2, v \otimes v, Dv \otimes v + v \otimes Dv, D^2v \otimes v + v \otimes D^2v \}
\end{equation}
and the invariant set
\begin{equation}
\mathbb{I}(D,v) = \{ \tr(D), \tr(D^2), \tr(D^3), \abs{v}^2, v \cdot Dv, v \cdot D^2v \}.
\end{equation}
The representation theorems of Wang \cite{wang_70_part1,wang_70_part2,wang_71_corr} then show that 
\begin{equation}
 \hat{V}(D,v) = \sum_{T \in \mathbb{G}(D,v)} f_T T,
\end{equation}
where for each $T \in \mathbb{G}(D,v)$ we have that $f_T \in \R$ depends only on the invariants in $\mathbb{I}(D,v)$.

Writing $M = n \otimes n$, we note the identities $Dn \otimes n + n \otimes Dn = DM + MD$,  $D^2n \otimes n + n \otimes D^2n = D^2M + MD^2$,  $\abs{n}^2 = \tr(M) = 1$, $n \cdot Dn = \tr(DM)$, and $n \cdot D^2n = \tr(D^2M)$.  These allow us to rewrite  
\begin{equation}
 \mathbb{G}(D,n) = \{I, D, D^2, M, DM+MD, D^2M+MD^2\},
\end{equation}
and 
\begin{equation}
 \mathbb{I}(D,n) = \{\tr(D), \tr(D^2), \tr(D^3), \tr(DM), \tr(D^2M), 1\}.
\end{equation}
Then 
\begin{equation}
 V(D) = \hat{V}(D,n) = \sum_{T \in \mathbb{G}(D,n)} \tilde{f}_T T,
\end{equation}
where $\tilde{f}_T\in \R$ is given by $f_T$ evaluated with $v=n$.  With this representation in hand, it is a simple matter to check that the linearity of $V$ requires that $V$ has the form \eqref{tensor_form_comp_00}.  This completes the proof that $(1) \Rightarrow (2)$, but the converse is then a trivial calculation.

We now turn to the proof of \eqref{tensor_form_comp_01}.  We use the identity $A:B = \tr(AB)$ for $A,B \in \R^{3 \times 3}_{\m{sym}}$ together with $(MD + DM) : D =  (\tr(MD^2) + \tr(DMD)) = 2 \tr(MD^2)$ to compute 
\begin{equation}\label{tensor_form_comp_1}
 V(D) : D = \mu_0 \abs{D}^2 + \mu_1 (\tr D)^2 + (\mu_2 + \mu_4)\tr(D)\tr(MD) + 2\mu_3 \tr(MD^2) + \mu_5 (\tr MD)^2,
\end{equation}
We then decompose  $D = D_\tau + d \otimes n + n \otimes d + \delta n \otimes n$ and compute 
\begin{equation}
\abs{D}^2 = \abs{D_\tau}^2 + 2\abs{d}^2 + \delta^2, \;
\tr(D) = \tr(D_\tau) + \delta, \text{ and }
\tr(MD^2) = n \cdot D^2 n = \abs{Dn}^2 = \abs{d}^2 + \delta^2.
\end{equation}
Substituting these into \eqref{tensor_form_comp_1} yields 
\begin{equation}\label{tensor_form_comp_2}
V(D):D = \mu_0 \abs{D_\tau}^2 + 2(\mu_0 + \mu_3)\abs{d}^2 + \mu_1 (\tr D_\tau)^2 + (2\mu_1 + \mu_2 + \mu_4)\delta \tr(D_\tau) + (\mu_0 + \mu_1 + \mu_2 + 2\mu_3 + \mu_4 + \mu_5)\delta^2 
\end{equation}
To arrive at \eqref{tensor_form_comp_01} from this, we then further decompose $D_\tau$ into its trace-free part $\mathring{D}_\tau$ and its trace part $\frac{1}{2}\tr(D_\tau)\Pi$, and then compute $\abs{D_\tau}^2 = \abs{\mathring{D}_\tau}^2 + \frac{1}{2}(\tr D_\tau)^2$. 

Finally, we note that $\mathring{D}_\tau$, $d$, $\tr(D_\tau)$, and $\delta$ can all be chosen independently and arbitrarily to construct a $D \in \R^{3 \times 3}_{\m{sym}}$.  Thus, $V(D):D \ge 0$ for all $D$ if and only if the coefficients of the first two squared terms are non-negative (corresponding to the first two inequalities in \eqref{tensor_form_comp_02}), and the remaining quadratic form in $(\tr D_\tau, \delta)$ is positive semi-definite.  The quadratic form $Q(x,y) = A x^2 + B xy + C y^2$ is positive semi-definite if and only if $A \ge 0$, $C \ge 0$, and $4AC \ge B^2$. Extracting the coefficients $A$, $B$, and $C$ from \eqref{tensor_form_comp_01} produces the final three inequalities in \eqref{tensor_form_comp_02}.
\end{proof}

In turn, we can characterize the $O_n(3)$-equivariant linear maps from $\R^{3 \times 3}_{\m{sym},0}$ to itself.

\begin{prop}\label{tensor_form_inc}
Let $n \in \R^3$ with $\abs{n}=1$, and write $M = n \otimes n \in \R^{3 \times 3}_{\m{sym}}$ and $O_n(3)$ for the stabilizer of $n$ in $O(3)$.  Suppose $V : \R^{3 \times 3}_{\m{sym},0} \to \R^{3 \times 3}_{\m{sym},0}$.   Then the following are equivalent.
\begin{enumerate}
 \item $V$ is $O_n(3)$-equivariant and  linear.
 \item There exist $\mu_0,\dotsc,\mu_3 \in \R$ with $2\mu_1 + 3 \mu_2 + \mu_3 =0$ such that
\begin{equation}\label{tensor_form_inc_00}
 V(D) = \mu_0 D  + \mu_1 (MD + D M)   + \mu_2 \tr(M D) I + \mu_3 \tr(MD) M.
\end{equation}
\end{enumerate}
Moreover, in either case we have that 
\begin{equation}\label{tensor_form_inc_01}
     V(D) : D = \mu_0 \abs{\mathring{D}_\tau}^2 + 2(\mu_0 + \mu_1)\abs{d}^2 + \left(\frac{3}{2}\mu_0 + 2\mu_1 + \mu_3 \right)\delta^2 .
\end{equation}
and $V(D):D \ge 0$ for all $D \in \R^{3 \times 3}_{\m{sym,0}}$ if and only if 
\begin{equation}\label{tensor_form_inc_02}
      \mu_0 \ge 0, \; 
     \mu_0 + \mu_1 \ge 0, \text{ and }
     \frac{3}{2}\mu_0 + 2\mu_1 + \mu_3 \ge 0.
\end{equation}
\end{prop}
\begin{proof}
Suppose that $V$ is $O_n(3)$-equivariant and linear.  Recall that for $D \in \R^{3 \times 3}_{\m{sym}}$ we write $D_0 = D - (\tr D/3) I \in \R^{3 \times 3}_{\m{sym,0}}$ for its orthogonal projection.  This allows us to define the linear map $W : \R^{3 \times 3}_{\m{sym}} \to \R^{3 \times 3}_{\m{sym,0}} \subset \R^{3 \times 3}_{\m{sym}}$ via $W(D) = V(D_0)$.  Then for $R \in O_n(3)$ we may then compute 
\begin{equation}
 W(R D R^T) = V(RDR^T - \tr(RDR^T)/3  I) = V(R D_0 R^T) = R V(D_0) R^T = R W(D) R^T.
\end{equation}
Thus, $W$ is linear and $O_n(3)$-equivariant, so Proposition \ref{tensor_form_comp} tells us that 
\begin{equation}
 W(D) = \lambda_0 D  + \lambda_1 \tr(D) I + \lambda_2 \tr(D) M +  \lambda_3 (MD + D M)   + \lambda_4 \tr(M D) I + \lambda_5 \tr(MD) M
\end{equation}
for $\lambda_0,\dotsc,\lambda_5 \in \R$.  Thus, 
\begin{equation}
 V(D) = W(D) = \lambda_0 D  +  \lambda_3 (MD + D M)   + \lambda_4 \tr(M D) I + \lambda_5 \tr(MD) M.
\end{equation}
However, by construction we know that $\ran(V) \subseteq \R^{3\times 3}_{\m{sym,0}}$, so we must have that 
\begin{equation}
 0 = \tr(V(D)) =   (2\lambda_3 + 3\lambda_4 + \lambda_5)\tr(MD)  \text{ for all } D \in \R^{3 \times 3}_{\m{sym,0}}.
\end{equation}
Setting $D_\alpha = \alpha M_0$ for $\alpha \in \R$ shows that 
\begin{equation}
 0 = (2\lambda_3 + 3\lambda_4 + \lambda_5) \frac{2\alpha}{3},
\end{equation}
and since $\alpha$ is arbitrary we deduce that $2\lambda_3 + 3\lambda_4 + \lambda_5 =0$.  This proves \eqref{tensor_form_inc_00} up to relabeling the constants.  This completes the proof that $(1) \Rightarrow (2)$, but the converse is a trivial calculation.  The identity \eqref{tensor_form_inc_01} and the characterization of $V(D):D \ge 0$ via \eqref{tensor_form_inc_02} follow from the same sorts of calculations given at the end of Proposition \ref{tensor_form_comp} and are omitted for brevity.
\end{proof}

Next, we characterize the $O_n(3)$-equivariant linear maps from $\R^3$ to itself.

\begin{prop}\label{flux_form}
Let $n \in \R^3$ with $\abs{n}=1$, and write $M = n \otimes n \in \R^{3 \times 3}_{\m{sym}}$, $\Pi = I-M$, and $O_n(3)$ for the stabilizer of $n$ in $O(3)$.  Suppose $K : \R^{3} \to \R^{3}$.   Then the following are equivalent.
\begin{enumerate}
 \item $K$ is $O_n(3)$-equivariant and linear.
 \item There exist $\mu_0,\mu_1 \in \R$ such that 
\begin{equation}\label{flux_form_0}
 K(v) = \mu_0 \Pi v + \mu_1 Mv
\end{equation}
\end{enumerate}
Moreover, in either case we have that 
\begin{equation}\label{flux_form_1}
     K(v) \cdot v = \mu_0 \abs{\Pi v}^2 + \mu_1 \abs{Mv}^2,
\end{equation}
and $K(v) \cdot v \ge 0$ for all $v \in \R^3$ if and only if $\mu_0,\mu_1 \ge 0$.
\end{prop}

\begin{proof}
Suppose that $K$ is $O_n(3)$-equivariant and linear.  Theorem \ref{isotropization_thm} shows that $K(v) = \hat{K}(v,n)$ for some $O(3)$-equivariant map $\hat{K}: \R^{3} \times \R^{3 }  \to \R^{3}$.  Given $v,w \in \R^3$, write the generator set 
\begin{equation}
 \mathbb{G}(v,w) = \{ v, w \}
\end{equation}
and the invariant set
\begin{equation}
\mathbb{I}(v,w) = \{\abs{v}^2,\abs{w}^2,v\cdot w \}.
\end{equation}
The representation theorems of Wang \cite{wang_70_part1,wang_70_part2,wang_71_corr} then show that 
\begin{equation}
 \hat{K}(v,w) = f_v v + f_w w,
\end{equation}
where $f_v,f_w \in \R$ depend on the invariants listed in $\mathbb{I}(v,w)$.

Since $\abs{n}^2 =1$  we may rewrite 
\begin{equation}
 \mathbb{G}(v,n) = \{v, n\} \text{ and }
 \mathbb{I}(v,n) = \{1, \abs{v}^2, v \cdot n\}
\end{equation}
to see that 
\begin{equation}
 K(v) = \hat{K}(v,n) =  f_v v + f_{n}n.
\end{equation}
With this representation in hand, it is a simple matter to check that the linearity of $K$ with respect to $v$ requires that $f_v$ is a constant, say $\nu_0 \in \R$, and $f_n(v,n) = \nu_1 (v \cdot n)$ for some constant $\nu_1 \in \R$.  Then
\begin{equation}
 K(v) = \nu_0 v + \nu_1 (v \cdot n)n = \nu_0 v + \nu_1 Mv,
\end{equation}
and upon plugging in the identity $\Pi = I - M$ and renaming the constants this rearranges to the form \eqref{flux_form_0}.  This completes the proof that $(1) \Rightarrow (2)$, but the converse is a trivial calculation.  The identity \eqref{flux_form_1} and the subsequent characterization of $K(v) \cdot v\ge 0$ follow trivially from the fact that $M$ and $\Pi =I-M$ are projectors onto orthogonal subspaces.
\end{proof}

\subsection{Reparameterizing}

While the algebraic representations derived in the previous subsection are complete, it will be convenient for their subsequent use in defining stress tensors to slightly reparameterize them.  We record this now, starting with Proposition \ref{tensor_form_comp}.

\begin{cor}\label{reparam_tensor_comp}
Let $n \in \R^3$ with $\abs{n}=1$.   The following are equivalent for a map $V : \R^{3 \times 3}_{\m{sym}} \to \R^{3 \times 3}_{\m{sym}}$.
\begin{enumerate}
 \item $V$ is $O_n(3)$-equivariant, linear, and satisfies $V(D) : D \ge 0$ for all $D \in \R^{3 \times 3}_{\m{sym}}$.
 \item There exist $\mu,\alpha,\beta_\tau,\gamma_n \ge 0$ and $\beta_n, \gamma_\tau \in \R$ satisfying 
\begin{equation}\label{reparam_tensor_comp_0}
 4\beta_\tau \gamma_n \ge (\gamma_\tau + \beta_n)^2
\end{equation}
such that 
\begin{equation}
 V(D) = \mu \mathring{D}_\tau + \alpha (d\otimes n + n \otimes d)  +(\beta_\tau \tr(D_\tau) + \gamma_\tau \delta) \Pi + (\beta_n \tr(D_\tau) + \gamma_n \delta) M.
\end{equation}
\end{enumerate}
In either case, 
\begin{equation}
V(D) : D = \mu \abs{\mathring{D}_\tau}^2 + 2\alpha \abs{d}^2 + \beta_\tau (\tr D_\tau)^2 + (\gamma_\tau + \beta_n) \delta (\tr D_\tau) + \gamma_n \delta^2  \ge 0 
\text{ for all }D \in \R^{3 \times 3}_{\m{sym}}.
\end{equation}
\end{cor}
\begin{proof}
This follows immediately from Proposition \ref{tensor_form_comp} if we reparameterize \eqref{tensor_form_comp_00} via $\mu,\alpha,\beta_\tau,\beta_n, \gamma_\tau,\gamma_n \in \R$ with $\mu = \mu_0 \ge 0$, $\alpha = \mu_0 + \mu_3 \ge 0$, $\beta_\tau = \hal \mu_0 + \mu_1 \ge 0$, $\gamma_\tau = \mu_1 + \mu_4$, $\beta_n = \mu_1 + \mu_2$, and $\gamma_n = \mu_0 + \mu_1 + \mu_2 + 2\mu_3 + \mu_4 + \mu_5 \ge 0$, and enforce \eqref{tensor_form_comp_02}.
\end{proof}
 
Next, we record a reparameterized form of Proposition \ref{tensor_form_inc}.

\begin{cor}\label{reparam_tensor_inc}
Let $n \in \R^3$ with $\abs{n}=1$.   The following are equivalent for a map $V : \R^{3 \times 3}_{\m{sym,0}} \to \R^{3 \times 3}_{\m{sym,0}}$.
\begin{enumerate}
 \item $V$ is $O_n(3)$-equivariant, linear, and satisfies $V(D) : D \ge 0$ for all $D \in \R^{3 \times 3}_{\m{sym,0}}$.
 \item There exist $\mu,\alpha,\beta \ge 0$ such that 
\begin{equation}
 V(D) = \mu \mathring{D}_\tau + \alpha (d\otimes n + n \otimes d)  - \frac{\beta}{2} \delta \Pi + \beta \delta M.
\end{equation}
\end{enumerate}
In either case, 
\begin{equation}
 V(D) : D = \mu \abs{\mathring{D}_\tau}^2 + 2 \alpha \abs{d}^2 + \frac{3\beta}{2} \delta^2 \ge 0 \text{ for all }D \in \R^{3 \times 3}_{\m{sym,0}}.
\end{equation}
\end{cor}
\begin{proof}
This follows from  Proposition \ref{tensor_form_inc} if we set $\mu_3 = -2\mu_1 - 3 \mu_2$ and then reparameterize \eqref{tensor_form_inc_00}  with $\mu = \mu_0\ge 0$,  $\alpha = \mu_0 + \mu_1 \ge 0$, and $\beta = \mu_0 - 2\mu_2\ge 0$.
\end{proof}

\subsection{Purely mechanical fluids}

We now apply the preceding algebraic results to the rational mechanics formalism in order to derive the equations of motion for purely mechanical fluids, which means that thermodynamic effects are entirely neglected.  In our treatment of mechanical fluids we essentially follow Section IX of Gurtin, Fried, and Anand \cite{gurtin_fried_anand_10}.

\subsubsection{Incompressible fluids}

The Eulerian fluid variables are the density $\rho > 0$, the velocity $u \in \R^3$, the Cauchy stress tensor $T \in \R^{3 \times 3}_{\m{sym}}$, and the mechanical free energy $e \ge 0$.  These must satisfy the balance laws
\begin{equation}\label{basic_inc_system}
\begin{cases}
\p_t \rho + u \cdot \nab \rho =0 \\
\diverge u =0 \\
\rho(\p_t u + u \cdot \nab u) = \diverge T + f\\
\rho(\p_t e + u\cdot \nab e) \le T : Du
\end{cases}
\end{equation}
within the open set containing the fluid.  The first equation enforces the conservation of mass; the second is the incompressibility condition, which dictates that the flow of the fluid also preserves volume; the third is the balance of linear momentum, with $f \in \R^3$ a given body force vector field; the fourth is the dissipation principle, which states that the total energy $\rho \abs{u}^2 /2 + \rho e$ may not be preserved along the flow, but can increase only through supplied mechanical power.  The balance of angular momentum may appear to be missing at first glance, but it is actually encoded in the requirement that $T$ is symmetric.  As discussed in \cite{gurtin_fried_anand_10}, for incompressible fluids the Coleman-Noll procedure requires that the stress be decomposed as $T = -p I + T_0$ for the pressure $p = -\tr(T)/3$ and $T_0 \in \R^{3 \times 3}_{\m{sym,0}}$, and to subsequently view pressure as a basic variable.  This is ultimately due to the fact that in the last inequality of \eqref{basic_inc_system} we have 
\begin{equation}
 T: Du = T_0 : Du  -p \diverge u =   \hal T_0 : \sg u,
\end{equation}
so the dissipation inequality provides no constraints on $\tr(T)$.  Of course, this is just another way of looking at the pressure as a constraint force (Lagrange multiplier) corresponding to the incompressibility condition.

We now continue to argue as in \cite{gurtin_fried_anand_10} and impose constitutive relations that specify $e$ and $T_0$ as functions of $\sg u$.  However, we will also assume that the fluid has an effective symmetry group given by $O_n(3)$, where $n$ is a unit vector field in the fluid domain.  Invoking Theorem \ref{isotropization_thm} yields $T_0 = \Phi(\sg u, n,\rho)$ and $e = E(\sg u,n,\rho)$, where $\Phi$ and $E$ are $O(3)$-equivariant.  Arguing as in \cite{gurtin_fried_anand_10}, we use the final equation in \eqref{basic_inc_system} to compute 
\begin{equation}\label{basic_inc_system_diss}
 \rho ( \nab_{\sg u} E : D_t(\sg u) + \nab_n E \cdot D_t n ) \le \hal \Phi(\sg u, n, \rho) : \sg u
\end{equation}
for the material derivative $D_t = \p_t + u \cdot \nab$.  Since this must hold for all admissible fluid processes and in such a process $\p_t(\sg u)$ can be chosen arbitrarily with $D_t n$, $\sg u$, and $\rho$ fixed, we deduce that 
\begin{equation}
 \nab_{\sg u} E =0.
\end{equation}
Thus, $e = E_0(n, \rho)$ for an $O(3)$-equivariant function $E_0$.   Wang's scalar representation theorem \cite{wang_70_part1} then shows that 
\begin{equation}
 E_0(n,\rho) = \tilde{E}_0(\rho, \abs{n}^2) = \tilde{E}_0(\rho, 1),
\end{equation}
and hence $e = E_1(\rho)$.  

Returning to \eqref{basic_inc_system_diss}, we deduce that 
\begin{equation}
0 \le \Phi(\sg u,n,\rho) : \sg u  
\end{equation}
for all admissible fluid processes, which means that $\Phi(D,n,s) :D \ge 0$ for all $D \in \R^{3 \times 3}_{\m{sym,0}}$ and $s \ge 0$.  Thus, if we make the final assumption that $\Phi$ is linear in $D$, which is known as the Newtonian assumption, then we conclude from Corollary \ref{reparam_tensor_inc} that 
\begin{equation}
 T_0 = \mu(\rho) \mathring{\sg}_\tau u + \alpha(\rho) (d \otimes n + n \otimes d)  - \frac{\beta(\rho)}{2} \delta \Pi + \beta(\rho) \delta M
\end{equation}
for $M=n \otimes n$, $\Pi = I-M$,  $\sg_\tau u = \Pi \sg u \Pi \in \R^{3 \times 3}_{\m{sym}}$, $\mathring{\sg}_\tau u = \sg_\tau u - \hal \tr(\sg_\tau u) \Pi \in \R^{3 \times 3}_{\m{sym,0}}$, $d = \Pi \sg u n \in \R^3$, and $\delta = n \cdot \sg u n \in \R$, where $\mu(\rho), \alpha(\rho),\beta(\rho) \ge 0$ are the viscosity parameters.

Summarizing, an incompressible fluid with  $O_n(3)$-equivariance must satisfy 
\begin{equation}\label{basic_inc_system_final}
\begin{cases}
\p_t \rho + u \cdot \nab \rho =0 \\
\diverge u =0 \\
\rho(\p_t u + u \cdot \nab u) = \diverge T + f\\
T = -pI + \mu(\rho) \mathring{\sg}_\tau u + \alpha(\rho) (d \otimes n + n \otimes d)  - \frac{\beta(\rho)}{2} \delta \Pi + \beta(\rho) \delta M,
\end{cases}
\end{equation}
for $\mu,\alpha,\beta \ge 0$.  Note that we no longer need to track the dynamics of $e$ since we may multiply the first equation in \eqref{basic_inc_system} by $E'(\rho)$ to see that $D_t e =0$, but $e$ itself does not couple to the momentum equation and so can be subsequently ignored.

\subsubsection{Compressible fluids}

Next, we consider compressible fluids.  As in the incompressible case, the Eulerian fluid variables are  $\rho > 0$, $u \in \R^3$, $T \in \R^{3 \times 3}_{\m{sym}}$, and $e \ge 0$, and these must satisfy the balance laws
\begin{equation}\label{basic_comp_system}
\begin{cases}
\p_t \rho + \diverge(\rho u) =0 \\
\rho(\p_t u + u \cdot \nab u) = \diverge T + f\\
\rho(\p_t e + u\cdot \nab e) \le T : Du.
\end{cases}
\end{equation}
Note that the only difference between \eqref{basic_comp_system} and \eqref{basic_inc_system} is that the fluid is no longer assumed to preserve volume with the flow.  Again we argue as in \cite{gurtin_fried_anand_10}, while imposing the $O_n(3)$ symmetry group, to arrive at the constitutive relations $T = \Phi(\sg u, n,\rho)$ and $e = E(\sg u,n,\rho)$, where $\Phi$ and $E$ are $O(3)$-equivariant.  

The first equation in \eqref{basic_comp_system} rewrites as $D_t \rho = \p_t \rho + u \cdot \nab \rho = -\rho \diverge u = - \frac{\rho}{2} (I : \sg u)$.  Using this and the final equation in \eqref{basic_comp_system} then allows us to compute 
\begin{equation}\label{basic_comp_system_diss}
 \rho ( \nab_{\sg u} E : D_t(\sg u) + \nab_n E \cdot D_t n ) \le \hal ( \Phi(\sg u, n, \rho) + \rho^2 \p_\rho E(\sg u, n, \rho) I ) : \sg u
\end{equation}
for all admissible fluid processes.  Arguing as in the incompressible case, we deduce from this that $\nab_{\sg u} E =0$  and in turn that $e = E_0(n,\rho) = E_1(\rho)$.

Returning to \eqref{basic_comp_system_diss}, we find that 
\begin{equation}
0 \le \hal \left( \Phi(\sg u,n,\rho) + \rho^2 E_1'(\rho) I \right) : \sg u  
\end{equation}
for all admissible fluid processes, which means that $(\Phi(D,n,s) + s^2 E_1'(s) I ) : D \ge 0$ for all $D \in \R^{3 \times 3}_{\m{sym}}$ and $s \ge 0$.  Motivated by this, we define the barotropic pressure $P(\rho) = \rho^2 E_1'(\rho)$ and the viscous stress tensor $V(\sg u, n, \rho) = \Phi(\sg u, n, \rho) + P(\rho) I$, which then satisfies $V(D,n,s) : D \ge 0$ for all $D \in \R^{3 \times 3}_{\m{sym}}$ and $s \ge 0$.  Thus, if we make the final assumption that $V$ is linear in its first argument, which is known as the Newtonian assumption, then we conclude from Corollary \ref{reparam_tensor_comp} that 
\begin{equation}
 V = \mu(\rho) \mathring{\sg}_\tau u + \alpha(\rho) (d \otimes n + n \otimes d)  + (\beta_\tau(\rho) \tr(\sg_\tau u) + \gamma_\tau(\rho) \delta) \Pi + (\beta_n(\rho) \tr(\sg_\tau u) + \gamma_n(\rho) \delta) M,
\end{equation}
where again we write $\sg_\tau u = \Pi (\sg u) \Pi \in \R^{3 \times 3}_{\m{sym}}$, $\mathring{\sg}_\tau u = \sg_\tau u - \frac{1}{2}\tr(\sg_\tau u) \Pi \in \R^{3 \times 3}_{\m{sym,0}}$, $d = \Pi (\sg u) n \in \R^3$, and $\delta = n \cdot (\sg u) n \in \R$, and where $\mu(\rho), \alpha(\rho), \beta_\tau(\rho), \beta_n(\rho), \gamma_\tau(\rho), \gamma_n(\rho)$ are viscosity parameters satisfying the bounds 
\begin{equation}
\mu(\rho) \ge 0, \quad \alpha(\rho) \ge 0, \quad \beta_\tau(\rho) \ge 0, \quad \gamma_n(\rho) \ge 0, \quad \text{and} \quad 4\beta_\tau(\rho) \gamma_n(\rho) \ge (\gamma_\tau(\rho) + \beta_n(\rho))^2.
\end{equation}

Summarizing, a purely mechanical compressible fluid with $O_n(3)$-equivariance must satisfy 
\begin{equation}\label{basic_comp_system_final}
\begin{cases}
\p_t \rho + \diverge(\rho u) =0 \\
\rho(\p_t u + u \cdot \nab u) = \diverge T + f\\
T = -P(\rho) I + \mu(\rho) \mathring{\sg}_\tau u + \alpha(\rho) (d \otimes n + n \otimes d)  \\
\qquad \qquad + (\beta_\tau(\rho) \tr(\sg_\tau u) + \gamma_\tau(\rho) \delta) \Pi 
 + (\beta_n(\rho) \tr(\sg_\tau u) + \gamma_n(\rho) \delta) M,
\end{cases}
\end{equation}
for viscosity parameters satisfying the bounds above.  Typically, we view the barotropic pressure function $P: [0,\infty) \to \R$ as a given nondecreasing function, as this then allows us to solve for $E_1$ via $E_1'(z) = P(z)/z^2$ and then simply compute $e = E_1(\rho)$.

\subsection{Thermodynamically coupled fluids}

To complete our hierarchy of fluid models, we now extend the mechanical framework to couple to thermodynamic processes by augmenting the state variables with temperature, entropy, and heat-flux.   For this we closely follow the derivations of the Navier-Stokes-Fourier system given in Liu \cite{liu_02}, Novotn\'{y} and Stra\v{s}kraba \cite{novotny_straskraba_04}, and Feireisl and Novotn\'{y} \cite{feireisl_novotny_09}, but implementing the $O_n(3)$-equivariance.

We continue to use the mechanical fluid variables from before, namely $\rho > 0$, $u \in \R^3$,  $T \in \R^{3 \times 3}_{\m{sym}}$, and $e \ge 0$, but we now augment these with entropy $s > 0$, temperature $\theta > 0$, and heat-flux $q \in \R^3$.   These must satisfy the balance laws
\begin{equation}\label{basic_thermo_system}
\begin{cases}
\p_t \rho + \diverge(\rho u) =0 \\
\rho(\p_t u + u \cdot \nab u) = \diverge T + f\\
\rho(\p_t e + u\cdot \nab e) = T : Du - \diverge q \\
\rho(\p_t s + u\cdot \nab s) + \diverge(q/\theta) \ge 0. 
\end{cases}
\end{equation}
Note that the energy equation has now become an equality, and now the entropy evolution enforces the second law of thermodynamics along the flow; it is known as the Clausius-Duhem inequality.  To proceed from here, we introduce the Helmholtz free energy $\psi = e - \theta s$ and impose a constitutive relation $\psi = \Psi(\rho,\theta)$ (which is trivially $O(3)$-equivariant, and hence $O_n(3)$-equivariant as well).  Plugging this into \eqref{basic_thermo_system} then yields 
\begin{equation}\label{basic_thermo_system_diss}
 \hal \sg u : (T +  \rho^2 \p_\rho \Psi(\rho,\theta) I) - \rho(\p_\theta \Psi(\rho,\theta) + s  )(\p_t \theta + u \cdot \nab \theta) - \frac{q \cdot \nab \theta}{\theta} \ge 0.
\end{equation}

As in the purely mechanical case, we now argue that \eqref{basic_thermo_system_diss} must hold for all admissible fluid and thermodynamic processes, which then as before leads to the conclusion that
\begin{equation}
 s(\rho,\theta) = - \p_\theta \Psi(\rho,\theta),
\end{equation}
and upon setting
\begin{equation}
 P(\rho,\theta) = \rho^2 \p_\rho \Psi(\rho,\theta) \text{ and } T = - P(\rho,\theta) I + V
\end{equation}
that
\begin{equation}\label{basic_thermo_system_diss_2}
 \sg u : V \ge 0 \text{ and } -q \cdot \nab \theta \ge 0.
\end{equation}
In turn, 
\begin{equation}\label{basic_thermo_system_diss_3}
 e = \psi + \theta s = \Psi(\rho,\theta) - \theta \p_\theta \Psi(\rho,\theta).
\end{equation}

Now, to close the system we must specify constitutive relations for $V$ and $q$.  Imposing $O_n(3)$-equivariance as in the mechanical case, making the Newtonian assumption that $V$ depends linearly on $\sg u$, and the Fourier assumption that $q$ depends linearly on $\nab \theta$, we arrive at $V = \Phi(\sg u,n,\rho,\theta)$ and $q = K(n, \nab \theta, \rho,\theta)$.  Plugging these into \eqref{basic_thermo_system_diss_2} and appealing to Proposition \ref{flux_form} and Corollary \ref{reparam_tensor_comp}, we conclude that 
\begin{equation}\label{basic_thermo_system_Ttilde}
 V = \mu \mathring{\sg}_\tau u + \alpha (d \otimes n + n \otimes d)  + (\beta_\tau \tr(\sg_\tau u) + \gamma_\tau \delta) \Pi + (\beta_n \tr(\sg_\tau u) + \gamma_n \delta) M,
\end{equation}
and 
\begin{equation}\label{basic_thermo_system_q}
 q = -\kappa_\tau \Pi \nab \theta - \kappa_n M \nab \theta,
\end{equation}
where the viscosity parameters $\mu, \alpha, \beta_\tau, \beta_n, \gamma_\tau, \gamma_n$ and the thermal conductivities $\kappa_\tau, \kappa_n$ are now functions of $\rho$ and $\theta$ satisfying the bounds
\begin{equation}
\mu, \alpha, \beta_\tau, \gamma_n, \kappa_\tau, \kappa_n \ge 0, \quad \text{and} \quad 4\beta_\tau \gamma_n \ge (\gamma_\tau + \beta_n)^2.
\end{equation}
The final step is to plug \eqref{basic_thermo_system_diss_3} back into \eqref{basic_thermo_system} to find 
\begin{equation}
 \rho c_v(\rho,\theta) (\p_t \theta + u\cdot \nab\theta) = -\diverge q + \hal \sg u :V  -\rho^2 \theta \p_\rho\p_\theta \Psi(\rho,\theta)  \diverge u
\end{equation}
for 
\begin{equation}\label{basic_thermo_system_c}
 c_v(\rho,\theta) = -\theta \p_\theta^2 \Psi(\rho,\theta).
\end{equation}

Summarizing, a thermodynamically coupled fluid with $O_n(3)$-equivariance must satisfy 
\begin{equation}\label{basic_thermo_system_final}
\begin{cases}
\p_t \rho + \diverge(\rho u) =0 \\
\rho(\p_t u + u \cdot \nab u) = \diverge T + f\\
 \rho c_v(\rho,\theta) (\p_t \theta + u\cdot \nab\theta) = -\diverge q + \hal \sg u :V  -\rho^2 \theta \p_\rho\p_\theta \Psi(\rho,\theta)  \diverge u \\
q = -\kappa_\tau(\rho,\theta) \Pi \nab \theta - \kappa_n(\rho,\theta) M \nab \theta\\
T = -P(\rho,\theta) I + V,
\end{cases}
\end{equation}
with $V$, $q$, and $c_v$ given as in \eqref{basic_thermo_system_Ttilde}, \eqref{basic_thermo_system_q}, and \eqref{basic_thermo_system_c}.  These are usually augmented with the mathematical assumptions that $\Psi(\rho,\theta) = \hat{\Psi}(1/\rho,\theta)$ with $\hat{\Psi}(\cdot,\theta)$ convex for every $\theta$ and $\hat{\Psi}(1/\rho,\cdot)$ concave for every $\rho$.  Together, these enforce the condition that $c_v \ge 0$ and the squared sound speed $\p_\rho P(\rho,\theta) \ge 0$.  Note that the viscous heating term $\hal \sg u : V$ in the third equation of \eqref{basic_thermo_system_final} is often neglected, as it is typically small in comparison to the other terms in the equation.  A benefit of this omission is model reduction:  it allows us to set $\theta$ to be a constant (so $q =0$) and assume $\Psi(\rho,\theta) = E(\rho)$ to derive \eqref{basic_comp_system_final} from \eqref{basic_thermo_system_final}.

\section{Equations of motion over a flat geometry}\label{sec_flat_geometry}

In this section we consider fluids with $O_n(3)$-equivariance in the simplest possible configuration, with $n = e_3 \in \R^3$ a constant, which implies that $M = n \otimes n$ and $\Pi = I - M$ are also constants.   This corresponds to a fluid lying above a perfectly flat, rigid bottom with $n$ the upward-pointing unit normal vector; in turn, the constant gravitational field is $-g n$ for $g >0$.  In addition, we will assume that the upper boundary of the fluid is a free surface.  Our goals are two-fold.  First, we will state the incompressible \eqref{basic_inc_system_final} and compressible \eqref{basic_thermo_system_final} systems together with appropriate boundary conditions for modeling the anisotropic free boundary problem.  In doing so we will always understand that incompressible fluids are purely mechanical, whereas compressible fluids can be either thermally coupled or purely mechanical, with the latter being obtained from the former by taking the temperature to be constant and the free energy to be independent of temperature, as discussed above.  We will also always neglect viscous heating.  Second, we will introduce a shallowness parameter $\ep >0$ to quantitatively model the thinness of the fluid layer.  We will then show how to formally send $\ep \to 0$ in order to derive anisotropic primitive systems in both the incompressible and compressible cases.  

Before proceeding, we record some notation used throughout this section. Given any $z \in \R^3$ we will write $z_n = z \cdot n \in \R$ and $z_\tau = \Pi z = z - z_n n$.  This notation carries over to derivatives: $\nab_\tau = \Pi \nab$, $\diverge_\tau = \diverge(\Pi \cdot)$, and $\Delta_\tau = \diverge_\tau \nab_\tau$.   We will always assume that the fluid occupies a slab-like set 
\begin{equation}
 \Omega[-B,\zeta] = \{x \in \R^3 \st -B < x_3 < \zeta(x_1,x_2,t) \}
\end{equation}
for some given, fixed depth parameter $B>0$ and free surface function $\zeta : \R^2 \times [0,\infty) \to (-B,\infty)$.  Note the minor abuse of notation; the set $\Omega[-B,\zeta]$ changes with $t \in [0,\infty)$, though this is only denoted implicitly through the $t$-dependence of $\zeta$.  It will be convenient to view $\zeta$ as extended to $\R^3 \times [0,\infty)$ as a constant in the $n$ direction in space, which then allows us to write $\nab_\tau \zeta$ as an element of $\R^3$.  In particular, the outward unit normal to $\Omega[-B,\zeta]$ is $\nu_\zeta = (-\nab_\tau \zeta + n)/ \sqrt{1+ \abs{\nab_\tau \zeta}^2}$.  We will write $\Sigma[\zeta] =  \{x \in \R^3 \st x_3 = \zeta(x_1,x_2,t) \}$ for the free surface of the fluid, and we will write $\Sigma[-B] = \{x \in \R^3 \st -B = x_3\}$ for the fixed bottom surface.

\subsection{Equations of motion}

We now aim to record the equations of motion for the incompressible and compressible models in $\Omega[-B,\zeta]$.  For the sake of simplicity we will assume all viscosity coefficients are positive and constant (independent of $\rho$ and $\theta$).  We also assume that a scalar external pressure $P_{\m{ext}}$ and an external stress tensor $T_{\m{ext}} \in \R^{3 \times 3}_{\m{sym}}$ are given and act on the fluid, and in the compressible case there are also external heat sources $H_{\m{ext},\pm}$ with the $+$ part acting on the fluid's top surface, $\Sigma[\zeta]$, and the $-$ part acting on the fluid's bottom, $\Sigma[-B]$.

\subsubsection{Incompressible case}

We implement the incompressible system \eqref{basic_inc_system_final} in $\Omega[-B,\zeta]$ by writing the $O_n(3)$-equivariant stress tensor as
\begin{equation}
 T(p,v) =  -pI + \mu \mathring{\sg}_\tau v + \alpha [(\p_n v_\tau + \nab_\tau v_n) \otimes n + n \otimes (\p_n v_\tau + \nab_\tau v_n)]  -  \beta  \p_n v_n \Pi + 2 \beta \p_n v_n M 
\end{equation} 
with $\mu,\alpha,\beta \ge 0$.   Then the equations of motion are 
\begin{equation}\label{NS_inc_flat}
\begin{cases}
 \p_t \rho + v\cdot \nab \rho = 0 &\text{in } \Omega[-B,\zeta] \\
 \diverge v = 0 &\text{in } \Omega[-B,\zeta] \\
 \rho(\p_t v + v\cdot \nab v) + \nab p - \mu \Delta_\tau v_\tau - \alpha \p_n^2 v_\tau - (\alpha-\beta) \nab_\tau \p_n v_n \\
 \hspace{10.5em} - \alpha \Delta_\tau v_n n - (2\beta - \alpha)\p_n^2 v_n n = - \rho g n &\text{in } \Omega[-B,\zeta] \\
 T(p,v) \nu_\zeta = (T_{\m{ext}} - P_{\m{ext}} I) \nu_\zeta &\text{on } \Sigma[\zeta] \\
 \p_t \zeta = v\cdot (n-\nab_\tau \zeta)  &\text{on } \Sigma[\zeta] \\
 \Pi(T(p,v) n - \lambda v) = 0 \text{ and } v \cdot n = 0 &\text{on } \Sigma[-B].
\end{cases}
\end{equation}
The first three equations originate in \eqref{basic_inc_system_final}.  The fourth is known as the dynamic boundary condition; it mandates a Newtonian balance of the internal stress of the fluid and the assumed external stress $(T_{\m{ext}} - P_{\m{ext}} I) \nu_\zeta$ at the free surface $\Sigma[\zeta]$.  The fifth equation is the kinematic boundary condition, which dictates how the free surface moves in response to the fluid velocity.  The sixth equation is the Navier-slip condition, which dictates that the fluid cannot penetrate the rigid bottom $\Sigma[-B]$ and that any horizontal slip velocity generates a fluid stress acting in the opposite direction.  Recall from the introduction that we allow $\lambda = \infty$, which corresponds to the no-slip condition.

Solutions to \eqref{NS_inc_flat} satisfy the energy-dissipation-power balance
\begin{equation}
 \frac{d}{dt} \mathcal{E} + \mathcal{D} = \mathcal{P},
\end{equation}
where the energy is
\begin{equation}
 \mathcal{E} = \int_{\Omega[-B,\zeta]} \frac{\rho}{2} \abs{v}^2  + \rho g x_n,
\end{equation}
the dissipation is
\begin{equation}
 \mathcal{D} = \int_{\Omega[-B,\zeta]} \left(\frac{\mu}{2} \abs{\mathring{\sg}_\tau v }^2 + \alpha \abs{\p_n v_\tau + \nab_\tau v_n}^2 + 3\beta \abs{\p_n v_n}^2\right) + \int_{\Sigma[-B]} \lambda \abs{v_\tau}^2
\end{equation}
and the mechanical power is
\begin{equation}
 \mathcal{P} =  \int_{\Sigma[\zeta]} (T_{\m{ext}} - P_{\m{ext}} I) v \cdot \nu_\zeta.
\end{equation}

\subsubsection{Compressible case}

We implement the system \eqref{basic_thermo_system_final} in $\Omega[-B,\zeta]$ without viscous heating.  We assume that $\Psi$ is a given smooth function satisfying the convexity and concavity properties described after \eqref{basic_thermo_system_final}, and we then set
\begin{equation}
P(\rho,\theta) = \rho^2 \p_\rho \Psi(\rho,\theta),  c_v(\rho,\theta) = -\theta \p_\theta^2 \Psi(\rho,\theta), \text{ and } e(\rho,\theta) = \Psi(\rho, \theta) - \theta \p_\theta \Psi(\rho, \theta). 
\end{equation}
The compressible fluid's stress tensor is then
\begin{multline}
 T(\rho,\theta,v) = -P(\rho,\theta) I  + \mu \mathring{\sg}_\tau v + \alpha [(\p_n v_\tau + \nab_\tau v_n) \otimes n + n \otimes (\p_n v_\tau + \nab_\tau v_n)]  \\
 + 2(\beta_\tau \diverge_\tau v_\tau + \gamma_\tau  \p_n v_n) \Pi + 2(\beta_n \diverge_\tau v_\tau + \gamma_n \p_n v_n) M,
\end{multline}
and the heat flux is
\begin{equation}
 q(\theta) = -\kappa_\tau \Pi \nab \theta - \kappa_n M \nab \theta.
\end{equation}
The equations of motion are
\begin{equation}\label{NS_comp_flat}
\begin{cases}
\p_t \rho + \diverge(\rho v) = 0  &\text{in } \Omega[-B,\zeta]\\
\rho(\p_t v + v \cdot \nab v) + \nab P(\rho,\theta)  - \mu \Delta_\tau v_\tau - \alpha \p_n^2 v_\tau - 2\beta_\tau \nab_\tau (\diverge_\tau v_\tau) - (\alpha + 2\gamma_\tau) \nab_\tau \p_n v_n  \\
\qquad \qquad -  \alpha \Delta_\tau v_n n - 2\gamma_n \p_n^2 v_n n - (\alpha + 2\beta_n) \p_n (\diverge_\tau v_\tau)n = - \rho g n &\text{in } \Omega[-B,\zeta]\\
 \rho c_v(\rho,\theta) (\p_t \theta + v\cdot \nab\theta) - \kappa_\tau \Delta_\tau \theta - \kappa_n \p_n^2 \theta   = -\rho^2 \theta \p_\rho\p_\theta \Psi(\rho,\theta) \diverge v  &\text{in } \Omega[-B,\zeta] \\
  T(\rho,\theta,v) \nu_\zeta = (T_{\m{ext}} - P_{\m{ext}} I) \nu_\zeta &\text{on } \Sigma[\zeta] \\
 \p_t \zeta = v\cdot (n-\nab_\tau \zeta) &\text{on } \Sigma[\zeta] \\
  -q(\theta) \cdot \nu_\zeta = H_{\m{ext},+} &\text{on } \Sigma[\zeta] \\
 \Pi(T(\rho,\theta,v) n - \lambda v) = 0 \text{ and } v \cdot n = 0 &\text{on } \Sigma[-B] \\
 q(\theta) \cdot n = H_{\m{ext},-} &\text{on } \Sigma[-B].
 \end{cases}
\end{equation}
The dynamic, kinematic, and Navier-slip boundary conditions have the same interpretation as in the incompressible case.  The new heat-flux conditions (sixth and eighth equations) specify that the external heat source terms $H_{\m{ext},\pm}$ indeed supply heat to the fluid at the boundaries.

Solutions to \eqref{NS_comp_flat} obey the energy-dissipation-power-heating balance
\begin{equation}
 \frac{d}{dt} \mathcal{E} + \mathcal{D} = \mathcal{P} + \mathcal{H},
\end{equation}
for the energy
\begin{equation}
 \mathcal{E} = \int_{\Omega[-B,\zeta]} \left( \frac{\rho}{2} \abs{v}^2  + \rho e(\rho,\theta) + \rho g x_n  \right),
\end{equation}
the dissipation rate
\begin{multline}
 \mathcal{D} =  \int_{\Omega[-B,\zeta]} \left( \frac{\mu}{2} \abs{\mathring{\sg}_\tau v }^2 + \alpha \abs{\p_n v_\tau + \nab_\tau v_n}^2 + 2\beta_\tau \abs{\diverge_\tau v_\tau}^2 + 2(\gamma_\tau + \beta_n)(\diverge_\tau v_\tau)(\p_n v_n) + 2\gamma_n \abs{\p_n v_n}^2 \right) \\
+ \int_{\Sigma[-B]} \lambda \abs{v_\tau}^2,
\end{multline}
the mechanical power and incoming heat flux are
\begin{equation}
 \mathcal{P} =  \int_{\Sigma[\zeta]} (T_{\m{ext}} - P_{\m{ext}} I) v \cdot \nu_\zeta,
\text{ and }
\mathcal{H} = \int_{\Sigma[-B]} H_{\m{ext},-}   + \int_{\Sigma[\zeta]} H_{\m{ext},+} .
\end{equation}

\subsection{Shallow rescaling}

We now introduce a dimensionless shallowness parameter $0 < \ep$ and make the ansatz that $B = \ep b$ for $b >0$ and $\zeta = \ep \eta^\ep$ for $\eta^\ep : \R^2 \times [0,\infty) \to (-b,\infty)$.  This defines the new set $\Omega[-\ep b,\ep \eta^\ep]$ containing the thin layer of fluid.  Similarly, we write $\Omega[-b,\eta^\ep]$ for the rescaled domain.  We then define the rescaled unknowns on $\Omega[-b,\eta^\ep]$ as follows. In both cases the rescaled velocity satisfies  
\begin{equation}
 v(x,t) = u_\tau^\ep(x_\tau + (x_n/\ep) n,t) + \ep u_n^\ep(x_\tau+ (x_n/\ep) n, t) n \text{ with } u_\tau^\ep \cdot n =0,
\end{equation}
and the rescaled density satisfies 
\begin{equation}
 \rho(x,t) = \rho^\ep(x_\tau + (x_n/\ep)n,t),
\end{equation}
while the (given) rescaled external pressure and stress tensor satisfy 
\begin{equation}
 P_{\m{ext}}(x,t) = P_{\m{ext}}^\ep(x_\tau + (x_n/\ep)n,t) \text{ and }  T_{\m{ext}}(x,t) = \ep T_{\m{ext}}^\ep(x_\tau + (x_n/\ep)n,t).
\end{equation}
In the incompressible case, the rescaled pressure satisfies 
\begin{equation}
 p(x,t) = p^\ep(x_\tau + (x_n/\ep)n,t),
\end{equation}
while in the compressible case the rescaled temperature satisfies 
\begin{equation}
 \theta(x,t) = \theta^\ep(x_\tau + (x_n/\ep)n,t).
\end{equation}
In the compressible case the applied heat terms satisfy 
\begin{equation}
 H_{\m{ext},\pm}(x,t) = \ep H_{\m{ext},\pm}^\ep(x_\tau + (x_n/\ep)n, t).
\end{equation}

\subsubsection{Incompressible case}

After rescaling, the system \eqref{NS_inc_flat} becomes
\begin{equation}\label{NS_inc_flat_scaled}
\begin{cases}
\p_t \rho^\ep + u_\tau^\ep \cdot \nab_\tau \rho^\ep + u_n^\ep \p_n \rho^\ep = 0 & \text{in } \Omega[-b,\eta^\ep], \\
\diverge_\tau u_\tau^\ep + \p_n u_n^\ep = 0 & \text{in } \Omega[-b,\eta^\ep], \\
\rho^\ep ( \p_t u_\tau^\ep + u_\tau^\ep \cdot \nab_\tau u_\tau^\ep + u_n^\ep \p_n u_\tau^\ep ) + \nab_\tau p^\ep \\
\hspace{4em} - \mu \Delta_\tau u_\tau^\ep - \frac{\alpha}{\ep^2} \p_n^2 u_\tau^\ep - (\alpha - \beta) \nab_\tau \p_n u_n^\ep = 0 & \text{in } \Omega[-b,\eta^\ep], \\
\ep^2 \rho^\ep [ \p_t u_n^\ep + u_\tau^\ep \cdot \nab_\tau u_n^\ep + u_n^\ep \p_n u_n^\ep ] + \p_n p^\ep + \ep \rho^\ep g \\
\hspace{4em} - \ep^2 \alpha \Delta_\tau u_n^\ep - (2\beta - \alpha)\p_n^2 u_n^\ep = 0 & \text{in } \Omega[-b,\eta^\ep], \\
\p_t \eta^\ep + u_\tau^\ep \cdot \nab_\tau \eta^\ep = u_n^\ep & \text{on } \Sigma[\eta^\ep], \\
( p^\ep I - \mu \mathbb{D}_\tau u_\tau^\ep - (\mu - \beta)(\p_n u_n^\ep) I ) \nab_\tau \eta^\ep \\
\hspace{4em} + \frac{\alpha}{\ep^2} \p_n u_\tau^\ep + \alpha \nab_\tau u_n^\ep = P_{\m{ext}}^\ep \nab_\tau \eta^\ep +  \Pi T_{\m{ext}}^\ep (n- \ep \nab_\tau \eta^\ep)   & \text{on } \Sigma[\eta^\ep], \\
\alpha ( \p_n u_\tau^\ep + \ep^2 \nab_\tau u_n^\ep ) \cdot \nab_\tau \eta^\ep + p^\ep - 2\beta \p_n u_n^\ep = P_{\m{ext}}^\ep - \ep n \cdot  T_{\m{ext}}^\ep(n - \ep \nab_\tau \eta^\ep) & \text{on } \Sigma[\eta^\ep], \\[0.5em]
\frac{\alpha}{\ep} \p_n u_\tau^\ep + \ep \alpha \nab_\tau u_n^\ep = \lambda u_\tau^\ep & \text{on } \Sigma[-b], \\
u_n^\ep = 0 & \text{on } \Sigma[-b].
\end{cases}
\end{equation}
In light of \eqref{NS_inc_flat_scaled}, we assume that the parameters scale like
\begin{equation}
 \mu = \ep^0 \mu_0, \quad
 \alpha = \ep^2 \alpha_0, \quad
 \beta = \ep^0 \beta_0, \quad
 \lambda = \ep^1 \lambda_0, \quad
 g = \ep^{-1} g_0.
\end{equation}
Inserting these into \eqref{NS_inc_flat_scaled}, assuming that all fluid variables $\xi^\ep$ converge to $\xi$ as $\ep \to 0$, and sending $\ep \to 0$, we then arrive at the $O_n(3)$-equivariant primitive system in free boundary form:
\begin{equation}\label{NS_inc_flat_Limit}
    \begin{cases}
    \p_t \rho + u_\tau \cdot \nab_\tau \rho + u_n \p_n \rho = 0 & \text{in } \Omega[-b,\eta], \\
    \diverge_\tau u_\tau + \p_n u_n = 0 & \text{in } \Omega[-b,\eta], \\
    \rho ( \p_t u_\tau + u_\tau \cdot \nab_\tau u_\tau + u_n \p_n u_\tau ) + \nab_\tau p \\
    \hspace{4em} - \mu_0 \Delta_\tau u_\tau - \alpha_0 \p_n^2 u_\tau + \beta_0 \nab_\tau \p_n u_n = 0 & \text{in } \Omega[-b,\eta], \\
    \p_n p + \rho g_0 - 2\beta_0 \p_n^2 u_n = 0 & \text{in } \Omega[-b,\eta], \\ 
    \p_t \eta + u_\tau \cdot \nab_\tau \eta = u_n & \text{on } \Sigma[\eta], \\
    \alpha_0 \p_n u_\tau + ( pI - \mu_0 \mathbb{D}_\tau u_\tau - (\mu_0 - \beta_0)(\p_n u_n) I ) \nab_\tau \eta = P_{\m{ext}}^0 \nab_\tau \eta + \Pi T_{\m{ext}}^0 n & \text{on } \Sigma[\eta], \\ 
    p - 2\beta_0 \p_n u_n = P_{\m{ext}}^0 & \text{on } \Sigma[\eta], \\
    \alpha_0 \p_n u_\tau = \lambda_0 u_\tau & \text{on } \Sigma[-b], \\
    u_n = 0 & \text{on } \Sigma[-b].
    \end{cases}
\end{equation}

Note that if we write 
\begin{equation}
 T^0 = -p I +  \mu_0 \mathring{\mathbb{D}}_\tau u_\tau  -  \beta_0 \p_n u_n \Pi + 2 \beta_0 \p_n u_n M +\alpha_0 \p_n u_\tau \otimes n,
\end{equation}
then the third and fourth equations in \eqref{NS_inc_flat_Limit} rewrite as 
\begin{equation}
 \rho( \p_t u_\tau + u_\tau \cdot \nab_\tau u_\tau + u_n \p_n u_\tau) = \diverge T^0  -\rho g_0 n
\end{equation}
with the understanding that $\diverge$ acts along the rows of $T^0$, while the sixth and seventh rewrite as 
\begin{equation}
    T^0 (n-\nab_\tau \eta) = -P_{\m{ext}}^0 (n-\nab_\tau \eta) + \Pi T_{\m{ext}}^0 n.
\end{equation}

The limiting system \eqref{NS_inc_flat_Limit} obeys the energy-dissipation-power balance
\begin{equation}
 \frac{d}{dt} \mathcal{E}^0 + \mathcal{D}^0 = \mathcal{P}^0,
\end{equation}
where the energy is
\begin{equation}
 \mathcal{E}^0 = \int_{\Omega[-b,\eta]} \frac{\rho}{2} \abs{u_\tau}^2  +  \rho g_0 x_n,
\end{equation}
the dissipation is
\begin{equation}
 \mathcal{D}^0 = \int_{\Omega[-b,\eta]} \left(\frac{\mu_0}{2} \abs{\mathring{\sg}_\tau u_\tau }^2 + \alpha_0 \abs{\p_n u_\tau}^2 + 3\beta_0 \abs{\p_n u_n}^2\right) + \int_{\Sigma[-b]} \lambda_0 \abs{u_\tau}^2
\end{equation}
and the mechanical power is
\begin{equation}
 \mathcal{P}^0 = \int_{\Sigma[\eta]} ( (n \cdot \nu_\eta) \Pi T_{\m{ext}}^0 n \cdot u_\tau - P_{\m{ext}}^0 u \cdot \nu_\eta )
\end{equation}

\subsubsection{Compressible case}

After rescaling, the system \eqref{NS_comp_flat} becomes
\begin{equation}\label{NS_comp_flat_Scaled}
    \begin{cases}
    \p_t \rho^\ep + \diverge_\tau(\rho^\ep u_\tau^\ep) + \p_n(\rho^\ep u_n^\ep) = 0 & \text{in } \Omega[-b,\eta^\ep], \\
    \rho^\ep  c_v(\rho^\ep,\theta^\ep) ( \p_t \theta^\ep + u_\tau^\ep \cdot \nab_\tau \theta^\ep + u_n^\ep \p_n \theta^\ep ) - \kappa_\tau \Delta_\tau \theta^\ep - \frac{\kappa_n}{\ep^2} \p_n^2 \theta^\ep \\
    \hspace{2em} = -(\rho^\ep)^2 \theta^\ep \p_\rho\p_\theta \Psi(\rho^\ep,\theta^\ep) (\diverge_\tau u_\tau^\ep + \p_n u_n^\ep) & \text{in } \Omega[-b,\eta^\ep], \\
    \rho^\ep ( \p_t u_\tau^\ep + u_\tau^\ep \cdot \nab_\tau u_\tau^\ep + u_n^\ep \p_n u_\tau^\ep ) + \nab_\tau P(\rho^\ep, \theta^\ep) \\
    \hspace{2em} - \mu \Delta_\tau u_\tau^\ep - \frac{\alpha}{\ep^2} \p_n^2 u_\tau^\ep - 2\beta_\tau \nab_\tau(\diverge_\tau u_\tau^\ep) - (\alpha + 2\gamma_\tau) \nab_\tau \p_n u_n^\ep = 0 & \text{in } \Omega[-b,\eta^\ep], \\
    \ep^2 \rho^\ep ( \p_t u_n^\ep + u_\tau^\ep \cdot \nab_\tau u_n^\ep + u_n^\ep \p_n u_n^\ep ) + \p_n P(\rho^\ep, \theta^\ep) + \ep \rho^\ep g \\
    \hspace{2em} - \ep^2 \alpha \Delta_\tau u_n^\ep - (\alpha + 2\beta_n)\p_n (\diverge_\tau u_\tau^\ep) - 2\gamma_n \p_n^2 u_n^\ep = 0 & \text{in } \Omega[-b,\eta^\ep], \\ 
    \p_t \eta^\ep + u_\tau^\ep \cdot \nab_\tau \eta^\ep = u_n^\ep & \text{on } \Sigma[\eta^\ep], \\
    ( P(\rho^\ep, \theta^\ep) I - \mu \mathring{\mathbb{D}}_\tau u_\tau^\ep - 2(\beta_\tau \diverge_\tau u_\tau^\ep + \gamma_\tau \p_n u_n^\ep) I ) \nab_\tau \eta^\ep \\
    \hspace{2em} + \frac{\alpha}{\ep^2} \p_n u_\tau^\ep + \alpha \nab_\tau u_n^\ep = P_{\m{ext}}^\ep \nab_\tau \eta^\ep +  \Pi T_{\m{ext}}^\ep (n-\ep \nab_\tau \eta^\ep)  & \text{on } \Sigma[\eta^\ep], \\
    \alpha ( \p_n u_\tau^\ep + \ep^2 \nab_\tau u_n^\ep ) \cdot \nab_\tau \eta^\ep + P(\rho^\ep, \theta^\ep) - 2\beta_n \diverge_\tau u_\tau^\ep - 2\gamma_n \p_n u_n^\ep \\
    \hspace{2em} = P_{\m{ext}}^\ep - \ep n \cdot  T_{\m{ext}}^\ep (n-\ep \nab_\tau \eta^\ep) & \text{on } \Sigma[\eta^\ep], \\
    -\ep \kappa_\tau \nab_\tau\theta^\ep\cdot\nab_\tau\eta^\ep
    + \frac{\kappa_n}{\ep}\p_n\theta^\ep = \ep H_{\m{ext},+}^{\ep}
    \sqrt{1+\ep^2\abs{\nab_\tau\eta^\ep}^2}   & \text{on } \Sigma[\eta^\ep], \\ 
    \frac{\alpha}{\ep} \p_n u_\tau^\ep + \ep \alpha \nab_\tau u_n^\ep = \lambda u_\tau^\ep & \text{on } \Sigma[-b], \\
    u_n^\ep = 0 & \text{on } \Sigma[-b], \\
    -\frac{\kappa_n}{\ep} \p_n \theta^\ep = \ep H_{\m{ext},-}^{\ep} & \text{on } \Sigma[-b].
    \end{cases}
\end{equation}
In light of \eqref{NS_comp_flat_Scaled}, we assume that the parameters scale like
\begin{multline}\label{NS_comp_flat_visc_scaling}
 \mu = \ep^0 \mu_0, \quad
 \alpha = \ep^2 \alpha_0, \quad
 \beta_\tau = \ep^0 \beta_{\tau,0}, \quad 
 \gamma_\tau = \ep^0 \gamma_{\tau,0}, \quad 
 \beta_n = \ep^0 \beta_{n,0}, \quad 
 \gamma_n = \ep^0 \gamma_{n,0},  \\
 \kappa_\tau = \ep^0 \kappa_{\tau,0}, \quad
 \kappa_n = \ep^2 \kappa_{n,0}, \quad
 \lambda = \ep^1 \lambda_0, \quad
 g = \ep^{-1} g_0.
\end{multline}
Inserting these into \eqref{NS_comp_flat_Scaled}, assuming that all fluid variables $\xi^\ep$ converge to $\xi$ as $\ep \to 0$, and sending $\ep \to 0$, we then arrive at the $O_n(3)$-equivariant primitive system in free boundary form:
\begin{equation}\label{NS_comp_flat_Limit}
    \begin{cases}
    \p_t \rho + \diverge_\tau(\rho u_\tau) + \p_n(\rho u_n) = 0 & \text{in } \Omega[-b,\eta], \\
    \rho c_v(\rho, \theta) ( \p_t \theta + u_\tau \cdot \nab_\tau \theta + u_n \p_n \theta ) - \kappa_{\tau,0} \Delta_\tau \theta - \kappa_{n,0} \p_n^2 \theta \\
    \hspace{2em} = -(\rho)^2 \theta \p_\rho\p_\theta \Psi(\rho,\theta) (\diverge_\tau u_\tau + \p_n u_n) & \text{in } \Omega[-b,\eta], \\
    \rho ( \p_t u_\tau + u_\tau \cdot \nab_\tau u_\tau + u_n \p_n u_\tau ) + \nab_\tau P(\rho, \theta) \\
    \hspace{4em} - \mu_0 \Delta_\tau u_\tau - \alpha_0 \p_n^2 u_\tau - 2\beta_{\tau,0} \nab_\tau(\diverge_\tau u_\tau) - 2\gamma_{\tau,0} \nab_\tau \p_n u_n = 0 & \text{in } \Omega[-b,\eta], \\
    \p_n P(\rho, \theta) + \rho g_0 - 2\beta_{n,0} \p_n(\diverge_\tau u_\tau) - 2\gamma_{n,0} \p_n^2 u_n = 0 & \text{in } \Omega[-b,\eta], \\
    \p_t \eta + u_\tau \cdot \nab_\tau \eta = u_n & \text{on } \Sigma[\eta], \\
    \alpha_0 \p_n u_\tau + ( P(\rho, \theta) I - \mu_0 \mathring{\mathbb{D}}_\tau u_\tau \\
    \hspace{4em} - 2(\beta_{\tau,0} \diverge_\tau u_\tau + \gamma_{\tau,0} \p_n u_n) I ) \nab_\tau \eta =    P_{\m{ext}}^0 \nab_\tau \eta + \Pi T_{\m{ext}}^0 n  & \text{on } \Sigma[\eta], \\
    P(\rho, \theta) - 2\beta_{n,0} \diverge_\tau u_\tau - 2\gamma_{n,0} \p_n u_n = P_{\m{ext}}^0 & \text{on } \Sigma[\eta], \\
    -\kappa_{\tau,0} \nab_\tau \theta \cdot \nab_\tau \eta + \kappa_{n,0} \p_n \theta = H_{\m{ext},+}^0 & \text{on } \Sigma[\eta], \\
    \alpha_0 \p_n u_\tau = \lambda_0 u_\tau & \text{on } \Sigma[-b], \\
    u_n = 0 & \text{on } \Sigma[-b], \\
    -\kappa_{n,0} \p_n \theta = H_{\m{ext},-}^0 & \text{on } \Sigma[-b].
    \end{cases}
\end{equation}

Note that if we write 
\begin{equation}
 T^0 = -P(\rho, \theta) I + \mu_0 \mathring{\mathbb{D}}_\tau u_\tau + 2(\beta_{\tau,0} \diverge_\tau u_\tau + \gamma_{\tau,0} \p_n u_n) \Pi + 2(\beta_{n,0} \diverge_\tau u_\tau + \gamma_{n,0} \p_n u_n) M + \alpha_0 \p_n u_\tau \otimes n,
\end{equation}
then the third and fourth equations in \eqref{NS_comp_flat_Limit} rewrite as 
\begin{equation}
 \rho ( \p_t u_\tau + u_\tau \cdot \nab_\tau u_\tau + u_n \p_n u_\tau ) = \diverge T^0  -\rho g_0 n
\end{equation}
with the understanding that $\diverge$ acts along the rows of $T^0$, while the sixth and seventh rewrite as 
\begin{equation}
    T^0 (n-\nab_\tau \eta) = -P_{\m{ext}}^0 (n-\nab_\tau \eta) + \Pi T_{\m{ext}}^0 n.
\end{equation}

We then have the energy-dissipation-power-heating balance
\begin{equation}
 \frac{d}{dt} \mathcal{E}^0 + \mathcal{D}^0 = \mathcal{P}^0 + \mathcal{H}^0,
\end{equation}
for the energy
\begin{equation}
 \mathcal{E}^0 = \int_{\Omega[-b,\eta]} \left( \frac{\rho}{2} \abs{u_\tau}^2  + \rho e(\rho,\theta) + \rho g_0 x_n  \right),
\end{equation}
the dissipation rate
\begin{multline}
 \mathcal{D}^0 =   \int_{\Sigma[-b]} \lambda_0 \abs{u_\tau}^2
\\
+ \int_{\Omega[-b,\eta]} \left( \frac{\mu_0}{2} \abs{\mathring{\mathbb{D}}_\tau u_\tau }^2 + \alpha_0 \abs{\p_n u_\tau}^2 + 2\beta_{\tau,0} \abs{\diverge_\tau u_\tau}^2 + 2(\gamma_{\tau,0} + \beta_{n,0})(\diverge_\tau u_\tau)(\p_n u_n) + 2\gamma_{n,0} \abs{\p_n u_n}^2 \right),
\end{multline}
and the mechanical power and incoming heat flux are
\begin{equation}
 \mathcal{P}^0 = \int_{\Sigma[\eta]} ( (n \cdot \nu_\eta) \Pi T_{\m{ext}}^0 n \cdot u_\tau - P_{\m{ext}}^0 u \cdot \nu_\eta )
\quad \text{and} \quad
 \mathcal{H}^0 = \int_{\Sigma[-b]} H_{\m{ext},-}^0   + \int_{\Sigma[\eta]} (n \cdot \nu_\eta) H_{\m{ext},+}^0 .
\end{equation}

\section{Geometric preliminaries for planetary fluids}\label{sec_planetary_fluid}

In Section \ref{sec_flat_geometry} we derived the fluid equations for thin fluids situated in a flat slab-like domain.  To more faithfully model planetary oceans and atmospheres, we must shift our perspective to more complicated, curved geometries.  Planetary fluids are characterized not only by confinement to a thin layer over the planet's surface, but also by the physical effects of continuous rigid body rotation (inducing Coriolis and centrifugal forces) and a spatially varying self-gravitational potential.  Our goal in this section is to develop the differential-geometric machinery needed to formulate the $O_n(3)$-equivariant fluid equations on a rotating planetary body when the distinguished vector field $n$ is generated by the unit normal to the planet's surface, and to subsequently reformulate the equations in a fixed coordinate system convenient for deriving asymptotic limits as the thinness parameter $\ep \to 0$.  We proceed in three main steps. First, we define the geometry of the rigid planetary body, its rotation, and the resulting co-rotating frame where the fluid equations are naturally posed. Second, we employ tubular neighborhood techniques to pull back the tangent bundle of the curved fluid domain to a fixed cylindrical vector bundle. This allows us to rigorously define the $\ep$-rescaled covariant derivatives, shape operators, and symmetric gradients used in formulating the equations.  Finally, we reformulate the incompressible and compressible fluid models and prove some useful technical facts in this new bundle.  This formulation will then be used to derive the limiting equations for three different asymptotic regimes in the remainder of the paper.

\subsection{The planetary body}

We now aim to describe and formalize the features of the planetary body that play a role in the dynamics of the fluid lying atop it.

\subsubsection{Rigid body formulation and self-gravitation}

We assume that $\mathcal{B} \subset \R^3$ is a nonempty, bounded, open, simply connected set modeling a rigid solid planetary body.  The planetary surface is denoted by $\Sigma = \p \mathcal{B}$ and assumed to be a smooth, compact, simply connected submanifold, oriented by the outward pointing unit normal field $\nu_\Sigma: \Sigma \to \R^3$.  We assume that the planet's mass density is the bounded and continuous function $\rho_{\mathcal{B}} : \mathcal{B} \to (0,\infty)$, which in turn defines the planetary mass and center of mass via
\begin{equation}
 \m{m}_{\mathcal{B}} = \int_{\mathcal{B}} \rho_{\mathcal{B}}(x) dx >0 \text{ and }  \m{c}_{\mathcal{B}} = \frac{1}{\m{m}_{\mathcal{B}}}\int_{\mathcal{B}} \rho_{\mathcal{B}}(x) x dx \in \R^3.
\end{equation}
Without loss of generality, we will assume that the coordinate system is chosen such that $ \m{c}_{\mathcal{B}} =0$.  In turn, we define the planet's inertia tensor via 
\begin{equation}
 \m{I}_\mathcal{B} = \int_{\mathcal{B}}  \rho_{\mathcal{B}}(x) \left( \abs{x}^2 I_{3 \times 3} -  x \otimes x \right)  dx \in \R^{3 \times 3}_{\m{sym}},
\end{equation}
which is positive definite.

We assume that the planetary body rotates with angular velocity $\omega \in \R^3$.  To ensure that the axis of rotation does not precess relative to $\mathcal{B}$, we must assume that if $\omega\neq 0$ then it is an eigenvector of $\m{I}_{\mathcal{B}}$, i.e. the axis of rotation coincides with one of the principal inertial axes.  It will be convenient to swap $\omega$ for an antisymmetric matrix $A \in \R^{3\times 3}_{\m{asym}}$ defined via $Ax = \omega \times x$ for all $x \in \R^3$.  An elementary argument shows that the axis alignment condition may be reformulated in terms of $A$ via 
\begin{equation}\label{principal_axis_A}
 A \m{I}_\mathcal{B} A^2 - \hal \tr(A^2) A \m{I}_{\mathcal{B}} =0.
\end{equation}
We also introduce the following useful notation.  The function $V_A : \R^3 \to \R^3$ given by $V_A(x) = Ax$ yields the velocity field generated by $A$.  The centrifugal function associated to $A$ is $\varphi_{A}: \R^3 \to \R$ defined by 
\begin{equation}
 \varphi_{A}(x) = -\frac{1}{2}\abs{Ax}^2,
\end{equation}
which then yields the centrifugal force field
\begin{equation}
    -\nab \varphi_{A}(x) = A^T A x = -A^2 x.
\end{equation}

The gravitational potential generated by $\mathcal{B}$ is $\varphi_{\mathcal{B}} : \R^3 \to \R$ defined by 
\begin{equation}
 \varphi_{\mathcal{B}}(x) = -G \int_{\mathcal{B}} \frac{\rho_{\mathcal{B}}(y)}{\abs{x-y}} dy,
\end{equation}
where $G >0$ is the gravitational constant, which then means that the gravitational field generated by $\mathcal{B}$ is $-\nab \varphi_{\mathcal{B}} : \R^3 \to \R^3$.   We will ultimately assume that the only bulk force acting on $\mathcal{B}$ is the self-gravitation term, $-\rho_{\mathcal{B}} \nab \varphi_{\mathcal{B}}$.  It is worth noting that this generates zero net force and torque (relative to the center of mass $ \m{c}_{\mathcal{B}} = 0$) on $\mathcal{B}$, which is then consistent with the center of mass and angular velocity  remaining constant in time.

\subsubsection{The geometry of $\Sigma$ and its tubular neighborhood}

We endow $\Sigma$ with the Riemannian metric inherited from the embedding into the ambient Euclidean space $\R^3$.  The projection onto the tangent space is $\Pi_\Sigma = I - \nu_\Sigma \otimes \nu_\Sigma : \Sigma \to \R^{3 \times 3}_{\m{sym}}$.  We denote the intrinsic gradient, covariant derivative, divergence, and Laplacian on $\Sigma$ by  $\nab_\Sigma$, $D_\Sigma$, $\diverge_\Sigma$, and $\Delta_\Sigma = \diverge_\Sigma \nab_\Sigma$, respectively.  The shape operator $\mathcal{S}_\Sigma : T\Sigma \to T\Sigma$ is given as usual by $\mathcal{S}_\Sigma = -D_\Sigma \nu_\Sigma$. 

Since $\Sigma$ is compact, we may select a normal injectivity radius $\m{r}_\Sigma >0$ such that the normal map $\m{N} : \Sigma \times (-\m{r}_\Sigma,\m{r}_\Sigma) \to \R^3$ defined by 
$\m{N}(m,s) = m + s \nu_\Sigma(m)$ is a smooth diffeomorphism onto its image.  The image $\m{N}(\Sigma \times (-\m{r}_\Sigma,\m{r}_\Sigma)) \subset \R^3$ is a tubular neighborhood of $\Sigma$ in which $\m{N}(\Sigma \times \{s\})$ is the set of points of signed distance $s$ to $\Sigma$ and the map $m + s\nu_\Sigma(m) \mapsto m$ is the nearest-point projection onto $\Sigma$. Differentiable scalar functions $f$ and vector fields $u$ on $\Sigma$ may then be lifted to differentiable maps $\bar{f}$ and $\bar{u}$ defined in this tubular neighborhood, and then we have the formulas 
\begin{equation}
 \nab_\Sigma f = \Pi_\Sigma \nab \bar{f} \vert_{\Sigma} \text{ and } \diverge_\Sigma u = \tr(\Pi_\Sigma \nab \bar{u})\vert_{\Sigma}.
\end{equation}

Given a continuous function $\zeta : \Sigma \to (0,\m{r}_\Sigma)$, we define the open set 
\begin{equation}\label{omega_zeta_def}
 \Omega_\Sigma[\zeta] = \{ m + s \nu_\Sigma(m) \st m \in \Sigma \text{ and } 0 < s < \zeta(m)\},
\end{equation}
for which we have the disjoint union $\p \Omega_\Sigma[\zeta] = \Sigma \amalg \Sigma[\zeta]$ for 
\begin{equation}\label{sigma_zeta_def}
 \Sigma[\zeta] = \{ m + \zeta(m) \nu_\Sigma(m) \st m \in \Sigma\}.
\end{equation}
We will employ sets of the form $\Omega_\Sigma[\zeta]$ as the domains for fluids lying above the planetary body $\mathcal{B}$.  In this context the surface $\Sigma[\zeta]$ corresponds to the ``upper'' free boundary of the fluid.

\subsubsection{Rotating and co-rotating formulations of the fluid equations}

Fix an angular velocity matrix  $A \in \R^{3 \times 3}_{\m{asym}}$ satisfying \eqref{principal_axis_A} and consider the corresponding one-parameter rotation subgroup $R : \R \to SO(3)$ given by $R(t) = \exp(t A)$.  The rotating planetary body is then given for $t \in \R$ by $\mathcal{B}_t  = R(t) \mathcal{B}$ with rotating surface $\Sigma_t = R(t) \Sigma$.  We will write $\nu_t = \nu_{\Sigma_t} = R(t) \nu_{\Sigma} \circ R^T(t)$ for the unit normal field on $\Sigma_t$. 

To describe the fluid evolving atop the body we introduce a function $\zeta : \Sigma \times [0,\infty) \to (0, \m{r}_\Sigma)$ and by minor abuse of notation write $\Omega_\Sigma[\zeta]$ and $\Sigma[\zeta]$ as in \eqref{omega_zeta_def} and \eqref{sigma_zeta_def} with the understanding that $\zeta(\cdot,t)$ is used to determine these sets.  The idea is that $\Omega_\Sigma[\zeta]$ describes the fluid domain relative to $\mathcal{B}$ itself, not the rotating set $\mathcal{B}_t$.  This then requires that the fluid domain relative to $\mathcal{B}_t$ is given by $\Omega_t[\zeta] = R(t) \Omega_{\Sigma}[\zeta]$ with upper free surface $\Sigma_t[\zeta] = R(t) \Sigma[\zeta]$.  The unit normal at $\Sigma[\zeta]$ is given by 
\begin{equation}
\nu[\zeta] =(\nu_\Sigma-(I-\zeta\mathcal{S}_\Sigma)^{-1}\nab_\Sigma\zeta) /
 \sqrt{1+\abs{(I-\zeta\mathcal{S}_\Sigma)^{-1}\nab_\Sigma\zeta}^{2}}
\end{equation}
and then the unit normal to $\Sigma_t[\zeta]$ is $R(t) \nu[\zeta] \circ R^T(t)$.

We model a fluid lying over the rotating planetary body $\mathcal{B}_t$ by introducing the following fluid variables for $t \ge 0$:  the density is $\bar{\rho}(\cdot,t) : \Omega_t[\zeta] \to (0,\infty)$, the velocity field is $\bar{v}(\cdot,t) : \Omega_t[\zeta] \to \R^3$; in the incompressible case the pressure is $\bar{p}(\cdot,t) : \Omega_t[\zeta] \to \R$; and, in the compressible case the temperature is $\bar{\theta}(\cdot,t) : \Omega_t[\zeta] \to (0,\infty)$.  We further assume that $P_{\m{ext}}(\cdot,t) : \Sigma[\zeta] \to \R$, $T_{\m{ext}}(\cdot,t) : \Sigma[\zeta] \to \R^{3 \times 3}_{\m{sym}}$,  $H_{\m{ext},+}(\cdot,t) : \Sigma[\zeta] \to \R$, and $H_{\m{ext},-}(\cdot,t) : \Sigma \to \R$.  The external pressure and stress act on the fluid along $\Sigma_t[\zeta]$ via 
\begin{equation}
 \bar{P}_{\m{ext}}(y,t) =  P_{\m{ext}}(R^T(t)y,t) \text{ and }  \bar{T}_{\m{ext}}(y,t) = R(t) T_{\m{ext}}(R^T(t) y,t) R^T(t),
\end{equation}
and in the compressible case the incoming heat fluxes on $\Sigma_t[\zeta]$ and $\Sigma_t$ are
\begin{equation}
 \bar{H}_{\m{ext},\pm}(y,t) =  H_{\m{ext},\pm}(R^T(t)y,t).
\end{equation}
The gravitational field in $\Omega_t[\zeta]$ is $-R(t) \nab \varphi_{\mathcal{B}} \circ R^T(t)$.

We view the unit normal $\nu_\Sigma$ as being naturally extended into the tubular neighborhood of $\Sigma$ so that it is constant along the normal fibers $(-\m{r}_\Sigma,\m{r}_\Sigma) \ni s \mapsto m + s \nu_\Sigma(m) \in \R^3$.  In turn, this allows us to view $\nu_t$ as being defined in all of $\Omega_t[\zeta]$ and constant along the normal fibers.  As we discussed in the introduction, we then assume that $O_{\nu_t}(3)$ is the effective symmetry group of the fluid along this fiber.  We write $M_t = \nu_t \otimes \nu_t$ and $\Pi_t = I - M_t$, and in specifying the stress we will write  
\begin{equation}
 \sg_{\tau,t} \bar{v} = \Pi_t \sg \bar{v} \Pi_t \in \R^{3 \times 3}_{\m{sym}}, \mathring{\sg}_{\tau,t} \bar{v} = \sg_{\tau,t} \bar{v} - \hal \tr(\sg_{\tau,t} \bar{v}) \Pi_t \in \R^{3 \times 3}_{\m{sym,0}}, d_t = \Pi_t \sg \bar{v} \nu_t \in \R^3, \text{ and } \delta_t = \nu_t \cdot \sg \bar{v} \nu_t \in \R.
\end{equation}
Then in the incompressible case the stress tensor in the fluid is 
\begin{equation}
 T_{\m{inc},t} = -\bar{p} I +  \mu \mathring{\sg}_{\tau,t} \bar{v} + \alpha (d_t \otimes \nu_t + \nu_t \otimes d_t)  - \frac{\beta}{2} \delta_t \Pi_t + \beta  \delta_t M_t,
\end{equation}
where the viscosity parameters satisfy  $\mu, \alpha,\beta \ge 0$.  In the compressible case the stress is
\begin{equation}
 T_{\m{cmp},t} =-P(\bar{\rho}, \bar{\theta}) I +  \mu \mathring{\sg}_{\tau,t} \bar{v} + \alpha  (d_t \otimes \nu_t + \nu_t \otimes d_t)  + (\beta_\tau  \tr(\sg_{\tau,t} \bar{v}) + \gamma_\tau  \delta_t) \Pi_t + (\beta_n \tr(\sg_{\tau,t} \bar{v}) + \gamma_n  \delta_t) M_t,
\end{equation}
where the viscosity parameters satisfy the bounds $\mu,\alpha, \beta_\tau, \gamma_n  \ge 0$ and $4\beta_\tau  \gamma_n  \ge (\gamma_\tau  + \beta_n)^2$.  Also in the compressible case, the heat flux is given by
\begin{equation}
 \bar{q}_t = -\kappa_\tau \Pi_t \nab \bar{\theta} - \kappa_n M_t \nab \bar{\theta}.
\end{equation}

The equations governing the dynamics of an incompressible fluid with $O_{\nu_t}(3)$-equivariance in $\Omega_t[\zeta]$ at each time $t\ge 0$ are then given by 
\begin{equation}\label{NS_inc_rotating}
\begin{cases}
 \p_t \bar{\rho} + \bar{v}\cdot \nab \bar{\rho} = 0 &\text{in } \Omega_t[\zeta] \\
 \diverge \bar{v} = 0 &\text{in } \Omega_t[\zeta] \\
 \bar{\rho}(\p_t \bar{v} + \bar{v}\cdot \nab \bar{v}) = \diverge  T_{\m{inc},t} - \bar{\rho} R \nab \varphi_{\mathcal{B}} \circ R^T  &\text{in } \Omega_t[\zeta] \\
 T_{\m{inc},t} (R \nu[\zeta]\circ R^T) = (\bar{T}_{\m{ext}} - \bar{P}_{\m{ext}} I) (R \nu[\zeta]\circ R^T) &\text{on } \Sigma_t[\zeta] \\
  \p_t \zeta = ( R^T (\bar{v} - V_A)\circ \m{N}_t ) \cdot (\nu_\Sigma-(I-\zeta\mathcal{S}_\Sigma)^{-1}\nab_\Sigma\zeta)  &\text{on } \Sigma \\
 \Pi_t(T_{\m{inc},t} \nu_t - \lambda (\bar{v}- V_A)) = 0 \text{ and } (\bar{v}-V_A) \cdot \nu_t = 0 &\text{on } \Sigma_t,
\end{cases}
\end{equation}
where  $\m{N}_t(m) = R(t) \m{N}[\zeta](m) :=  R(t) \m{N}(m,\zeta(m,t))$.  Similarly, the equations for a compressible fluid with $O_{\nu_t}(3)$-equivariance are given by 
\begin{equation}\label{NS_comp_rotating}
\begin{cases}
 \p_t \bar{\rho} + \diverge(\bar{\rho} \bar{v}) = 0 &\text{in } \Omega_t[\zeta] \\
 \bar{\rho}(\p_t \bar{v} + \bar{v}\cdot \nab \bar{v}) = \diverge  T_{\m{cmp},t} - \bar{\rho} R \nab \varphi_{\mathcal{B}} \circ R^T  &\text{in } \Omega_t[\zeta] \\
 \bar{\rho} c_v(\bar{\rho},\bar{\theta}) (\p_t \bar{\theta} + \bar{v}\cdot \nab\bar{\theta}) + \diverge \bar{q}_t = -\bar{\rho}^2 \bar{\theta} \p_\rho\p_\theta \Psi(\bar{\rho},\bar{\theta}) \diverge \bar{v} &\text{in } \Omega_t[\zeta] \\
 T_{\m{cmp},t} (R \nu[\zeta] \circ R^T) = (\bar{T}_{\m{ext}} - \bar{P}_{\m{ext}} I) (R \nu[\zeta] \circ R^T) &\text{on } \Sigma_t[\zeta] \\
 \p_t \zeta = ( R^T (\bar{v} - V_A)\circ \m{N}_t ) \cdot (\nu_\Sigma-(I-\zeta\mathcal{S}_\Sigma)^{-1}\nab_\Sigma\zeta)  &\text{on } \Sigma \\
 -\bar{q}_t \cdot (R \nu[\zeta] \circ R^T) = \bar{H}_{\m{ext},+} &\text{on } \Sigma_t[\zeta] \\
 \Pi_t(T_{\m{cmp},t} \nu_t - \lambda (\bar{v}- V_A)) = 0 \text{ and } (\bar{v}-V_A) \cdot \nu_t = 0 &\text{on } \Sigma_t \\
 \bar{q}_t \cdot \nu_t = \bar{H}_{\m{ext},-} &\text{on } \Sigma_t.
\end{cases}
\end{equation}

It will be convenient to reformulate these equations in the co-rotating coordinate system in which $\mathcal{B}$ is fixed, i.e. in the fluid domain $\Omega_\Sigma[\zeta]$.  We write $\rho(\cdot,t), \theta(\cdot,t),p(\cdot,t) : \Omega_\Sigma[\zeta] \to \R$ and $v(\cdot,t) : \Omega_\Sigma[\zeta] \to \R^3$ 
via 
\begin{equation}
 \rho(x,t) = \bar{\rho}(R(t) x,t),  \theta(x,t) = \bar{\theta}(R(t) x,t),  p(x,t) = \bar{p}(R(t) x,t), \text{ and } v(x,t) = R^T(t)\bar{v}(R(t)x,t) - Ax.
\end{equation}
In addition, we write $M = \nu_\Sigma \otimes \nu_\Sigma$ and $\Pi = I - M$, and 
\begin{equation}
 \sg_{\tau} v = \Pi \sg v \Pi \in \R^{3 \times 3}_{\m{sym}}, \mathring{\sg}_{\tau} v = \sg_{\tau} v - \hal \tr(\sg_{\tau} v) \Pi \in \R^{3 \times 3}_{\m{sym,0}}, d = \Pi \sg v \nu_\Sigma \in \R^3, \text{ and } \delta = \nu_\Sigma \cdot \sg v \nu_\Sigma \in \R.
\end{equation}
Then in the incompressible case the stress tensor in the fluid is 
\begin{equation}
 T_{\m{inc}} = -p I +  \mu \mathring{\sg}_{\tau} v + \alpha (d \otimes \nu_{\Sigma} + \nu_\Sigma \otimes d)  - \frac{\beta}{2} \delta \Pi + \beta  \delta M,
\end{equation}
where the viscosity parameters satisfy  $\mu, \alpha,\beta \ge 0$.  In the compressible case the stress is
\begin{equation}
 T_{\m{cmp}} =-P(\rho, \theta) I +  \mu \mathring{\sg}_{\tau} v + \alpha  (d \otimes \nu_\Sigma + \nu_\Sigma \otimes d)  + (\beta_\tau  \tr(\sg_{\tau} v) + \gamma_\tau  \delta) \Pi + (\beta_n \tr(\sg_{\tau} v) + \gamma_n  \delta) M,
\end{equation}
where the viscosity parameters satisfy the bounds $\mu,\alpha, \beta_\tau, \gamma_n  \ge 0$ and $4\beta_\tau  \gamma_n  \ge (\gamma_\tau  + \beta_n)^2$.  Also in the compressible case, the heat flux is given by
\begin{equation}
 q = -\kappa_\tau \Pi \nab \theta - \kappa_n M \nab \theta.
\end{equation}

In the co-rotating coordinates, the incompressible system \eqref{NS_inc_rotating} rewrites as
\begin{equation}\label{NS_inc_corotating}
\begin{cases}
 \p_t \rho + v\cdot \nab \rho = 0 &\text{in } \Omega_\Sigma[\zeta] \\
 \diverge v = 0 &\text{in } \Omega_\Sigma[\zeta] \\
 \rho(\p_t v + v\cdot \nab v + 2A v ) = \diverge  T_{\m{inc}} - \rho \nab \varphi_{\mathcal{B}} - \rho \nab \varphi_{A}  &\text{in } \Omega_\Sigma[\zeta] \\
 T_{\m{inc}} \nu[\zeta] = (T_{\m{ext}} - P_{\m{ext}} I) \nu[\zeta] &\text{on } \Sigma[\zeta] \\
 \p_t \zeta = (v \circ \m{N}[\zeta]) \cdot (\nu_\Sigma-(I-\zeta\mathcal{S}_\Sigma)^{-1}\nab_\Sigma \zeta)  &\text{on } \Sigma \\
 \Pi(T_{\m{inc}} \nu_\Sigma - \lambda v) = 0 \text{ and } v \cdot \nu_\Sigma = 0 &\text{on } \Sigma.
\end{cases}
\end{equation}
We then have the energy-dissipation-power balance for the incompressible system \eqref{NS_inc_corotating}
\begin{equation}
 \frac{d}{dt} \mathcal{E} + \mathcal{D} = \mathcal{P},
\end{equation}
where the total energy is
\begin{equation}
 \mathcal{E} = \int_{\Omega_\Sigma[\zeta]} \left( \frac{\rho}{2} \abs{v}^2  + \rho \varphi_{\mathcal{B}} + \rho \varphi_A \right),
\end{equation}
the dissipation rate is
\begin{equation}
 \mathcal{D} = \int_{\Omega_\Sigma[\zeta]} \left( \frac{\mu}{2} \abs{\mathring{\sg}_\tau v }^2 + \alpha \abs{d}^2 + \frac{3\beta}{4} \delta^2 \right) + \int_{\Sigma} \lambda \abs{v}^2,
\end{equation}
and the mechanical power is
\begin{equation}
 \mathcal{P} =  \int_{\Sigma[\zeta]} (T_{\m{ext}} - P_{\m{ext}} I) \nu[\zeta] \cdot v.
\end{equation}

Similarly, the compressible system \eqref{NS_comp_rotating} rewrites as 
\begin{equation}\label{NS_comp_corotating}
\begin{cases}
 \p_t \rho + \diverge(\rho v) = 0 &\text{in } \Omega_\Sigma[\zeta] \\
 \rho(\p_t v + v\cdot \nab v + 2A v) = \diverge  T_{\m{cmp}} - \rho \nab \varphi_{\mathcal{B}} - \rho \nab \varphi_{A} &\text{in } \Omega_\Sigma[\zeta] \\
 \rho c_v(\rho,\theta) (\p_t \theta + v\cdot \nab\theta) + \diverge q = -\rho^2 \theta \p_\rho\p_\theta \Psi(\rho,\theta) \diverge v &\text{in } \Omega_\Sigma[\zeta] \\
 T_{\m{cmp}} \nu[\zeta] = (T_{\m{ext}} - P_{\m{ext}} I) \nu[\zeta] &\text{on } \Sigma[\zeta] \\
 \p_t \zeta = (v \circ \m{N}[\zeta]) \cdot (\nu_\Sigma-(I-\zeta\mathcal{S}_\Sigma)^{-1}\nab_\Sigma \zeta)  &\text{on } \Sigma \\
 -q \cdot \nu[\zeta] = H_{\m{ext},+} &\text{on } \Sigma[\zeta] \\
 \Pi(T_{\m{cmp}} \nu_\Sigma - \lambda v) = 0 \text{ and } v \cdot \nu_\Sigma = 0 &\text{on } \Sigma \\
 q \cdot \nu_\Sigma = H_{\m{ext},-} &\text{on } \Sigma.
\end{cases}
\end{equation}
Its  energy-dissipation-power-heating balance is
\begin{equation}
 \frac{d}{dt} \mathcal{E} + \mathcal{D} = \mathcal{P} + \mathcal{H},
\end{equation}
where the energy is
\begin{equation}
 \mathcal{E} = \int_{\Omega_\Sigma[\zeta]} \left( \frac{\rho}{2} \abs{v}^2  + \rho e(\rho,\theta) + \rho \varphi_{\mathcal{B}} + \rho \varphi_A \right),
\end{equation}
the dissipation rate is
\begin{equation}
 \mathcal{D} =  \int_{\Omega_\Sigma[\zeta]} \left( \frac{\mu}{2} \abs{\mathring{\sg}_\tau v }^2 + \alpha \abs{d}^2 + \frac{\beta_\tau}{2} \abs{\tr(\sg_\tau v)}^2 + \frac{\gamma_\tau + \beta_n}{2}\tr(\sg_\tau v)\delta + \frac{\gamma_n}{2} \delta^2 \right) + \int_{\Sigma} \lambda \abs{v}^2,
\end{equation}
and the mechanical power and incoming heat flux are
\begin{equation}
 \mathcal{P} =  \int_{\Sigma[\zeta]} (T_{\m{ext}} - P_{\m{ext}} I) \nu[\zeta] \cdot v
\quad \text{and} \quad
 \mathcal{H} = \int_{\Sigma} H_{\m{ext},-}   + \int_{\Sigma[\zeta]} H_{\m{ext},+} .
\end{equation}

\subsection{Normal cylindrical coordinates}

In order to perform asymptotic analysis of the problems \eqref{NS_inc_corotating} and \eqref{NS_comp_corotating} it will be convenient to reformulate them in a new coordinate system.  In doing so we will need to work with several vector bundles (always real), so we now begin by establishing some vector bundle notation and reviewing some constructions.

\subsubsection{Vector bundle reminders}

Consider a vector bundle $E$ over a base manifold $B$ with fibers written $E_b$ for $b \in B$.  In order to preserve the symbol $\Gamma$ for other uses, we will employ the slightly non-standard notation $\Sec(E)$ to denote the vector space of sections of $E$.  A covariant derivative on $E$ will be written $\nabla^E$ when it is necessary to emphasize the dependence on $E$.  If $F$ is also a vector bundle over $B$, then we write $\L(E;F)$ for the linear homomorphism vector bundle over $B$ with fibers $\L(E;F)_b = \L(E_b;F_b)$, i.e. the fiber over $b \in B$ is the space of linear maps from $E_b$ to $F_b$, denoted $\L(E_b;F_b)$.  When $F =E$ we write $\L(E) = \L(E;E)$ for the endomorphism vector bundle over $B$.  Note that the fiberwise trace map $\tr : \L(E) \to B \times \R$ is a vector bundle map.  Now suppose that $E$ is equipped with a metric $g$.  A connection $\nab^E$ is $g$-compatible if it satisfies $X [g(u,v)] = g(\nab^E_X u,v) + g(u,\nab^E_X v)$ for all $X \in \Sec(TB)$ and $u,v \in \Sec(E)$.  If $M \in \Sec(\L(E))$, we define its transpose $M^T \in \Sec(\L(E))$ via the condition $g(Mu,v) = g(u,M^T v)$ for $u,v \in \Sec(E)$; in turn, we say $M$ is symmetric if $M = M^T$.  If $S \subset E$ is a smooth subbundle, we write $P_S \in \Sec(\L(E))$ for the $g$-orthogonal projection onto $S$. Then the $g$-compatible connection $\nabla^E$ naturally induces a metric-compatible connection on $S$ given by $\nabla^S_X u = P_S(\nabla^E_X u)$ for $u \in \Sec(S)$ and $X \in \Sec(TB)$.

Next, consider  a smooth map $f : A \to B$, where $A$ is another manifold.  The pullback bundle of $E$ by $f$, which is a smooth vector bundle over $A$, is denoted $f^\ast E = f^\ast(E)  = \{(a,e) \in A \times E \st f(a) = \pi(e)\}$ for $\pi : E \to B$ the canonical projection.  We will typically write the fiber identity $(f^\ast E)_a = E_{f(a)}$.  Given $u \in \Sec(E)$, the pullback to $f^\ast E$ is simply $f^\ast u = u \circ f$.  If $E$ is endowed with a connection $\nab^E$, then its pullback to $f^\ast E$ is given by $\nab^{f^\ast E}$, acting on pullbacks $f^\ast u \in \Sec(f^\ast E)$ via the formal chain rule $\nab^{f^\ast E}_X (f^\ast u) = f^\ast (\nab^E_{Tf X} u)$ and then extended to general sections in $\Sec(f^\ast E)$ by the Leibniz rule, employing the fact that such general sections can locally be written as a finite linear combination of pullbacks from $E$ with smooth coefficients.  Given $M \in \Sec(\L(E))$, its pullback is $f^\ast M \in \Sec(\L(f^\ast E))$ defined via $(f^\ast M)_a u = M_{f(a)} u$ for $u \in (f^\ast E)_a = E_{f(a)}$.  For such $M$ we also have the useful identity $\tr(f^\ast M) = f^\ast(\tr M)$.  If $E$ is equipped with a metric $g$, we endow $f^\ast E$ with the pullback metric $f^\ast g$ defined  by $(f^\ast g)_a(u,v) = g_{f(a)}(u,v)$ for $u,v \in (f^\ast E)_a = E_{f(a)}$.

\subsubsection{The cylindrical coordinate system and its tangent bundle}

\begin{figure}[ht]
    \centering
    \begin{tikzpicture}[scale=0.92]

        \begin{scope}[shift={(0,0)}]
            \def\R{4}
            \coordinate (BL) at ({( \R ) * cos(115)}, {-\R + \R * sin(115)});
            \coordinate (BR) at ({( \R ) * cos(65)}, {-\R + \R * sin(65)});
            \coordinate (TL) at ({( \R ) * cos(115)}, {-\R + \R * sin(115) + 3.5});
            \coordinate (TR) at ({( \R ) * cos(65)}, {-\R + \R * sin(65) + 3.2});
            
            \def\fluidpathref{ (BL) arc (115:65:\R) -- (TR) 
                .. controls ({( \R ) * cos(85)}, {-\R + \R * sin(85) + 2.2}) 
                and ({( \R ) * cos(95)}, {-\R + \R * sin(95) + 3.7}) .. (TL) -- cycle }
            
            \fill[cyan!10] \fluidpathref;
            
            \begin{scope}
                \clip \fluidpathref;
                \foreach \a in {105, 90, 75} {
                    \draw[dashed, gray, thick] ({( \R ) * cos(\a)}, {-\R + \R * sin(\a)}) -- ++(0, 5);
                }
            \end{scope}
            
            \draw[thick] (BL) arc (115:65:\R) node[right] {$\Sigma \times \{0\}$};
            \draw[thick, blue] (TR) .. controls ({( \R ) * cos(85)}, {-\R + \R * sin(85) + 2.2}) 
                and ({( \R ) * cos(95)}, {-\R + \R * sin(95) + 3.7}) .. node[pos=0.5, above=2pt] {$\eta(m,t)$} (TL);
            
            \node at (0, -0.4) {\large $\Gamma_\Sigma[\eta]$};
        \end{scope}

        \draw[->, thick, >=stealth] (2.8, 1.6) to[out=20, in=160] 
            node[midway, above, align=center] {$\m{N}_\ep(m,z) =$ \\[-2pt] $m + \ep z \nu_\Sigma(m)$} (7.7, 1.6);

        \begin{scope}[shift={(10.5,0)}]
            \def\R{4}
            \coordinate (BL) at ({( \R ) * cos(115)}, {-\R + \R * sin(115)});
            \coordinate (BR) at ({( \R ) * cos(65)}, {-\R + \R * sin(65)});
            \coordinate (TL) at ({( \R+3.5 ) * cos(115)}, {-\R + (\R+3.5) * sin(115)});
            \coordinate (TR) at ({( \R+3.2 ) * cos(65)}, {-\R + (\R+3.2) * sin(65)});
            
            \def\fluidpathphys{ (BL) arc (115:65:\R) -- (TR)
                .. controls ({( \R+2.2 ) * cos(85)}, {-\R + (\R+2.2) * sin(85)}) 
                and ({( \R+3.7 ) * cos(95)}, {-\R + (\R+3.7) * sin(95)}) .. (TL) -- cycle }
                
            \fill[cyan!10] \fluidpathphys;
            
            \begin{scope}
                \clip \fluidpathphys;
                \foreach \a in {105, 90, 75} {
                    \draw[dashed, gray, thick] ({( \R ) * cos(\a)}, {-\R + \R * sin(\a)}) -- ++(\a: 5);
                }
            \end{scope}
                
            \draw[thick] (BL) arc (115:65:\R) node[right] {$\Sigma$};
            \draw[thick, blue] (TR) .. controls ({( \R+2.2 ) * cos(85)}, {-\R + (\R+2.2) * sin(85)}) 
                and ({( \R+3.7 ) * cos(95)}, {-\R + (\R+3.7) * sin(95)}) .. node[pos=0.5, above=2pt] {$\Sigma[\ep\eta]$} (TL);
            
            \node at (0, -0.4) {\large $\Omega_\Sigma[\ep\eta]$};
        \end{scope}

    \end{tikzpicture}
    \caption{The tubular neighborhood mapping $\m{N}_\ep$ from the cylindrical coordinate system $\Gamma_\Sigma[\eta]$ (left) to the physical domain $\Omega_\Sigma[\ep \eta]$ (right). The mapping transforms the vertical fibers over $\Sigma$ into the fanned normal fibers of the physical space.}
    \label{fig:domain_mapping_simple}
\end{figure}
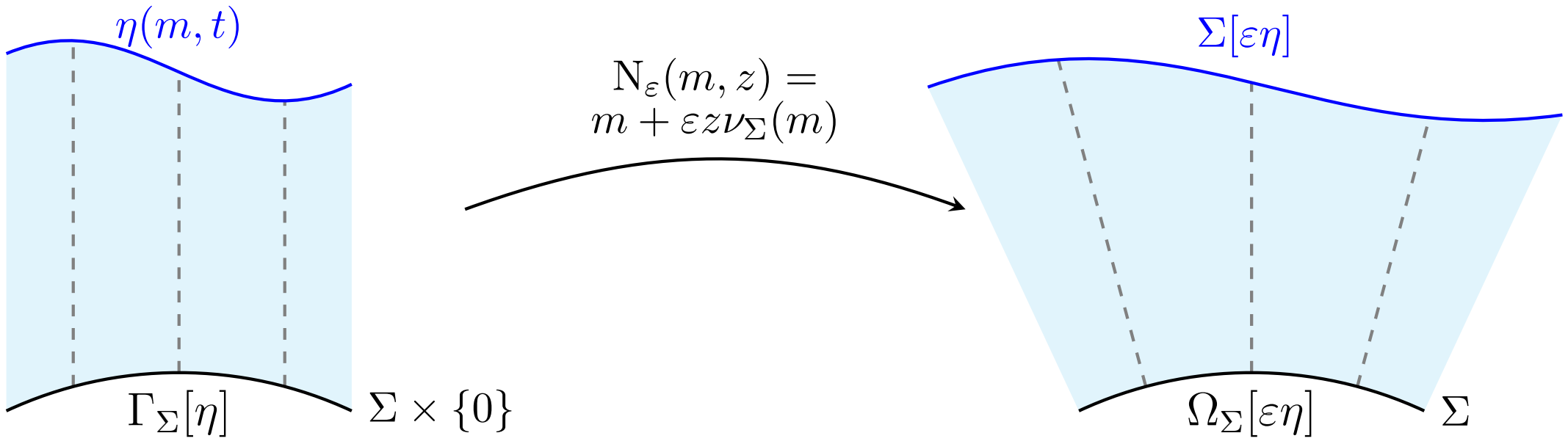

We saw above that the map $\m{N} : \Sigma \times (-\m{r}_\Sigma,\m{r}_\Sigma) \to \R^3$ is a smooth diffeomorphism onto its image; we refer to the set $\Sigma \times (-\m{r}_\Sigma,\m{r}_\Sigma)$ as the normal cylindrical coordinate system associated to its image under $\m{N}$, which is a tubular neighborhood of $\Sigma$ in $\R^3$.  For the purposes of computing asymptotic limits it will be convenient to reformulate the systems \eqref{NS_inc_corotating} and \eqref{NS_comp_corotating} in this cylindrical coordinate system.  To this end we introduce a unitless depth parameter $\ep >0$ and consider $\zeta = \ep \eta$ for $\eta : \Sigma \times [0,\infty) \to (0,\infty)$, which we assume is bounded so that $\norm{\ep \eta}_{L^\infty} < \m{r}_\Sigma$ for $0 < \ep < \ep_\eta$.  In turn, this allows us to define $\m{N}_\ep : \Sigma \times \R \to \R^3$ via $\m{N}_\ep(m,z) = m + \ep z \nu_\Sigma(m)$ as well as the cylindrical set 
\begin{equation}
 \Gamma_\Sigma[\eta]  =  \{ (m,z) \st m \in \Sigma \text{ and } 0 < z < \eta(m,t) \} \subset \Sigma \times \R.
\end{equation}
Then $\m{N}_\ep : \Gamma_\Sigma[\eta] \to \Omega_\Sigma[\ep \eta]$ is a smooth diffeomorphism for all $0 < \ep < \ep_\eta$.  See Figure \ref{fig:domain_mapping_simple} for a depiction of these spaces and the map $\m{N}_\ep$.

The manifold $\Sigma$ comes equipped with the metric $g_\Sigma$ inherited from its embedding into $\R^3$, and we write $g_\R$ for the standard Euclidean metric on $\R$.  Then the cylindrical coordinate manifold $\Sigma \times \R$ as well as its submanifold $\Gamma_\Sigma[\eta]$ naturally inherit the product metric, which we denote by $g_\Sigma \oplus g_\R$.  In particular, this induces an orthogonal direct sum decomposition of the tangent bundle into subbundles:
\begin{equation}
 T \Gamma_\Sigma[\eta] = T^{\tau} \Gamma_\Sigma[\eta] \oplus T^{n} \Gamma_\Sigma[\eta] := \ker(d\pi_\R) \oplus \ker(d\pi_\Sigma),
\end{equation}
where $\pi_\Sigma: \Sigma \times \R \to \Sigma$ and $\pi_\R: \Sigma \times \R \to \R$ are the canonical projections.  Given $u \in T_p \Gamma_\Sigma[\eta]$ we will write $u  = u^{\tau} + u^{n}$ for the decomposition relative to this horizontal and vertical splitting.

The derivative map $T \m{N}_\ep : T\Gamma_\Sigma[\eta] \to T \Omega_\Sigma[\ep\eta]$ has a particularly nice structure with respect to the above orthogonal decomposition.  To see this it is convenient to first write $Q_\ep  = \pi_\Sigma \circ \m{N}_\ep^{-1} : \Omega_\Sigma[\ep \eta] \to \Sigma$ and note that this is the nearest-point projection.   This then induces an orthogonal direct sum decomposition 
\begin{equation}
 T\Omega_\Sigma[\ep \eta] =  T^{\tau} \Omega_\Sigma[\ep \eta] \oplus T^{n} \Omega_\Sigma[\ep \eta] = Q_\ep^\ast(T\Sigma) \oplus (Q_\ep^\ast(T\Sigma))^\bot, 
\end{equation}
where for $x\in \Omega_\Sigma[\ep \eta]$ we have the fiber identities $T^{\tau}_x \Omega_\Sigma[\ep \eta] = T_{Q_\ep(x)} \Sigma$ and $T^{n}_x \Omega_\Sigma[\ep \eta] = \R \nu_\Sigma(Q_\ep(x))$.  Then for $p = (m,z) \in \Gamma_\Sigma[\eta]$ we have that $T_p \m{N}_\ep : T^{\tau}_p\Gamma_\Sigma[\eta] \oplus T^{n}_p\Gamma_\Sigma[\eta] \to T^{\tau}_{\m{N}_\ep(p)} \Omega_\Sigma[\ep\eta] \oplus T^{n}_{\m{N}_\ep(p)} \Omega_\Sigma[\ep\eta] = T_m \Sigma \oplus \R \nu_\Sigma(m)$ enjoys the simple block-diagonal form 
\begin{equation}
 T_p \m{N}_\ep = 
\begin{pmatrix}
 (I - \ep z \mathcal{S}_{\Sigma}(m)) & 0 \\
 0 & \ep
\end{pmatrix}
\end{equation}
where $\mathcal{S}_\Sigma(m) : T_m \Sigma  \to T_m \Sigma$ is the fiberwise action of the usual shape operator.  Shrinking $\ep_\eta$ if necessary, we may assume that for all $0 < \ep < \ep_\eta$, $m \in \Sigma$, and $0 < z < \eta(m,t)$ we have that $I - \ep z \mathcal{S}_\Sigma(m)$ is invertible.

\subsubsection{The pullback of $T \Omega_\Sigma[\ep \eta]$}

There is another natural vector bundle over $\Gamma_\Sigma[\eta]$ that we must consider, namely the pullback of the bundle $T \Omega_\Sigma[\ep\eta]$ by $\m{N}_\ep$.  Recall that this is denoted by $\m{N}_\ep^\ast(T \Omega_\Sigma[\ep \eta])$ and is defined with the fiber over $p = (m,z) \in \Gamma_\Sigma[\eta]$ given by $T_{\m{N}_\ep(p)} \Omega_\Sigma[\ep \eta]$.  The metric on $\Omega_\Sigma[\ep \eta]$ is the restriction of the standard Euclidean metric in $\R^3$.  We then endow the pullback bundle $\m{N}_\ep^\ast(T \Omega_\Sigma[\ep \eta])$ with the pullback of this metric.  As the following proposition shows, this pullback bundle is canonically isometrically isomorphic to the tangent bundle of $\Gamma_\Sigma[\eta]$.

\begin{prop}\label{bundle_identification}
Let $0 < \ep < \ep_\eta$.  Then the map $\mathcal{I} : T \Gamma_\Sigma[\eta] \to \m{N}_\ep^\ast(T \Omega_\Sigma[\ep \eta])$ defined on the fibers over $p = (m,z) \in \Gamma_\Sigma[\eta]$ by 
\begin{equation}
 T_p \Gamma_\Sigma[\eta] \ni u^{\tau} + u^{n} \mapsto \left( p, d\pi_\Sigma(u^{\tau}) + d\pi_\R(u^{n}) \nu_\Sigma(m) \right) \in \m{N}_\ep^\ast(T \Omega_\Sigma[\ep \eta])_p
\end{equation}
is an isometric isomorphism of vector bundles over $\Gamma_\Sigma[\eta]$.  
\end{prop}

\begin{proof}
Let $p = (m,z) \in \Gamma_\Sigma[\eta]$. Recall that the fiber of $\m{N}_\ep^\ast(T \Omega_\Sigma[\ep \eta])$ at $p$ is $T_{\m{N}_\ep(p)} \R^3 \simeq \R^3$, equipped with the standard Euclidean inner product $\ip{ \cdot, \cdot}_{\R^3}$,  and that the fiber of the domain bundle is $T_p \Gamma_\Sigma[\eta] = T^{\tau}_p \Gamma_\Sigma[\eta] \oplus T^{n}_p \Gamma_\Sigma[\eta]$, equipped with the product metric $g_\Sigma \oplus g_\R$.

We first aim to show that $\mathcal{I}$ is a vector bundle isomorphism.  This map clearly preserves the base point and is linear on each fiber, and is thus a smooth bundle map.   Since $T^{\tau}_p \Gamma_\Sigma[\eta] = \ker(d\pi_\R)$, the differential $d\pi_\Sigma: T^{\tau}_p \Gamma_\Sigma[\eta] \to  T_m \Sigma$ is an isomorphism.  Similarly, $d\pi_\R$ maps $T^{n}_p \Gamma_\Sigma[\eta] = \ker(d\pi_\Sigma)$ isomorphically onto $\R$.  Thus, the image of the linear map on the fiber is $T_m\Sigma \oplus \R \nu_\Sigma(m) = \R^3$, and we deduce from this that $\mathcal{I}$ is indeed a vector bundle isomorphism.

Next, we prove that $\mathcal{I}$ is an isometry.  Let $u, v \in T_p\Gamma_\Sigma[\eta]$,  and decompose them into $u = u^{\tau} + u^{n}$ and $v = v^{\tau} + v^{n}$. We then compute
\begin{equation}
 (g_\Sigma \oplus g_\R)(u, v) = g_\Sigma(d\pi_\Sigma(u^{\tau}), d\pi_\Sigma(v^{\tau})) + d\pi_\R(u^{n}) d\pi_\R(v^{n}).
\end{equation}
Write $\mathcal{I}(u)$ and $\mathcal{I}(v)$ for the vector component of $\mathcal{I}(u)$ and $\mathcal{I}(v)$; then
\begin{multline}
 \ip{ \mathcal{I}(u), \mathcal{I}(v) }_{\R^3} = \ip{d\pi_\Sigma(u^{\tau}) + d\pi_\R(u^{n}) \nu_\Sigma(m), \; d\pi_\Sigma(v^{\tau}) + d\pi_\R(v^{n}) \nu_\Sigma(m) }_{\R^3} \\
= \ip{d\pi_\Sigma(u^{\tau}) , d\pi_\Sigma(v^{\tau}) }_{\R^3} +  d\pi_\R(u^{n}) d\pi_\R(v^{n})
= g_\Sigma(d\pi_\Sigma(u^{\tau}), d\pi_\Sigma(v^{\tau})) + d\pi_\R(u^{n}) d\pi_\R(v^{n}).
\end{multline}
Combining these identities, we deduce that $\ip{ \mathcal{I}(u), \mathcal{I}(v) }_{\R^3} = (g_\Sigma \oplus g_\R)(u, v)$ and conclude that $\mathcal{I}$ is indeed an isometry.
\end{proof}

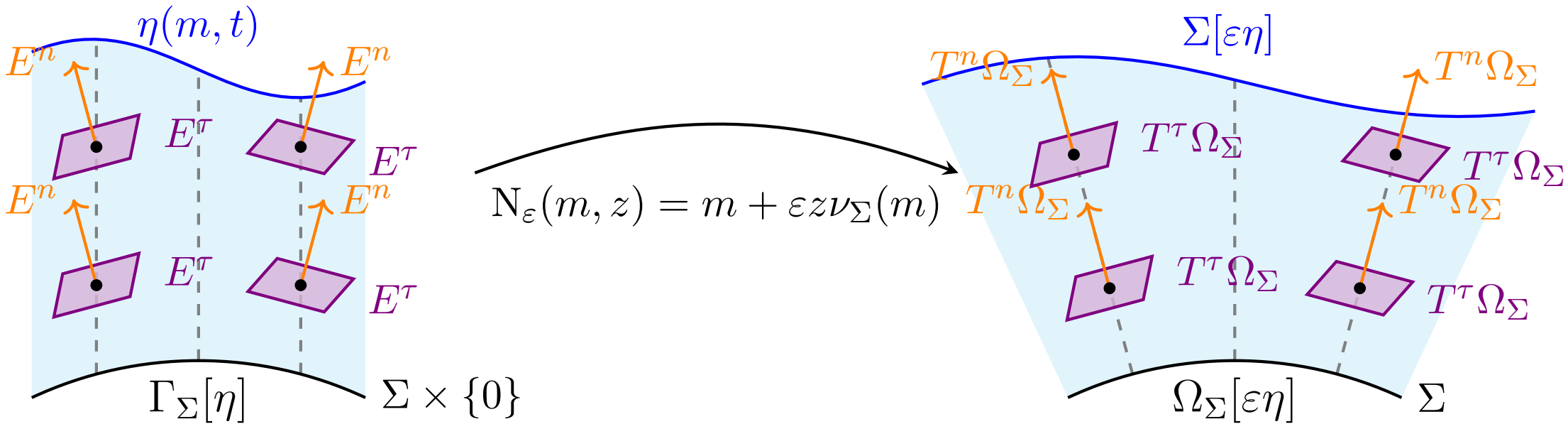
\begin{figure}[ht]
    \centering
    \begin{tikzpicture}[scale=0.92]
        
        \newcommand{\drawBundle}[5]{
            \begin{scope}[shift={(#1)}, rotate=#2-90]
                \filldraw[violet!30, draw=violet, thick, fill opacity=0.8] 
                    (-0.5, -0.2) -- (0.3, -0.2) -- (0.5, 0.2) -- (-0.3, 0.2) -- cycle;
                \node[violet, right] at (0.55, 0) {#3};
            \end{scope}
            \draw[->, thick, orange] (#1) -- ++(#2:0.9) node[#5, orange] {#4};
            \filldraw (#1) circle (1.5pt);
        }

        \begin{scope}[shift={(0,0)}]
            \def\R{4}
            \coordinate (BL) at ({( \R ) * cos(115)}, {-\R + \R * sin(115)});
            \coordinate (BR) at ({( \R ) * cos(65)}, {-\R + \R * sin(65)});
            \coordinate (TL) at ({( \R ) * cos(115)}, {-\R + \R * sin(115) + 3.5});
            \coordinate (TR) at ({( \R ) * cos(65)}, {-\R + \R * sin(65) + 3.2});
            
            \def\fluidpathref{ (BL) arc (115:65:\R) -- (TR) 
                .. controls ({( \R ) * cos(85)}, {-\R + \R * sin(85) + 2.2}) 
                and ({( \R ) * cos(95)}, {-\R + \R * sin(95) + 3.7}) .. (TL) -- cycle }
            
            \fill[cyan!10] \fluidpathref;
            
            \begin{scope}
                \clip \fluidpathref;
                \foreach \a in {105, 90, 75} {
                    \draw[dashed, gray, thick] ({( \R ) * cos(\a)}, {-\R + \R * sin(\a)}) -- ++(0, 5);
                }
            \end{scope}
            
            \draw[thick] (BL) arc (115:65:\R) node[right] {$\Sigma \times \{0\}$};
            \draw[thick, blue] (TR) .. controls ({( \R ) * cos(85)}, {-\R + \R * sin(85) + 2.2}) 
                and ({( \R ) * cos(95)}, {-\R + \R * sin(95) + 3.7}) .. node[pos=0.5, above=2pt] {$\eta(m,t)$} (TL);
            
            \coordinate (P105_1) at ({( \R ) * cos(105)}, {-\R + \R * sin(105) + 0.9});
            \coordinate (P105_2) at ({( \R ) * cos(105)}, {-\R + \R * sin(105) + 2.3});
            \drawBundle{P105_1}{105}{$E^\tau$}{$E^n$}{left}
            \drawBundle{P105_2}{105}{$E^\tau$}{$E^n$}{left}

            \coordinate (P75_1) at ({( \R ) * cos(75)}, {-\R + \R * sin(75) + 0.9});
            \coordinate (P75_2) at ({( \R ) * cos(75)}, {-\R + \R * sin(75) + 2.3});
            \drawBundle{P75_1}{75}{$E^\tau$}{$E^n$}{right}
            \drawBundle{P75_2}{75}{$E^\tau$}{$E^n$}{right}
            
            \node at (0, -0.4) {\large $\Gamma_\Sigma[\eta]$};
        \end{scope}

        \draw[->, thick, >=stealth] (2.8, 1.9) to[out=20, in=160] 
            node[midway, below=12pt] {$\m{N}_\ep(m,z) = m + \ep z \nu_\Sigma(m)$} (7.7, 1.9);

        \begin{scope}[shift={(10.5,0)}]
            \def\R{4}
            \coordinate (BL) at ({( \R ) * cos(115)}, {-\R + \R * sin(115)});
            \coordinate (BR) at ({( \R ) * cos(65)}, {-\R + \R * sin(65)});
            \coordinate (TL) at ({( \R+3.5 ) * cos(115)}, {-\R + (\R+3.5) * sin(115)});
            \coordinate (TR) at ({( \R+3.2 ) * cos(65)}, {-\R + (\R+3.2) * sin(65)});
            
            \def\fluidpathphys{ (BL) arc (115:65:\R) -- (TR)
                .. controls ({( \R+2.2 ) * cos(85)}, {-\R + (\R+2.2) * sin(85)}) 
                and ({( \R+3.7 ) * cos(95)}, {-\R + (\R+3.7) * sin(95)}) .. (TL) -- cycle }
                
            \fill[cyan!10] \fluidpathphys;
            
            \begin{scope}
                \clip \fluidpathphys;
                \foreach \a in {105, 90, 75} {
                    \draw[dashed, gray, thick] ({( \R ) * cos(\a)}, {-\R + \R * sin(\a)}) -- ++(\a: 5);
                }
            \end{scope}
                
            \draw[thick] (BL) arc (115:65:\R) node[right] {$\Sigma$};
            \draw[thick, blue] (TR) .. controls ({( \R+2.2 ) * cos(85)}, {-\R + (\R+2.2) * sin(85)}) 
                and ({( \R+3.7 ) * cos(95)}, {-\R + (\R+3.7) * sin(95)}) .. node[pos=0.5, above=2pt] {$\Sigma[\ep\eta]$} (TL);
            
            \coordinate (Q105_1) at ({( \R+0.9 ) * cos(105)}, {-\R + (\R+0.9) * sin(105)});
            \coordinate (Q105_2) at ({( \R+2.3 ) * cos(105)}, {-\R + (\R+2.3) * sin(105)});
            \drawBundle{Q105_1}{105}{$T^\tau\Omega_\Sigma$}{$T^n\Omega_\Sigma$}{left}
            \drawBundle{Q105_2}{105}{$T^\tau\Omega_\Sigma$}{$T^n\Omega_\Sigma$}{left}

            \coordinate (Q75_1) at ({( \R+0.9 ) * cos(75)}, {-\R + (\R+0.9) * sin(75)});
            \coordinate (Q75_2) at ({( \R+2.3 ) * cos(75)}, {-\R + (\R+2.3) * sin(75)});
            \drawBundle{Q75_1}{75}{$T^\tau\Omega_\Sigma$}{$T^n\Omega_\Sigma$}{right}
            \drawBundle{Q75_2}{75}{$T^\tau\Omega_\Sigma$}{$T^n\Omega_\Sigma$}{right}
            
            \node at (0, -0.4) {\large $\Omega_\Sigma[\ep\eta]$};
        \end{scope}

    \end{tikzpicture}
    \caption{Depictions of the pullback bundle $E = E^\tau \oplus E^n$ (left) and the ambient tangent bundle $T\Omega_\Sigma[\ep \eta] = T^\tau \Omega_\Sigma[\ep \eta] \oplus T^n \Omega_\Sigma[\ep \eta]$ (right).  The direct sum decompositions are orthogonal relative to the ambient metric in $\Omega_\Sigma[\ep \eta]$ and its pullback to $E$,  $g_E$.}
    \label{fig:bundle_isomorphism_3D}
\end{figure}

The key takeaway of this proposition is that the map $\mathcal{I}$ does not depend on $\ep$, which means that the vector bundles $\m{N}_{\ep_1}^\ast(T \Omega_\Sigma[\ep_1 \eta])$ and $\m{N}_{\ep_2}^\ast(T \Omega_\Sigma[\ep_2 \eta])$ are canonically isometrically isomorphic for all $0 < \ep_1,\ep_2 < \ep_\eta$.  We may thus unambiguously define the vector bundle $E$ over $\Gamma_\Sigma[\eta]$ via $E = \m{N}_{\ep}^\ast(T \Omega_\Sigma[\ep \eta])$ for any $0 < \ep < \ep_\eta$.     See Figure \ref{fig:bundle_isomorphism_3D} for a depiction of $E$.  We write $g_E$ for the pullback metric on $E$ and $\nab^E$ for the pullback of the standard Euclidean covariant derivative on $T \Omega_\Sigma[\ep \eta]$; it is a simple matter to check that $\nab^E$ is $g_E$-compatible.  Given $u \in \Sec(E)$, we define $D^E u \in \Sec(\L(E))$ via 
\begin{equation}
 (D^E u) v = \nab^E_{\mathcal{I}^{-1} v} u \text{ for all } v \in E, \text{ which means that }\mathcal{I}^{-1} v \in T \Gamma_\Sigma[\eta];
\end{equation}
in turn we write the symmetrization as $\sg^E u = (D^E u) + (D^E u)^T \in \Sec(\L(E))$, and we write the divergence as $\diverge^E u = \tr(D^E u) \in \Sec( \Gamma_\Sigma[\eta] \times \R)$ (this space is canonically identified with the smooth scalar functions on $\Gamma_\Sigma[\eta]$).

Note that Proposition \ref{bundle_identification} also tells us that the vector bundles $T \Gamma_\Sigma[\eta]$ and $E$ are isometrically isomorphic.  This affords us several advantages not available in the general theory of vector bundles.  First, it allows us to extend the definition of the divergence as follows.  Given $L \in \Sec(\L(E))$ we define $\diverge^E L \in \Sec(E)$ via 
\begin{equation}
 (\diverge^E L)_p = \sum_{i=1}^3 (\nab^E_{\mathcal{I}^{-1} e_i} L) e_i  = \sum_{i=1}^3 \left[\nab^E_{\mathcal{I}^{-1} e_i} (L e_i)   - L(\nab^E_{\mathcal{I}^{-1} e_i}e_i) \right]   
\end{equation}
for any local orthonormal frame $\{e_1,e_2,e_3\}$ of $E$ near $p \in \Gamma_\Sigma[\eta]$,  which one can check is independent of the choice of frame.

A second advantage of Proposition \ref{bundle_identification} is that it gives us a mechanism for computing gradients of scalar functions on $\Gamma_\Sigma[\eta]$ as a section of $E$.  Indeed, suppose $\varphi : \Gamma_\Sigma[\eta] \to \R$ is smooth.  Then we may uniquely define $\nab^E \varphi \in \Sec(E)$ via the identity 
\begin{equation}
 g_E( \nab^E \varphi,  \mathcal{I} v) = \br{d \varphi, v} \text{ for every } v \in \Sec(T \Gamma_\Sigma[\eta]),
\end{equation}
where $d \varphi \in \Sec(T^\ast \Gamma_\Sigma[\eta])$ is the usual differential one-form of $\varphi$.

The third advantage of Proposition \ref{bundle_identification} is that it provides an orthogonal direct sum decomposition of $E$:
\begin{equation}
 E = E^{\tau} \oplus E^{n} \text{ with } E^{\tau} = \mathcal{I} (T^{\tau} \Gamma_\Sigma[\eta]) \text{ and } E^{n} = \mathcal{I} (T^{n} \Gamma_\Sigma[\eta]),
\end{equation}
and for $p = (m,z) \in \Gamma_\Sigma[\eta]$ we have the fiber identities $E_p^{\tau} = T_m \Sigma$ and $E_p^{n} = \R \nu_\Sigma(m)$, where in both identities the spaces on the right are understood as subspaces of $\R^3= E_p$.  This decomposition is depicted in Figure \ref{fig:bundle_isomorphism_3D}.
Given $A_\tau \in \Sec(\L(E^\tau))$ and $A_n \in \Sec(\L(E^n))$ we will write $A_\tau \oplus A_n \in \Sec(\L(E))$ with its fiberwise action given by way of the decomposition $E_p = E_p^\tau \oplus E_p^n$.  We write $\nab^{E^\tau}$ and $\nab^{E^n}$ for the metric-compatible connections induced by $\nab^E$.  The former allows us to consider $u \in \Sec(E^\tau)$ and construct $D_\tau u, \sg_\tau u \in \Sec(\L(E^\tau))$ by $(D_\tau u)v = \nab^{E^\tau}_{\mathcal{I}^{-1} v} u$ for $v \in \Sec(E^\tau)$ and $\sg_\tau u = D_\tau u + (D_\tau u)^T$; in turn, this allows us to define the smooth function $\diverge_\tau u:= \tr(D_\tau u)$.  In the same vein, for $u \in \Sec(E^\tau)$ we define $D_n u \in \Sec(\L(E^n, E^\tau))$ via $(D_n u)v = \nab^{E^\tau}_{\mathcal{I}^{-1} v} u$ for $v \in \Sec(E^n)$.  Additionally, given $L \in \Sec(\L(E^\tau))$ we define $\diverge_\tau L \in \Sec(E^\tau)$ via 
\begin{equation}
 (\diverge_\tau L)_p = \sum_{i=1}^2 (\nab^{E^\tau}_{\mathcal{I}^{-1} e_i} L) e_i  = \sum_{i=1}^2 \left[\nab^{E^\tau}_{\mathcal{I}^{-1} e_i} (L e_i)   - L(\nab^{E^\tau}_{\mathcal{I}^{-1} e_i}e_i) \right]   
\end{equation}
for any local orthonormal frame $\{e_1,e_2\}$  of $E^\tau$ near $p \in \Gamma_\Sigma[\eta]$,  which again one can check is independent of the choice of frame.  Given a smooth function $\varphi : \Gamma_\Sigma[\eta] \to \R$, we define its tangential gradient $\nab_\tau \varphi \in \Sec(E^\tau)$ and its normal gradient $\nab_n \varphi \in \Sec(E^n)$ as the orthogonal projection of $\nab^E \varphi$ onto $E^\tau$ and $E^n$, respectively; equivalently, we have the defining identities $g_E(\nab_\tau \varphi, \mathcal{I} v) = \br{d \varphi, v}$ for every $v \in \Sec(T^\tau \Gamma_\Sigma[\eta])$ and $g_E(\nab_n \varphi, \mathcal{I} v) = \br{d \varphi, v}$ for every $v \in \Sec(T^n \Gamma_\Sigma[\eta])$.

By minor abuse of notation we write $\nu_\Sigma \in \Sec(E^n) \subset \Sec(E)$ via $(\nu_\Sigma)_p = \nu_\Sigma(m)$ for $p = (m,z) \in \Gamma_\Sigma[\eta]$.   In the same vein, we make a minor abuse of notation to write $\mathcal{S}_\Sigma \in \Sec(\L(E^\tau))$, defined by $(\mathcal{S}_\Sigma)_p = \mathcal{S}_\Sigma(m)$ for  $p = (m,z) \in \Gamma_\Sigma[\eta]$.  Both of these can be thought of as extending the objects from $\Sigma$ to $\Gamma_\Sigma[\eta]$ to be constant in the $z$ variable.    Standard properties of the shape operator show that $\mathcal{S}_\Sigma = \mathcal{S}_\Sigma^T$.   We also define the section  $\mathcal{M}_\ep \in \Sec(\L(E^\tau))$ via 
\begin{equation}
 (\mathcal{M}_\ep)_p = (I-\ep z \mathcal{S}_\Sigma(m))^{-1}  \in \L(T_m \Sigma) \text{ for } p =(m,z) \in \Gamma_\Sigma[\eta],
\end{equation}
which is well-defined by the restriction $0 < \ep < \ep_\eta$, as discussed above.  The symmetry of $\mathcal{S}_\Sigma(m)$ on $T_m \Sigma$ implies that $\mathcal{M}_\ep = \mathcal{M}_\ep^T$.  The following pair of lemmas provides useful identities related to these quantities.  The first deals with the role of $\mathcal{M}_\ep$.

\begin{lem}\label{Aep_properties}
Let $\mathcal{A}_\ep \in \Sec(\L(E))$ be given relative to the decomposition $E = E^\tau \oplus E^n$ as $\mathcal{A}_\ep = \mathcal{M}_\ep^{-1} \oplus \ep I_{E^n}$.  Then $\mathcal{A}_\ep$ is symmetric and invertible with $\mathcal{A}_\ep^{-1} \in \Sec(\L(E))$ given by $\mathcal{A}_\ep^{-1} = \mathcal{M}_\ep \oplus \ep^{-1} I_{E^n}$.  Moreover, we have the identity $T \m{N}_\ep = \mathcal{A}_\ep \circ \mathcal{I}$, which is well-defined since $E = \m{N}_\ep^\ast T\Omega_\Sigma[\ep \eta]$.
\end{lem}
\begin{proof}
The symmetry and invertibility of $\mathcal{A}_\ep$ follow from the corresponding properties of $\mathcal{M}_\ep$, and the formula for $\mathcal{A}_\ep^{-1}$ follows trivially.  To establish the identity $T \m{N}_\ep = \mathcal{A}_\ep \circ \mathcal{I}$, we evaluate both operators pointwise. Let $p = (m,z) \in \Gamma_\Sigma[\eta]$ and  $V \in T_p \Gamma_\Sigma[\eta]$ be decomposed as $V = V^{\tau} + V^{n}$.  Using the block-diagonal structure we computed above, we then find that
\begin{equation}
 T_p\m{N}_\ep(V) = \mathcal{M}_\ep^{-1} d\pi_\Sigma(V^{\tau}) + \ep d\pi_\R(V^{n}) \nu_\Sigma(m).
\end{equation}
On the other hand, the definition of  $\mathcal{I}$ requires $\mathcal{I}(V) = d\pi_\Sigma(V^{\tau}) + d\pi_\R(V^{n}) \nu_\Sigma(m)$, which is already decomposed into a horizontal vector in $E^\tau_p$ and a normal vector in $E^n_p$. Applying $\mathcal{A}_\ep$ then yields 
\begin{equation}
\mathcal{A}_\ep(\mathcal{I}(V)) = \mathcal{M}_\ep^{-1} d\pi_\Sigma(V^{\tau}) + \ep d\pi_\R(V^{n}) \nu_\Sigma(m).
\end{equation}
Since the latter two identities hold for all $V$, we deduce that $T \m{N}_\ep = \mathcal{A}_\ep \circ \mathcal{I}$.
\end{proof}

The second lemma  is a version of the classical Gauss and Weingarten formulas.

\begin{lem}\label{bundle_gauss_weingarten}
We have that $D^E \nu_\Sigma = - \mathcal{S}_\Sigma \oplus 0 \in \Sec(\L(E))$.
\end{lem}
\begin{proof}
We begin by defining the vector field $n_\Sigma$ over $\Omega_\Sigma[\ep \eta]$ via $n_\Sigma = \nu_\Sigma \circ \m{N}_\ep^{-1}$.  Since $n_\Sigma$ is constant along the normal rays $s \mapsto m + s \nu_\Sigma(m)$,  we have that $D n_\Sigma n_\Sigma =0$ in $\Omega_{\Sigma}[\ep \eta]$.  On the other hand, consider $x = \m{N}_\ep(m,z)$,  $X \in T_m \Sigma$, and $\gamma : (-\delta,\delta) \to \Sigma$ a smooth curve with $\gamma(0) = m$ and $\dot{\gamma}(0) =X$ we compute 
\begin{equation}
\left.\frac{d}{dt}\right\vert_{t=0} n_\Sigma(\m{N}_\ep(\gamma(t),z)) = \left.\frac{d}{dt}\right\vert_{t=0} \nu_\Sigma(\gamma(t)) = D \nu_\Sigma(m) X = - \mathcal{S}_\Sigma(m) X.
\end{equation}
However, 
\begin{equation}
 \left.\frac{d}{dt}\right\vert_{t=0} \m{N}_\ep(\gamma(t),z) =  \left.\frac{d}{dt}\right\vert_{t=0}(\gamma(t) + \ep z \nu_\Sigma(\gamma(t))) = (I - \ep z \mathcal{S}_\Sigma(m)) X,
\end{equation}
so 
\begin{equation}
D n_\Sigma(x)  (I - \ep z \mathcal{S}_\Sigma(m)) X = \left.\frac{d}{dt}\right\vert_{t=0} n_\Sigma(\m{N}_\ep(\gamma(t),z)) = - \mathcal{S}_\Sigma(m) X
\end{equation}
for all such $X$.  Hence, with respect to the decomposition $T \Omega_\Sigma[\ep \eta] = T^\tau \Omega_\Sigma[\ep \eta] \oplus T^n \Omega_\Sigma[\ep \eta]$ we have the identity 
\begin{equation}\label{bundle_gauss_weingarten_1}
D n_\Sigma\circ \m{N}_\ep(m,z) = -(I - \ep z \mathcal{S}_\Sigma(m))^{-1} \mathcal{S}_\Sigma(m) \oplus 0.
\end{equation}

Next, we let $v \in \Sec(E)$ and write $V = \mathcal{I}^{-1} v \in T \Gamma_\Sigma[\eta]$. Employing Lemma \ref{Aep_properties} and \eqref{bundle_gauss_weingarten_1}, at $p=(m,z) \in \Gamma_\Sigma[\eta]$ we compute  
\begin{multline}
  [\nab^E_V \nu_\Sigma]_p = [(Dn_\Sigma \circ \m{N}_\ep)(T \m{N}_\ep V) ]_p = [(Dn_\Sigma \circ \m{N}_\ep)(\mathcal{A}_\ep v)]_p   \\
  = [-(I - \ep z \mathcal{S}_\Sigma(m))^{-1} \mathcal{S}_\Sigma(m) \oplus 0] \circ [(I - \ep z \mathcal{S}_\Sigma(m)) \oplus \ep I_{E^n}] [v_p^\tau + v_p^n] = -\mathcal{S}_{\Sigma}(m) v_p^\tau.
\end{multline}
We deduce from this that $D^E \nu_\Sigma = -\mathcal{S}_\Sigma \oplus 0 \in \Sec(\L(E))$.
\end{proof}

Given $u \in \Sec(E)$ we define $\partial_n u = (D^E u) \nu_\Sigma \in \Sec(E)$, and given a smooth function $\varphi : \Gamma_\Sigma[\eta] \to \R$ we define the smooth function $\p_n \varphi = g_E(\nab^E \varphi,\nu_\Sigma) = \p_z \varphi : \Gamma_\Sigma[\eta] \to \R$.

\begin{prop}\label{DEu_decomposition}
The following  hold.
\begin{enumerate}
 \item Let $\varphi : \Gamma_\Sigma[\eta] \to \R$ be smooth. Then 
 \begin{equation}\label{DEu_decomposition_00}
  \nab^E \varphi = \nab_\tau \varphi + \p_n \varphi \nu_\Sigma \text{ and } \nab_n \varphi = \p_n \varphi \nu_\Sigma.
 \end{equation}
 \item Let $u \in \Sec(E)$ be decomposed as $u = u_\tau + u_n \nu_\Sigma$ for $u_\tau\in \Sec(E^\tau)$ and $u_n: \Gamma_\Sigma[\eta] \to \R$. Then for any $Y = Y^\tau + Y^n \in \Sec(E)$ we have that
 \begin{equation}\label{DEu_decomposition_01}
  (D^E u) Y = \left( (D_\tau u_\tau)Y^\tau - u_n \mathcal{S}_\Sigma Y^\tau + (D_n u_\tau)Y^n \right) + \left( g_E(\mathcal{S}_\Sigma u_\tau + \nab_\tau u_n, Y^\tau)\nu_\Sigma + (\p_n u_n) Y^n \right),
 \end{equation}
where the first parenthetical term on the right belongs to $\Sec(E^\tau)$ and the second belongs to $\Sec(E^n)$.   In particular, we have $\p_n u = (D_n u_\tau)\nu_\Sigma + (\p_n u_n)\nu_\Sigma$.
\end{enumerate}
\end{prop}
\begin{proof}
We begin with the first item. The orthogonal direct sum decomposition $E = E^\tau \oplus E^n$ allows us to decompose $\nab^E \varphi = P_{E^\tau}(\nab^E \varphi) + P_{E^n}(\nab^E \varphi) = \nab_\tau \varphi + \nab_n \varphi$.  Since  $E^n_{(m,z)} = \R \nu_\Sigma(m)$, we have that $\nab_n \varphi = g_E(\nab^E \varphi, \nu_\Sigma)\nu_\Sigma = \p_n \varphi \nu_\Sigma$.  This completes the proof of the first item.

We now turn to the proof of the second item.  Let $Y \in \Sec(E)$ be decomposed as $Y = Y^\tau + Y^n$ for $Y^\tau \in \Sec(E^\tau)$ and $Y^n \in \Sec(E^n)$.  We initially expand 
\begin{equation}\label{DEu_decomposition_1}
(D^E u)Y = (D^E u_\tau)Y + (D^E(u_n \nu_\Sigma))Y.
\end{equation}
We will compute each term on the right separately.

First, we compute the action on $u_\tau$.  Let $V = \mathcal{I}^{-1} Y^\tau \in \Sec(T \Gamma_\Sigma[\eta])$. Since $E^\tau$ and $E^n$ are orthogonal subbundles, we can decompose 
\begin{multline}\label{DEu_decomposition_2}
 (D^E u_\tau)Y^\tau = \nab^E_V u_\tau = P_{E^\tau}(\nab^E_V u_\tau) + P_{E^n}(\nab^E_V u_\tau) = \nab^{E^\tau}_V u_\tau + g_E(\nab^E_V u_\tau, \nu_\Sigma)\nu_\Sigma \\
 = (D_\tau u_\tau)Y^\tau + g_E(\nab^E_V u_\tau, \nu_\Sigma)\nu_\Sigma.   
\end{multline}
To compute the latter term we note that $g_E(u_\tau, \nu_\Sigma) = 0$ and use metric compatibility to differentiate this along $V$, which yields $0 =  g_E(\nab^E_V u_\tau, \nu_\Sigma) + g_E(u_\tau, \nab^E_V \nu_\Sigma)$. We then use Lemma \ref{bundle_gauss_weingarten} to compute $\nab^E_V \nu_\Sigma = (D^E \nu_\Sigma)Y^\tau = -\mathcal{S}_\Sigma Y^\tau$, and hence $g_E(\nab^E_V u_\tau, \nu_\Sigma) = g_E(u_\tau,\mathcal{S}_\Sigma Y^\tau) = g_E(\mathcal{S}_\Sigma u_\tau, Y^\tau)$. Plugging this into \eqref{DEu_decomposition_2} then yields $(D^E u_\tau)Y^\tau = (D_\tau u_\tau)Y^\tau + g_E(\mathcal{S}_\Sigma u_\tau, Y^\tau)\nu_\Sigma$.  Similarly, differentiating $g_E(u_\tau, \nu_\Sigma) = 0$ along $W = \mathcal{I}^{-1} Y^n$  yields $0  = g_E(\nab^E_W u_\tau, \nu_\Sigma) + g_E(u_\tau, \nab^E_W \nu_\Sigma)$. Since $\nab^E_W \nu_\Sigma = (D^E \nu_\Sigma)Y^n = 0$, we find $g_E(\nab^E_W u_\tau, \nu_\Sigma) = 0$. Thus, $(D^E u_\tau)Y^n = \nab^E_W u_\tau$ has no normal component and agrees with its projection onto $E^\tau$. This allows us to compute $(D^E u_\tau)Y^n = P_{E^\tau}(\nab^{E}_W u_\tau) =\nab^{E^\tau}_W u_\tau = (D_n u_\tau) Y^n$.
Thus,
\begin{equation}\label{DEu_decomposition_3}
 (D^E u_\tau)Y = (D_\tau u_\tau)Y^\tau + g_E(\mathcal{S}_\Sigma u_\tau, Y^\tau)\nu_\Sigma + (D_n u_\tau)Y^n.
\end{equation}

For the remaining term $(D^E(u_n \nu_\Sigma))Y$, we apply the product rule to find 
\begin{equation}
 (D^E(u_n \nu_\Sigma))Y = \br{du_n, \mathcal{I}^{-1} Y} \nu_\Sigma + u_n (D^E \nu_\Sigma)Y.
\end{equation}
For the first term we compute 
\begin{multline}
 \br{du_n, \mathcal{I}^{-1} Y}\nu_\Sigma = g_E(\nab^E u_n, Y)\nu_\Sigma = g_E(\nab_\tau u_n, Y^\tau)\nu_\Sigma + (\p_n u_n) g_E(\nu_\Sigma, Y^n)\nu_\Sigma \\
 = g_E(\nab_\tau u_n, Y^\tau)\nu_\Sigma + (\p_n u_n) Y^n.
\end{multline}
From Lemma \ref{bundle_gauss_weingarten}, the second term may be evaluated as $u_n (D^E \nu_\Sigma)Y= -u_n \mathcal{S}_\Sigma Y^\tau \in \Sec(E^\tau)$. Thus,
\begin{equation}\label{DEu_decomposition_4}
 (D^E(u_n \nu_\Sigma))Y = g_E(\nab_\tau u_n, Y^\tau)\nu_\Sigma + (\p_n u_n)Y^n - u_n \mathcal{S}_\Sigma Y^\tau.
\end{equation}

We now plug \eqref{DEu_decomposition_3} and \eqref{DEu_decomposition_4} back into \eqref{DEu_decomposition_1} and regroup to arrive at \eqref{DEu_decomposition_01}.  Finally, setting $Y = \nu_\Sigma$ forces $Y^\tau = 0$ and $Y^n = \nu_\Sigma$, which then yields the identity $\p_n u = (D_n u_\tau)\nu_\Sigma + (\p_n u_n)\nu_\Sigma$.
\end{proof}

We will employ $\mathcal{M}_\ep$ to define a number of $\ep$-rescaled differential operators that arise when reformulating \eqref{NS_inc_corotating} and \eqref{NS_comp_corotating} from $\Omega_\Sigma[\ep \eta]$ to $\Gamma_\Sigma[\eta]$.  Indeed, we define the following.
\begin{enumerate}
\item Given a smooth function $\varphi : \Gamma_\Sigma[\eta] \to \R$, its $\ep$-rescaled tangential gradient $\nab^\ep_\tau \varphi \in \Sec(E^\tau)$ is defined via $\nab^\ep_\tau \varphi = \mathcal{M}_\ep \nab_\tau \varphi$.
  
 \item Given $u \in \Sec(E^\tau)$, its $\ep$-rescaled tangential covariant derivative is  $D_\tau^\ep u = (D_\tau u) \circ \mathcal{M}_\ep \in \Sec(\L(E^\tau))$.  Equivalently, this is defined by the identity $(D_\tau^\ep u)v = \nab^{E^\tau}_{\mathcal{I}^{-1}(\mathcal{M}_\ep v)} u$ for every $v \in \Sec(E^\tau)$. 
 
 \item Given $u \in \Sec(E^\tau)$, its $\ep$-rescaled tangential divergence $\diverge^\ep_\tau u : \Gamma_\Sigma[\eta] \to \R$ is defined via $\diverge^\ep_\tau u = \tr(D_\tau^\ep u)$.
 
 \item Given $u \in \Sec(E^\tau)$, its $\ep$-rescaled tangential symmetric derivative is $\sg_\tau^\ep u =  D_\tau^\ep u + (D_\tau^\ep u)^T\in \Sec(\L(E^\tau))$. 
 
 \item Given $L \in \Sec(\L(E^\tau))$, its $\ep$-rescaled tangential divergence $\diverge^\ep_\tau L \in \Sec(E^\tau)$ is defined via 
 \begin{equation}
  (\diverge^\ep_\tau L)_p = \sum_{i=1}^2 (\nab^{E^\tau}_{\mathcal{I}^{-1}(\mathcal{M}_\ep e_i)} L) e_i = \sum_{i=1}^2 \left[ \nab^{E^\tau}_{\mathcal{I}^{-1}(\mathcal{M}_\ep e_i)} (L e_i) - L ( \nab^{E^\tau}_{\mathcal{I}^{-1}(\mathcal{M}_\ep e_i)} e_i ) \right]
 \end{equation}
 for any local orthonormal frame $\{e_1, e_2\}$ of $E^\tau$ near $p \in \Gamma_\Sigma[\eta]$, which one can check is independent of the choice of frame.
\end{enumerate}

The following proposition records some uses of these new rescaled operators that will be crucial when we rewrite \eqref{NS_inc_corotating} and \eqref{NS_comp_corotating}.

\begin{prop}\label{Dw_decomp}
Suppose that $w \in \Sec(T \Omega_\Sigma[\ep \eta])$ (i.e. $w$ is a smooth vector field) and that $\varphi : \Omega_\Sigma[\ep \eta] \to \R$ is a smooth function.  Write $u = w \circ \m{N}_\ep \in \Sec(E)$ and $\psi = \varphi \circ \m{N}_\ep$.  If $u$ decomposes orthogonally as $u = u_\tau + \ep u_n \nu_\Sigma$ for $u_\tau \in \Sec(E^\tau)$ and $u_n : \Gamma_\Sigma[\eta] \to \R$, then  $Dw \circ \m{N}_\ep \in \Sec(\L(E))$ evaluates on any  $Y = Y^\tau + Y^n \in \Sec(E)$ as
\begin{multline}\label{Dw_decomp_00}
 (Dw \circ \m{N}_\ep) Y = \left( D_\tau^\ep u_\tau (Y^\tau) - \ep u_n \mathcal{S}_\Sigma \mathcal{M}_\ep Y^\tau + \frac{1}{\ep} D_n u_\tau (Y^n) \right) \\
 + \left( g_E(\mathcal{M}_\ep \mathcal{S}_\Sigma u_\tau + \ep \nab_\tau^\ep u_n, Y^\tau) \nu_\Sigma + g_E(\nab_n u_n, Y^n) \nu_\Sigma \right),
\end{multline}
where the first parenthetical term on the right belongs to $\Sec(E^\tau)$ and the second belongs to $\Sec(E^n)$.  Additionally, 
\begin{equation}\label{Dw_decomp_01}
 \nab \varphi \circ \m{N}_\ep = \nab_\tau^\ep \psi + \frac{1}{\ep} \nab_n \psi.
\end{equation}
\end{prop}
\begin{proof}
Let $Y \in \Sec(E)$. Then for $V \in \Sec(T \Gamma_\Sigma[\eta])$ we may use Lemma \ref{Aep_properties} to compute $\nab^E_V u = (Dw \circ \m{N}_\ep) (T\m{N}_\ep V) = (Dw \circ \m{N}_\ep) (\mathcal{A}_\ep \mathcal{I}V)$. Selecting $V = \mathcal{I}^{-1} \mathcal{A}_\ep^{-1} Y \in \Sec(T \Gamma_\Sigma[\eta])$ then yields 
\begin{equation}\label{Dw_decomp_1}
 (Dw\circ \m{N}_\ep) Y = (D^E u)(\mathcal{A}_\ep^{-1} Y).
\end{equation}
To evaluate the right side, we define $Z = \mathcal{A}_\ep^{-1} Y = \mathcal{M}_\ep Y^\tau + \ep^{-1} Y^n \in \Sec(E)$. Applying the second item of Proposition \ref{DEu_decomposition} to $(D^E u) Z$ with the orthogonal decomposition $u = u_\tau + (\ep u_n)\nu_\Sigma$ yields
\begin{equation}
 (D^E u) Z = \left( (D_\tau u_\tau)Z^\tau - \ep u_n \mathcal{S}_\Sigma Z^\tau + (D_n u_\tau)Z^n \right) + \left( g_E(\mathcal{S}_\Sigma u_\tau + \nab_\tau (\ep u_n), Z^\tau)\nu_\Sigma + (\p_n (\ep u_n)) Z^n \right).
\end{equation}
We now substitute $Z^\tau = \mathcal{M}_\ep Y^\tau$ and $Z^n = \ep^{-1} Y^n$. For the tangential block, the definition of $D_\tau^\ep$ implies $(D_\tau u_\tau)(\mathcal{M}_\ep Y^\tau) = (D_\tau^\ep u_\tau)Y^\tau$,  yielding the first parenthetical term of \eqref{Dw_decomp_00}. For the normal block, the symmetry of $\mathcal{M}_\ep$ allows us to rewrite the first inner product as $g_E(\mathcal{M}_\ep \mathcal{S}_\Sigma u_\tau + \ep \mathcal{M}_\ep \nab_\tau u_n, Y^\tau)\nu_\Sigma = g_E(\mathcal{M}_\ep \mathcal{S}_\Sigma u_\tau + \ep \nab_\tau^\ep u_n, Y^\tau)\nu_\Sigma$. Moreover, the scalar term evaluates as $(\p_n (\ep u_n)) (\ep^{-1} Y^n) = (\p_n u_n) Y^n$; employing the first item of Proposition \ref{DEu_decomposition} alongside the fact that $Y^n \in \Sec(E^n)$ gives $(\p_n u_n) Y^n = \p_n u_n g_E(\nu_\Sigma, Y^n)\nu_\Sigma = g_E(\nab_n u_n, Y^n)\nu_\Sigma$. Grouping these terms produces the second parenthetical term of \eqref{Dw_decomp_00}.

We now turn to the proof of \eqref{Dw_decomp_01}. Let $V \in \Sec(T\Gamma_\Sigma[\eta])$; then the chain rule and Lemma \ref{Aep_properties} show that 
\begin{equation}
g_E(\nab^E \psi, \mathcal{I} V) =  \br{d\psi,V} = \br{d\varphi, T\m{N}_\ep V} = \br{d\varphi, \mathcal{A}_\ep \mathcal{I} V} = g_E(\nab\varphi \circ \m{N}_\ep, \mathcal{A}_\ep \mathcal{I} V) = g_E(\mathcal{A}_\ep (\nab\varphi \circ \m{N}_\ep),  \mathcal{I} V).
\end{equation}
Since this holds for all $V$ and $\mathcal{I}$ is an isomorphism, we deduce $\nab\varphi \circ \m{N}_\ep = \mathcal{A}_\ep^{-1} \nab^E \psi$. By the first item of Proposition \ref{DEu_decomposition}, $\nab^E \psi = \nab_\tau \psi + \nab_n \psi$. Applying the block-diagonal inverse $\mathcal{A}_\ep^{-1} = \mathcal{M}_\ep \oplus \ep^{-1} I_{E^n}$ to this orthogonal decomposition then yields $\nab \varphi \circ \m{N}_\ep = \mathcal{M}_\ep \nab_\tau \psi + \ep^{-1} \nab_n \psi = \nab_\tau^\ep \psi + \frac{1}{\ep} \nab_n \psi$, which proves \eqref{Dw_decomp_01}.
\end{proof}

We conclude our discussion of the cylindrical coordinates with a pair of useful analytic results.  The first result is a version of the divergence theorem for $\diverge_\tau$ over $\Gamma_\Sigma[\eta]$.

\begin{prop}[Horizontal divergence theorem]\label{horizontal_divergence}
If $X \in \Sec(E^\tau)$, then
\begin{equation}
 \int_{\Gamma_\Sigma[\eta]} \diverge_\tau X  = - \int_\Sigma g_E(X|_{z=\eta}, \nab_\tau \eta) .
\end{equation}
\end{prop}
\begin{proof}
To begin we note that for any $p = (m,z) \in \Gamma_\Sigma[\eta]$ we have the fiber identity $E^\tau_p = T_m \Sigma$, i.e. the fiber is independent of $z$.  This allows us to define $\tilde{X}(\cdot,t) \in \Sec(T \Sigma)$ via 
\begin{equation}
 \tilde{X}(m,t) = \int_0^{\eta(m,t)} X(m,z) dz \in T_m \Sigma, \text{ which means }
 \diverge_\Sigma (\tilde{X}) = g_E(X \Big\vert_{z=\eta}, \nab_\tau \eta) + \int_0^{\eta} \diverge_\tau X.
\end{equation}
Rearranging, integrating over $\Sigma$, and employing Fubini's theorem and the divergence theorem on $\Sigma$ then shows that
\begin{equation}
 \int_{\Gamma_\Sigma[\eta]} \diverge_\tau X  = \int_\Sigma [\diverge_\Sigma (\tilde{X})  -  g_E(X|_{z=\eta}, \nab_\tau \eta)] = -\int_{\Sigma} g_E(X|_{z=\eta}, \nab_\tau \eta).
\end{equation}
\end{proof}

The second result is a version of the Reynolds transport theorem for $\Gamma_\Sigma[\eta]$.

\begin{lem}[Reynolds transport]\label{reynolds_transport}
Suppose that $\eta$ and $u^\ep$ are given and related via the kinematic condition $\p_t \eta + g_E(u^\ep_\tau, \nab_\tau^\ep \eta) = u^\ep_n$, and the velocity satisfies the no-penetration condition $u^\ep_n = 0$ on $\Sigma \times \{0\}$. Define $J^\ep : \Gamma_\Sigma[\eta] \to \R$ via $J^\ep(m,z) = \det(I - \ep z \mathcal{S}_\Sigma(m))$. Then for any smooth  $f : \Gamma_\Sigma[\eta] \to \R$ we have that
\begin{equation}\label{reynolds_transport_0}
 \frac{d}{dt} \int_{\Gamma_\Sigma[\eta]} f J^\ep   = \int_{\Gamma_\Sigma[\eta]} J^\ep \Big( \p_t f + \diverge_\tau^\ep (f u^\ep_\tau) + \p_n (f u^\ep_n) - f u^\ep_n \tr(\ep \mathcal{M}_\ep \mathcal{S}_\Sigma) \Big).
\end{equation}
\end{lem}
\begin{proof}
We first use Fubini's theorem and the identity $\p_t J^\ep = 0$ to write 
\begin{equation}\label{reynolds_transport_1}
 \int_{\Gamma_\Sigma[\eta]} f J^\ep = \int_\Sigma \int_0^{\eta} J^\ep f 
 \text{ and }
 \frac{d}{dt} \int_{\Gamma_\Sigma[\eta]} f J^\ep  = \int_{\Gamma_\Sigma[\eta]} J^\ep \p_t f  + \int_{\Sigma}  (J^\ep f)\big|_{z=\eta} \p_t \eta.
\end{equation}

We may compute $\p_n J^\ep = J^\ep \tr( (I - \ep z \mathcal{S}_\Sigma(m))^{-1} (-\ep \mathcal{S}_\Sigma(m)) )  = -J^\ep \tr(\ep \mathcal{M}_\ep \mathcal{S}_\Sigma)$ and $\p_n(J^\ep f u^\ep_n)= J^\ep \p_n(f u^\ep_n) - J^\ep f u^\ep_n \tr(\ep \mathcal{M}_\ep \mathcal{S}_\Sigma)$, which then show that
\begin{multline}\label{reynolds_transport_2}
\int_{\Gamma_\Sigma[\eta]} [J^\ep \p_n(f u^\ep_n) - J^\ep f u^\ep_n \tr(\ep \mathcal{M}_\ep \mathcal{S}_\Sigma)]  =  \int_\Sigma \int_0^{\eta} \p_n (J^\ep f u^\ep_n)  = \int_\Sigma \left[ (J^\ep f u^\ep_n)\big|_{z=\eta}  -  (J^\ep f u^\ep_n)\big|_{z=0} \right]\\
= \int_\Sigma (J^\ep f u^\ep_n)\big|_{z=\eta}.
\end{multline}
We also have the Piola-type identity $J^\ep \diverge_\tau^\ep(f u^\ep_\tau) = \diverge_\Sigma (J^\ep \mathcal{M}_\ep f u^\ep_\tau)$, which then allows us to compute
\begin{multline}
 \diverge_\Sigma \left( \int_0^\eta J^\ep \mathcal{M}_\ep f u^\ep_\tau \right) = \int_0^\eta \diverge_\Sigma (J^\ep \mathcal{M}_\ep f u^\ep_\tau)  + g_\Sigma\big( (J^\ep \mathcal{M}_\ep f u^\ep_\tau)\big|_{z=\eta}, \nab_\Sigma \eta \big) \\
= \int_0^\eta  J^\ep \diverge_\tau^\ep(f u^\ep_\tau)  + g_\Sigma\big( (J^\ep \mathcal{M}_\ep f u^\ep_\tau)\big|_{z=\eta}, \nab_\Sigma \eta \big). 
\end{multline}
Rearranging, integrating over $\Sigma$, and applying the divergence theorem there, we find that 
\begin{equation}
 \int_\Sigma \int_0^\eta J^\ep \diverge_\tau^\ep (f u^\ep_\tau)   = - \int_\Sigma g_\Sigma \big( (J^\ep \mathcal{M}_\ep f u^\ep_\tau)\big|_{z=\eta}, \nab_\Sigma \eta \big).
\end{equation}
In turn, we compute $g_\Sigma(\mathcal{M}_\ep u^\ep_\tau, \nab_\Sigma \eta) = g_E(u^\ep_\tau, \mathcal{M}_\ep \nab_\Sigma \eta) = g_E(u^\ep_\tau, \nab_\tau^\ep \eta)$, from which we deduce that 
\begin{equation}\label{reynolds_transport_3}
 \int_{\Gamma_\Sigma[\eta]} J^\ep \diverge_\tau^\ep (f u^\ep_\tau) = - \int_\Sigma (J^\ep f)\big|_{z=\eta} g_E\big( u^\ep_\tau\big|_{z=\eta}, \nab_\tau^\ep \eta \big).
\end{equation}
Summing \eqref{reynolds_transport_2} and \eqref{reynolds_transport_3} and employing the kinematic condition then yields
\begin{equation}\label{reynolds_transport_4}
 \int_{\Gamma_\Sigma[\eta]} J^\ep \Big( \diverge_\tau^\ep (f u^\ep_\tau) + \p_n (f u^\ep_n) - f u^\ep_n \tr(\ep \mathcal{M}_\ep \mathcal{S}_\Sigma) \Big)   = \int_\Sigma  [J^\ep f( u^\ep_n - g_E(u^\ep_\tau, \nab_\tau^\ep \eta) ) ]\Big|_{z=\eta} = \int_\Sigma (J^\ep f) \Big|_{z=\eta} \p_t \eta, 
\end{equation}
and upon inserting this into \eqref{reynolds_transport_1}, we arrive at \eqref{reynolds_transport_0}.
\end{proof}

\subsection{Equations formulated in cylindrical coordinates over $\Sigma$}

We now execute the reformulation of the equations \eqref{NS_inc_corotating} and \eqref{NS_comp_corotating} in the cylindrical coordinate system with the vector bundle $E$.  To do this properly we must now assume that $0 < \ep < \ep_\ast$ and that for all such $\ep$ we have free surface functions $\eta^\ep$ such that $\norm{\ep \eta^\ep}_{L^\infty} < \m{r}_\Sigma$ and $\mathcal{M}_\ep$ is well-defined on $\Gamma_\Sigma[\eta^\ep]$.  We will employ the notation from the previous subsection, assuming $\zeta = \ep \eta^\ep$ for $0 < \ep < \ep_\ast$. It will also be convenient to employ the rescaled shape operator $\mathcal{S}^\ep_\Sigma \in \Sec(\L(E^\tau))$ defined by $\mathcal{S}^\ep_\Sigma = \ep \mathcal{M}_\ep \mathcal{S}_\Sigma$. We will also write $\p^+ \Gamma_\Sigma[\eta^\ep] = \{(m, \eta^\ep(m,t)) \st m \in \Sigma \} \subset \p \Gamma_\Sigma[\eta^\ep]$ for the free surface part of $\p \Gamma_\Sigma[\eta^\ep]$. It will also be convenient to define $\mathcal{N}_\ep = \nu_\Sigma - \ep \nab_\tau^\ep \eta^\ep \in \Sec(E)$, where here we view $\eta^\ep$ as being extended by a constant in $z$ to all of $\Gamma_\Sigma[\eta^\ep]$. We define the scaled external fields $P_{\m{ext}}^\ep = P_{\m{ext}} \circ \m{N}_\ep$, $\ep T_{\m{ext}}^\ep = T_{\m{ext}} \circ \m{N}_\ep$, and $\ep H_{\m{ext},\pm}^\ep = H_{\m{ext},\pm} \circ \m{N}_\ep$.  For functions $f$ defined over $\Omega_\Sigma[\ep \eta^\ep]$ we will employ the slight abuse of notation by writing $f \circ \m{N}_\ep$ to mean $f(\m{N}_\ep(\cdot),t)$; we use a similar abuse of notation for vector fields.

Finally, to streamline the presentation of the scaled anisotropic stress tensors in both fluid models, we make the following definition.  Given $u = u_\tau + u_n \nu_\Sigma \in \Sec(E)$ with $u_\tau \in \Sec(E^\tau)$, we define $\Theta_\tau^\ep u  : \Gamma_\Sigma[\eta^\ep] \to \R$ and $\mathring{\sg}_\tau^\ep u \in \Sec(\L(E^\tau))$ via
\begin{equation}
 \Theta_\tau^\ep u = \diverge_\tau^\ep u_\tau - u_n \tr(\mathcal{S}^\ep_\Sigma)   \text{ and }  \mathring{\sg}_\tau^\ep u = \sg_\tau^\ep u_\tau - 2u_n \mathcal{S}^\ep_\Sigma - \Theta^\ep_\tau u P_{E^\tau}.
\end{equation}

\subsubsection{Incompressible case}

Suppose that $\rho,p : \Omega_\Sigma[\ep \eta^\ep] \to \R$ and $v \in \Sec(T \Omega_\Sigma[\ep \eta^\ep])$ (i.e. a vector field over $\Omega_\Sigma[\ep \eta^\ep]$) solve \eqref{NS_inc_corotating}. We define $u^\ep \in \Sec(E)$ and $\rho^\ep : \Gamma_\Sigma[\eta^\ep] \to (0,\infty)$ via $v \circ \m{N}_\ep = u^\ep_\tau + \ep u^\ep_n \nu_\Sigma$,  $\rho \circ \m{N}_\ep =  \rho^\ep$,  and $p \circ \m{N}_\ep = p^\ep$, where $u^\ep_\tau \in \Sec(E^\tau)$ and $u^\ep_n : \Gamma_\Sigma[\eta^\ep] \to \R$.  Applying Proposition \ref{Dw_decomp} and the other calculations from the previous subsection, we find that \eqref{NS_inc_corotating} rewrites as 
\begin{equation}\label{NS_inc_uni}
    \begin{cases}
    \diverge_\tau^\ep u^\ep_\tau - u^\ep_n \tr(\mathcal{S}^\ep_\Sigma) + \p_n u^\ep_n = 0 & \text{in } \Gamma_\Sigma[\eta^\ep], \\[0.5em]
    \p_t \rho^\ep + g_E(u^\ep_\tau, \nab_\tau^\ep \rho^\ep) + u^\ep_n \p_n \rho^\ep = 0 & \text{in } \Gamma_\Sigma[\eta^\ep], \\[0.5em]
    
    \rho^\ep \big( \p_t u^\ep_\tau + (D_\tau^\ep u^\ep_\tau) u^\ep_\tau + u^\ep_n \p_n u^\ep_\tau - u^\ep_n \mathcal{S}^\ep_\Sigma u^\ep_\tau + 2P_{E^\tau}(Au^\ep_\tau) + 2\ep u^\ep_n P_{E^\tau}(A\nu_\Sigma) \big) + \nab_\tau^\ep p^\ep \\
    \hspace{2em} + \rho^\ep \nab_\tau^\ep (\varphi_{\mathcal{B}}\circ \m{N}_\ep + \varphi_A\circ \m{N}_\ep) - \mu \diverge_\tau^\ep \big( \mathring{\sg}_\tau^\ep u^\ep \big) + \beta \nab_\tau^\ep (\p_n u^\ep_n) \\
    \hspace{2em} - \frac{\alpha}{\ep} \p_n \left( \frac{1}{\ep} \p_n u^\ep_\tau + \frac{1}{\ep}\mathcal{S}^\ep_\Sigma u^\ep_\tau + \ep \nab_\tau^\ep u^\ep_n \right) \\
    \hspace{2em} + \frac{\alpha}{\ep} \big( \mathcal{S}^\ep_\Sigma + \tr(\mathcal{S}^\ep_\Sigma) P_{E^\tau} \big) \left( \frac{1}{\ep} \p_n u^\ep_\tau + \frac{1}{\ep}\mathcal{S}^\ep_\Sigma u^\ep_\tau + \ep \nab_\tau^\ep u^\ep_n \right) = 0 & \text{in } \Gamma_\Sigma[\eta^\ep], \\[0.5em]

    \rho^\ep \big( \ep^2 (\p_t u^\ep_n + g_E(u^\ep_\tau, \nab_\tau^\ep u^\ep_n) + u^\ep_n \p_n u^\ep_n) + g_E( \mathcal{S}^\ep_\Sigma u^\ep_\tau, u^\ep_\tau ) + 2\ep g_E(\nu_\Sigma, A u^\ep_\tau) \big) \\
    \hspace{2em} + \p_n p^\ep + \rho^\ep \p_n (\varphi_{\mathcal{B}}\circ \m{N}_\ep + \varphi_A\circ \m{N}_\ep) - 2\beta \p_n^2 u^\ep_n - \ep \alpha \diverge_\tau^\ep \left( \frac{1}{\ep} \p_n u^\ep_\tau + \frac{1}{\ep}\mathcal{S}^\ep_\Sigma u^\ep_\tau + \ep \nab_\tau^\ep u^\ep_n \right) \\
    \hspace{2em} - \mu \tr(\mathring{\sg}_\tau^\ep u^\ep \mathcal{S}^\ep_\Sigma) + 3\beta (\p_n u^\ep_n) \tr(\mathcal{S}^\ep_\Sigma) = 0 & \text{in } \Gamma_\Sigma[\eta^\ep], \\[0.5em]

    \p_t \eta^\ep + g_E(u^\ep_\tau, \nab_\tau^\ep \eta^\ep) = u^\ep_n & \text{on } \p^+ \Gamma_\Sigma[\eta^\ep], \\[0.5em]

    \Big( p^\ep P_{E^\tau} - \mu \mathring{\sg}_\tau^\ep u^\ep + \beta(\p_n u^\ep_n) P_{E^\tau} \Big) \nab_\tau^\ep \eta^\ep \\
    \hspace{2em} + \alpha \left( \frac{1}{\ep^2} \p_n u^\ep_\tau + \frac{1}{\ep^2}\mathcal{S}^\ep_\Sigma u^\ep_\tau + \nab_\tau^\ep u^\ep_n \right) = P_{\m{ext}}^\ep \nab_\tau^\ep \eta^\ep + P_{E^\tau} (T_{\m{ext}}^\ep \mathcal{N}_\ep) & \text{on } \p^+ \Gamma_\Sigma[\eta^\ep], \\[0.5em]

    p^\ep - 2\beta \p_n u^\ep_n + \ep \alpha g_E \left( \frac{1}{\ep} \p_n u^\ep_\tau + \frac{1}{\ep}\mathcal{S}^\ep_\Sigma u^\ep_\tau + \ep \nab_\tau^\ep u^\ep_n, \nab_\tau^\ep \eta^\ep \right) = P_{\m{ext}}^\ep - \ep g_E(\nu_\Sigma, T_{\m{ext}}^\ep \mathcal{N}_\ep) & \text{on } \p^+ \Gamma_\Sigma[\eta^\ep], \\[0.5em]

    \alpha \left( \frac{1}{\ep} \p_n u^\ep_\tau + \frac{1}{\ep}\mathcal{S}^\ep_\Sigma u^\ep_\tau + \ep \nab_\tau^\ep u^\ep_n \right) = \lambda u^\ep_\tau & \text{on } \Sigma \times\{0\}, \\[0.5em]

    u^\ep_n = 0 & \text{on } \Sigma \times\{0\}.
    \end{cases}
\end{equation}
Note that in this case $\Theta^\ep_\tau u^\ep = - \p_n u^\ep_n$, so $\mathring{\sg}_\tau^\ep u^\ep = \sg_\tau^\ep u^\ep_\tau - 2u^\ep_n \mathcal{S}^\ep_\Sigma +\p_n u^\ep_n  P_{E^\tau}$.

\subsubsection{Compressible case}
Suppose that $\rho,\theta : \Omega_\Sigma[\ep \eta^\ep] \to (0,\infty)$ and $v \in \Sec(T \Omega_\Sigma[\ep \eta^\ep])$ solve \eqref{NS_comp_corotating}. We define $u^\ep \in \Sec(E)$ and $\rho^\ep,\theta^\ep : \Gamma_\Sigma[\eta^\ep] \to \R$ via 
\begin{equation}
 v \circ \m{N}_\ep = u^\ep_\tau + \ep u^\ep_n \nu_\Sigma, \quad \rho \circ \m{N}_\ep =  \rho^\ep, \text{ and } \theta \circ \m{N}_\ep =  \theta^\ep,
\end{equation}
where $u^\ep_\tau \in \Sec(E^\tau)$ and $u^\ep_n : \Gamma_\Sigma[\eta^\ep] \to \R$.  Applying Proposition \ref{Dw_decomp} and other calculations from the previous section to the compressible system \eqref{NS_comp_corotating}, we arrive at the new system
\begin{equation}\label{NS_comp_uni}
    \begin{cases}
    \p_t \rho^\ep + \diverge_\tau^\ep (\rho^\ep u^\ep_\tau) - \rho^\ep u^\ep_n \tr(\mathcal{S}^\ep_\Sigma) + \p_n (\rho^\ep u^\ep_n) = 0 & \text{in } \Gamma_\Sigma[\eta^\ep], \\[0.5em]
    
    \rho^\ep \big( \p_t u^\ep_\tau + (D_\tau^\ep u^\ep_\tau) u^\ep_\tau + u^\ep_n \p_n u^\ep_\tau - u^\ep_n \mathcal{S}^\ep_\Sigma u^\ep_\tau + 2P_{E^\tau}(Au^\ep_\tau) + 2\ep u^\ep_n P_{E^\tau}(A\nu_\Sigma) \big) \\
    \hspace{2em} + \nab_\tau^\ep P(\rho^\ep, \theta^\ep) + \rho^\ep \nab_\tau^\ep (\varphi_{\mathcal{B}}\circ \m{N}_\ep + \varphi_A\circ \m{N}_\ep) - \mu \diverge_\tau^\ep \big( \mathring{\sg}_\tau^\ep u^\ep \big) \\
    \hspace{2em} - \nab_\tau^\ep \big( 2\beta_\tau \Theta_\tau^\ep u^\ep + 2\gamma_\tau \p_n u^\ep_n \big) - \frac{\alpha}{\ep} \p_n \left( \frac{1}{\ep} \p_n u^\ep_\tau + \frac{1}{\ep}\mathcal{S}^\ep_\Sigma u^\ep_\tau + \ep \nab_\tau^\ep u^\ep_n \right) \\
    \hspace{2em} + \frac{\alpha}{\ep} \big( \mathcal{S}^\ep_\Sigma + \tr(\mathcal{S}^\ep_\Sigma) P_{E^\tau} \big) \left( \frac{1}{\ep} \p_n u^\ep_\tau + \frac{1}{\ep}\mathcal{S}^\ep_\Sigma u^\ep_\tau + \ep \nab_\tau^\ep u^\ep_n \right) = 0 & \text{in } \Gamma_\Sigma[\eta^\ep], \\[0.5em]

    \rho^\ep \big( \ep^2 (\p_t u^\ep_n + g_E(u^\ep_\tau, \nab_\tau^\ep u^\ep_n) + u^\ep_n \p_n u^\ep_n) + g_E(\mathcal{S}^\ep_\Sigma u^\ep_\tau, u^\ep_\tau) + 2\ep g_E(\nu_\Sigma, A u^\ep_\tau) \big) \\
    \hspace{2em} + \p_n P(\rho^\ep, \theta^\ep) + \rho^\ep \p_n (\varphi_{\mathcal{B}}\circ \m{N}_\ep + \varphi_A\circ \m{N}_\ep) - \p_n \big( 2\beta_n \Theta_\tau^\ep u^\ep + 2\gamma_n \p_n u^\ep_n \big) \\
    \hspace{2em} - \ep \alpha \diverge_\tau^\ep \left( \frac{1}{\ep} \p_n u^\ep_\tau + \frac{1}{\ep}\mathcal{S}^\ep_\Sigma u^\ep_\tau + \ep \nab_\tau^\ep u^\ep_n \right) \\
    \hspace{2em} - \mu \tr(\mathring{\sg}_\tau^\ep u^\ep \mathcal{S}^\ep_\Sigma) - 2(\beta_\tau - \beta_n) (\Theta_\tau^\ep u^\ep) \tr(\mathcal{S}^\ep_\Sigma) - 2(\gamma_\tau - \gamma_n) (\p_n u^\ep_n) \tr(\mathcal{S}^\ep_\Sigma) = 0 & \text{in } \Gamma_\Sigma[\eta^\ep], \\[0.5em]

    \rho^\ep c_v(\rho^\ep, \theta^\ep) \big( \p_t \theta^\ep + g_E(u^\ep_\tau, \nab_\tau^\ep \theta^\ep) + u^\ep_n \p_n \theta^\ep \big) \\
    \hspace{2em} - \kappa_\tau \diverge_\tau^\ep (\nab_\tau^\ep \theta^\ep) - \frac{\kappa_n}{\ep^2} \p_n^2 \theta^\ep + \frac{\kappa_n}{\ep^2} \tr(\mathcal{S}^\ep_\Sigma) \p_n \theta^\ep \\
    \hspace{2em} = -(\rho^\ep)^2 \theta^\ep \p_\rho\p_\theta \Psi(\rho^\ep, \theta^\ep) \big( \Theta_\tau^\ep u^\ep + \p_n u^\ep_n \big) & \text{in } \Gamma_\Sigma[\eta^\ep], \\[0.5em]

    \p_t \eta^\ep + g_E(u^\ep_\tau, \nab_\tau^\ep \eta^\ep) = u^\ep_n & \text{on } \p^+ \Gamma_\Sigma[\eta^\ep], \\[0.5em]

    \Big( P(\rho^\ep, \theta^\ep) P_{E^\tau} - \mu \mathring{\sg}_\tau^\ep u^\ep - \big( 2\beta_\tau \Theta_\tau^\ep u^\ep + 2\gamma_\tau \p_n u^\ep_n \big) P_{E^\tau} \Big) \nab_\tau^\ep \eta^\ep \\
    \hspace{2em} + \alpha \left( \frac{1}{\ep^2} \p_n u^\ep_\tau + \frac{1}{\ep^2}\mathcal{S}^\ep_\Sigma u^\ep_\tau + \nab_\tau^\ep u^\ep_n \right) = P_{E^\tau} (T_{\m{ext}}^\ep \mathcal{N}_\ep) + P_{\m{ext}}^\ep \nab_\tau^\ep \eta^\ep & \text{on } \p^+ \Gamma_\Sigma[\eta^\ep], \\[0.5em]

    P(\rho^\ep, \theta^\ep) - 2\beta_n \Theta_\tau^\ep u^\ep - 2\gamma_n \p_n u^\ep_n + \ep \alpha g_E\left( \frac{1}{\ep} \p_n u^\ep_\tau + \frac{1}{\ep}\mathcal{S}^\ep_\Sigma u^\ep_\tau + \ep \nab_\tau^\ep u^\ep_n, \nab_\tau^\ep \eta^\ep \right) \\
    \hspace{2em} = P_{\m{ext}}^\ep - \ep g_E(\nu_\Sigma, T_{\m{ext}}^\ep \mathcal{N}_\ep) & \text{on } \p^+ \Gamma_\Sigma[\eta^\ep], \\[0.5em]

    \frac{\kappa_n}{\ep} \p_n \theta^\ep - \ep \kappa_\tau g_E(\nab_\tau^\ep \theta^\ep, \nab_\tau^\ep \eta^\ep) = \ep H_{\m{ext},+}^\ep \sqrt{1+\ep^2\abs{\nab_\tau^\ep\eta^\ep}^{2}} & \text{on } \p^+ \Gamma_\Sigma[\eta^\ep], \\[0.5em]

    \alpha \left( \frac{1}{\ep} \p_n u^\ep_\tau + \frac{1}{\ep}\mathcal{S}^\ep_\Sigma u^\ep_\tau + \ep \nab_\tau^\ep u^\ep_n \right) = \lambda u^\ep_\tau & \text{on } \Sigma \times\{0\}, \\[0.5em]

    u^\ep_n = 0 & \text{on } \Sigma \times\{0\}, \\[0.5em]

    -\frac{\kappa_n}{\ep} \p_n \theta^\ep = \ep H_{\m{ext},-}^\ep & \text{on } \Sigma \times\{0\}.
    \end{cases}
\end{equation} 

\section{Asymptotic regime I: fixed gravity, fixed geometry}\label{sec_regime_I}

In this section we investigate the first of our asymptotic regimes, in which we assume that the planetary body and its density are fixed with respect to $\ep$.  Our goal is to send $\ep \to 0$ in \eqref{NS_inc_uni} and \eqref{NS_comp_uni} to derive limiting systems of equations in this regime.  

\subsection{Limiting equations}

We posit that as $\ep \to 0$ we have $\mathcal{M}_\ep \to I_{E^\tau}$ and $\mathcal{S}^\ep_\Sigma = \ep \mathcal{M}_\ep \mathcal{S}_\Sigma \to 0$.  In turn, the rescaled differential operators converge to their standard form: $\nab_\tau^\ep \to \nab_\tau$, $D_\tau^\ep \to D_\tau$, and $\diverge_\tau^\ep \to \diverge_\tau$.  For $\varphi \in \{\varphi_A,\varphi_{\mathcal{B}}\}$ we have that $\varphi\circ \m{N}_\ep(m,z) = \varphi(m) + O(\ep) =: \varphi^0(m) + O(\ep)$, and we further assume that  $\nab^E (\varphi \circ \m{N}_\ep) = \nab_\tau \varphi^0 + O(\ep)$.  We also assume that $(T_{\m{ext}}^\ep,P_{\m{ext}}^\ep) \to (T_{\m{ext}}^0,P_{\m{ext}}^0)$ as $\ep \to 0$, 
and that in the compressible case $H_{\m{ext},\pm}^\ep \to H_{\m{ext},\pm}^0$ as $\ep \to 0$.

\subsubsection{Incompressible problem}

We now consider the problem \eqref{NS_inc_uni}, assuming we have a solution tuple $(\rho^\ep, u^\ep, p^\ep,\eta^\ep)$ for $0 < \ep < \ep_\ast$.  In order to derive a coherent limit, we will also assume that the physical parameters scale with $\ep$ via  
\begin{equation}
 \mu = \mu_0,  \alpha = \ep^2 \alpha_0, \beta = \beta_0,  \text{ and } \lambda = \ep \lambda_0,
\end{equation}
where the parameters with $0$ subscript are independent of $\ep$.  We assume that $(\rho^\ep, u^\ep, p^\ep,\eta^\ep) \to (\rho^0, u^0, p^0,\eta^0)$  as $\ep \to 0$.  Sending $\ep \to 0$ in \eqref{NS_inc_uni} then yields the limiting system
\begin{equation}\label{NS_inc_limit_REGIME_I}
    \begin{cases}
    \diverge_\tau u^0_\tau + \p_n u^0_n = 0 & \text{in } \Gamma_\Sigma[\eta^0], \\[0.5em]
    \p_t \rho^0 + g_E(u^0_\tau, \nab_\tau \rho^0) + u^0_n \p_n \rho^0 = 0 & \text{in } \Gamma_\Sigma[\eta^0], \\[0.5em]
    
    \rho^0 \big( \p_t u^0_\tau + (D_\tau u^0_\tau) u^0_\tau + u^0_n \p_n u^0_\tau + 2P_{E^\tau}(Au^0_\tau) \big) + \nab_\tau p^0 \\
    \hspace{2em} + \rho^0 \nab_\tau (\varphi^0_{\mathcal{B}} + \varphi^0_A) - \mu_0 \diverge_\tau ( \mathring{\sg}_\tau u^0_\tau ) + \beta_0 \nab_\tau (\p_n u^0_n) - \alpha_0 \p_n^2 u^0_\tau = 0 & \text{in } \Gamma_\Sigma[\eta^0], \\[0.5em]

    \p_n p^0 - 2\beta_0 \p_n^2 u^0_n = 0 & \text{in } \Gamma_\Sigma[\eta^0], \\[0.5em]

    \p_t \eta^0 + g_E(u^0_\tau, \nab_\tau \eta^0) = u^0_n & \text{on } \p^+ \Gamma_\Sigma[\eta^0], \\[0.5em]

    \Big( p^0 P_{E^\tau} - \mu_0 \big( \sg_\tau u^0_\tau + (\p_n u^0_n) P_{E^\tau} \big) + \beta_0(\p_n u^0_n) P_{E^\tau} \Big) \nab_\tau \eta^0 + \alpha_0 \p_n u^0_\tau \\
    \hspace{2em} = P_{\m{ext}}^0 \nab_\tau \eta^0 + P_{E^\tau} (T_{\m{ext}}^0 \nu_\Sigma) & \text{on } \p^+ \Gamma_\Sigma[\eta^0], \\[0.5em]

    p^0 - 2\beta_0 \p_n u^0_n = P_{\m{ext}}^0 & \text{on } \p^+ \Gamma_\Sigma[\eta^0], \\[0.5em]

    \alpha_0 \p_n u^0_\tau = \lambda_0 u^0_\tau & \text{on } \Sigma \times\{0\}, \\[0.5em]

    u^0_n = 0 & \text{on } \Sigma \times\{0\}.
    \end{cases}
\end{equation}

\begin{remark}\label{inc_pressure_elimination}
The normal momentum equation in \eqref{NS_inc_limit_REGIME_I} implies that $\p_n (p^0 - 2\beta_0 \p_n u^0_n) = 0$. Integrating this and employing the normal dynamic boundary condition yields the relation $p^0 - 2\beta_0 \p_n u^0_n = P_{\m{ext}}^0$ throughout $\Gamma_\Sigma[\eta^0]$,
which we may substitute into the tangential momentum and dynamic boundary equations, thereby eliminating the pressure $p^0$ from the system.  In particular, the term in the tangential momentum equation evaluates to $\nab_\tau p^0 = \nab_\tau P_{\m{ext}}^0 + 2\beta_0 \nab_\tau (\p_n u^0_n)$.  
\end{remark}

Using Lemma \ref{reynolds_transport} and Proposition \ref{horizontal_divergence}, we find that the limiting system \eqref{NS_inc_limit_REGIME_I} obeys the energy-dissipation-power balance 
\begin{equation}\label{ED_inc_limit_REGIME_I}
 \frac{d}{dt} \mathcal{E}^0_{\m{inc}} + \mathcal{D}^0_{\m{inc}} = \mathcal{P}^0_{\m{inc}},
\end{equation}
where the total leading-order energy is
\begin{equation}
 \mathcal{E}^0_{\m{inc}} = \int_{\Gamma_\Sigma[\eta^0]} \rho^0 \left( \frac{1}{2}\abs{u^0_\tau}_E^2 + \varphi^0_{\mathcal{B}} + \varphi^0_A \right) ,
\end{equation}
the limiting viscous dissipation rate is 
\begin{equation}
 \mathcal{D}^0_{\m{inc}} = \int_{\Gamma_\Sigma[\eta^0]} \left( \frac{\mu_0}{2} \abs{\mathring{\sg}_\tau u^0_\tau }_E^2 + \alpha_0 \abs{\p_n u^0_\tau}_E^2 + 3\beta_0 (\p_n u^0_n)^2 \right)  
 + \int_{\Sigma \times \{0\}} \lambda_0 \abs{u^0_\tau}_E^2,
\end{equation}
and the mechanical power is
\begin{equation}
 \mathcal{P}^0_{\m{inc}} = \int_{\p^+ \Gamma_\Sigma[\eta^0]} \left[ g_E(\nu_\Sigma,\nu_{\eta^0}^E)
 g_E\left(u_\tau^0, P_{E^\tau}(T_{\m{ext}}^0\nu_\Sigma) \right)
 - P_{\m{ext}}^0 g_E(u^0,\nu_{\eta^0}^E) \right].
\end{equation}

\subsubsection{Compressible problem}

We now consider the problem \eqref{NS_comp_uni}, assuming we have a solution tuple $(\rho^\ep,\theta^\ep, u^\ep, \eta^\ep)$ for $0 < \ep < \ep_\ast$.  In order to derive a coherent limit, we will also assume that the physical parameters scale with $\ep$ via  
\begin{equation}
 \mu = \mu_0,  \alpha = \ep^2 \alpha_0, \beta_\tau = \beta_{\tau,0}, \beta_n = \beta_{n,0}, \gamma_\tau = \gamma_{\tau,0}, \gamma_n = \gamma_{n,0}, \lambda = \ep \lambda_0, \kappa_\tau = \kappa_{\tau,0}, \text{ and } \kappa_n = \ep^2 \kappa_{n,0},
\end{equation}
where the parameters with $0$ subscript are independent of $\ep$.  We assume that $(\rho^\ep, \theta^\ep, u^\ep, \eta^\ep) \to (\rho^0,\theta^0, u^0,\eta^0)$ as $\ep \to 0$. Sending $\ep \to 0$ in \eqref{NS_comp_uni} then yields the limiting system
\begin{equation}\label{NS_comp_limit_REGIME_I}
    \begin{cases}
    \p_t \rho^0 + \diverge_\tau (\rho^0 u^0_\tau) + \p_n (\rho^0 u^0_n) = 0 & \text{in } \Gamma_\Sigma[\eta^0], \\[0.5em]
    
    \rho^0 \big( \p_t u^0_\tau + (D_\tau u^0_\tau) u^0_\tau + u^0_n \p_n u^0_\tau + 2P_{E^\tau}(Au^0_\tau) \big) + \nab_\tau P(\rho^0, \theta^0) \\
    \hspace{2em} + \rho^0 \nab_\tau (\varphi^0_{\mathcal{B}} + \varphi^0_A) - \mu_0 \diverge_\tau ( \mathring{\sg}_\tau u^0_\tau ) \\
    \hspace{2em} - \nab_\tau \big( 2\beta_{\tau,0} \diverge_\tau u^0_\tau + 2\gamma_{\tau,0} \p_n u^0_n \big) - \alpha_0 \p_n^2 u^0_\tau = 0 & \text{in } \Gamma_\Sigma[\eta^0], \\[0.5em]

    \p_n P(\rho^0, \theta^0) - \p_n \big( 2\beta_{n,0} \diverge_\tau u^0_\tau + 2\gamma_{n,0} \p_n u^0_n \big) = 0 & \text{in } \Gamma_\Sigma[\eta^0], \\[0.5em]

    \rho^0 c_v(\rho^0, \theta^0) \big( \p_t \theta^0 + g_E(u^0_\tau, \nab_\tau \theta^0) + u^0_n \p_n \theta^0 \big) \\
    \hspace{2em} - \kappa_{\tau,0} \diverge_\tau (\nab_\tau \theta^0) - \kappa_{n,0} \p_n^2 \theta^0 = -(\rho^0)^2 \theta^0 \p_\rho\p_\theta \Psi(\rho^0, \theta^0) \big( \diverge_\tau u^0_\tau + \p_n u^0_n \big) & \text{in } \Gamma_\Sigma[\eta^0], \\[0.5em]

    \p_t \eta^0 + g_E(u^0_\tau, \nab_\tau \eta^0) = u^0_n & \text{on } \p^+ \Gamma_\Sigma[\eta^0], \\[0.5em]

    \Big( P(\rho^0, \theta^0) P_{E^\tau} - \mu_0 \mathring{\sg}_\tau u^0_\tau - \big( 2\beta_{\tau,0} \diverge_\tau u^0_\tau + 2\gamma_{\tau,0} \p_n u^0_n \big) P_{E^\tau} \Big) \nab_\tau \eta^0 \\
    \hspace{2em} + \alpha_0 \p_n u^0_\tau = P_{E^\tau} (T_{\m{ext}}^0 \nu_\Sigma) + P_{\m{ext}}^0 \nab_\tau \eta^0 & \text{on } \p^+ \Gamma_\Sigma[\eta^0], \\[0.5em]

    P(\rho^0, \theta^0) - 2\beta_{n,0} \diverge_\tau u^0_\tau - 2\gamma_{n,0} \p_n u^0_n = P_{\m{ext}}^0 & \text{on } \p^+ \Gamma_\Sigma[\eta^0], \\[0.5em]

    \kappa_{n,0} \p_n \theta^0 - \kappa_{\tau,0} g_E(\nab_\tau \theta^0, \nab_\tau \eta^0) = H_{\m{ext},+}^0 & \text{on } \p^+ \Gamma_\Sigma[\eta^0], \\[0.5em]

    \alpha_0 \p_n u^0_\tau = \lambda_0 u^0_\tau & \text{on } \Sigma \times\{0\}, \\[0.5em]

    u^0_n = 0 & \text{on } \Sigma \times\{0\}, \\[0.5em]

    -\kappa_{n,0} \p_n \theta^0 = H_{\m{ext},-}^0 & \text{on } \Sigma \times\{0\}.
    \end{cases}
\end{equation}

\begin{remark}\label{comp_pressure_elimination}
As in the incompressible case, we may solve for the pressure directly using the normal momentum and dynamic boundary equations:  $P(\rho^0, \theta^0) - 2\beta_{n,0} \diverge_\tau u^0_\tau - 2\gamma_{n,0} \p_n u^0_n = P_{\m{ext}}^0$ within $\Gamma_\Sigma[\eta^0]$.  Plugging this into the tangential momentum and dynamic boundary equations then shows that the velocity evolution effectively decouples from the dynamics of the temperature.
\end{remark}

Using Lemma \ref{reynolds_transport} and Proposition \ref{horizontal_divergence}, we find that the limiting system \eqref{NS_comp_limit_REGIME_I} obeys the energy-dissipation-power-heating balance 
\begin{equation}\label{ED_comp_limit_REGIME_I}
 \frac{d}{dt} \mathcal{E}^0_{\m{cmp}} + \mathcal{D}^0_{\m{cmp}} = \mathcal{P}^0_{\m{cmp}} + \mathcal{H}^0_{\m{cmp}},
\end{equation}
where the total leading-order energy is
\begin{equation}
 \mathcal{E}^0_{\m{cmp}} = \int_{\Gamma_\Sigma[\eta^0]} \rho^0 \left( \frac{1}{2}\abs{u^0_\tau}_E^2 + e(\rho^0, \theta^0) + \varphi^0_{\mathcal{B}} + \varphi^0_A \right),
\end{equation}
the limiting viscous  dissipation rate isolates the positive-definite modes:
\begin{multline}
 \mathcal{D}^0_{\m{cmp}} =  \int_{\Sigma \times \{0\}} \lambda_0 \abs{u^0_\tau}_E^2 
\\
 +\int_{\Gamma_\Sigma[\eta^0]} \Bigg( \frac{\mu_0}{2} \abs{\mathring{\sg}_\tau u^0_\tau}_E^2 + \alpha_0 \abs{\p_n u^0_\tau}_E^2 + 2\beta_{\tau,0} (\diverge_\tau u^0_\tau)^2 
 + 2(\gamma_{\tau,0} + \beta_{n,0})(\diverge_\tau u^0_\tau)(\p_n u^0_n) + 2\gamma_{n,0} (\p_n u^0_n)^2  \Bigg),
\end{multline}
and the mechanical power and heating are given by $\mathcal{P}^0_{\m{cmp}}  =  \mathcal{P}^0_{\m{inc}}$ and  
\begin{equation}
 \mathcal{H}^0_{\m{cmp}} = \int_{\p^+ \Gamma_\Sigma[\eta^0]} g_E(\nu_\Sigma,\nu_{\eta^0}^E)
 H_{\m{ext},+}^0  + \int_{\Sigma \times \{0\}} H_{\m{ext},-}^0.
\end{equation}

\subsection{Stationary configurations}

We now consider the question of the existence of stationary (time-independent) solutions to \eqref{NS_inc_limit_REGIME_I} and \eqref{NS_comp_limit_REGIME_I} with all viscosity parameters, thermal conductivities, and $\lambda_0$ taken to be positive, and in the absence of external sources of power and heat, i.e. $T_{\m{ext}}^0=0$, $P_{\m{ext}}^0=0$, and $H_{\m{ext},\pm}^0=0$.

\subsubsection{Incompressible problem}

Suppose a solution to \eqref{NS_inc_limit_REGIME_I} exists that does not depend on time.  Then the energy-dissipation relation \eqref{ED_inc_limit_REGIME_I} requires that $\mathcal{D}^0_{\m{inc}}=0$, from which we deduce that $u^0=0$, and hence $p^0=0$.  From here we see that \eqref{NS_inc_limit_REGIME_I} is satisfied if and only if $\nab_\tau(\varphi^0_\mathcal{B} + \varphi^0_A) =0$, which is equivalent to $\Sigma$ being an equipotential of the total geopotential $\varphi^0_\mathcal{B} + \varphi^0_A$.  Somewhat strangely, if this equipotential condition is satisfied, then any free surface $\eta^0 : \Sigma \to (0,\infty)$ and density $\rho^0 : \Gamma_\Sigma[\eta^0] \to (0,\infty)$ may be selected as the remaining components of the solution tuple.

\subsubsection{Compressible problem}

Now suppose a solution to \eqref{NS_comp_limit_REGIME_I} exists that does not depend on time.  As in the incompressible case, we deduce from this that $\mathcal{D}^0_{\m{cmp}}=0$, from which we deduce that $u^0=0$.  In turn, we may multiply the $\theta^0$ equation by $\theta^0$, integrate by parts, and use the boundary conditions to deduce that  $\theta^0$ is a constant.  Similarly, the momentum equation implies that $P(\rho^0,\theta^0) =0$.  Again, we conclude from this that a solution to \eqref{NS_comp_limit_REGIME_I} exists if and only if the equipotential condition is satisfied and   $\rho^0$ can be selected with $P(\rho^0,\theta^0) =0$, in which case $\eta^0$ may be selected arbitrarily.  It should be noted, however, that for most typical gas pressure laws this requires $\rho^0=0$, which is not a particularly interesting solution, as it corresponds to pure vacuum.

\section{Asymptotic regime II: large gravity, fixed geometry}\label{sec_regime_II}

In this section we investigate the second of our asymptotic regimes.  In this one we assume that the planetary body is fixed with respect to $\ep$ but that its gravitational potential scales in such a way that the term $\nab_\tau \varphi^\ep_{\mathcal{B}}$ leaves a more interesting contribution in the $\ep \to 0$ limit of \eqref{NS_inc_uni} and \eqref{NS_comp_uni}.   In order to derive a coherent limit we must assume that $\Sigma$ is an equipotential for the gravitational potential.

\subsection{Limiting equations}

We assume that the planetary body $\mathcal{B}$ is itself fixed with respect to $\ep$ but that $G \rho_\mathcal{B} = \ep^{-1} G^0 \rho_\mathcal{B}^0$, which then crucially implies that the gravitational potential scales like $1/\ep$, i.e. $\varphi_{\mathcal{B}}^\ep = \ep^{-1} \varphi_{\mathcal{B}}^0$ for 
\begin{equation}
 \varphi_{\mathcal{B}}^0(x) = -G^0 \int_{\mathcal{B}} \frac{\rho^0_{\mathcal{B}}(y)}{\abs{x-y}} dy.
\end{equation}
Then $\varphi_{\mathcal{B}}^\ep \circ \m{N}_\ep(m,z) = \ep^{-1} \varphi_{\mathcal{B}}^0(m) + z \p_n \varphi_{\mathcal{B}}^0(m) + O(\ep)$, and in order to derive a coherent limit as $\ep \to 0$ we must assume that the first term is annihilated by $\nab_\tau$.  In other words, in order to achieve a limit in this case we are required to assume that the planet's surface $\Sigma$ is a gravitational equipotential of $\varphi_{\mathcal{B}}^0$.  We will assume this and define the local gravitational field strength $\m{g}_{\mathcal{B}}^0 : \Sigma \to \R$ via $\m{g}_{\mathcal{B}}^0 = \p_n \varphi_{\mathcal{B}}^0$.  Note that $\varphi^0_{\mathcal{B}}$ is strictly negative, constant on $\Sigma$, harmonic in $\mathcal{B}^c$, and decays to $0$ at spatial infinity.  Hopf's lemma then guarantees that $\m{g}^0_\mathcal{B} >0$ on $\Sigma$.

In what follows we assume that
\begin{equation}
 \nab_\tau^\ep ( \varphi_{\mathcal{B}}^\ep \circ \m{N}_\ep +\varphi_A \circ \m{N}_\ep) = z \nab_\tau \m{g}_{\mathcal{B}}^0 + \nab_\tau \varphi_A^0 + O(\ep)
\text{ and }
\p_n ( \varphi_{\mathcal{B}}^\ep \circ \m{N}_\ep +\varphi_A \circ \m{N}_\ep) = \m{g}_{\mathcal{B}}^0 + O(\ep)
\end{equation}
for $\varphi_A^0 = \varphi_A \vert_\Sigma$.   We also assume that $(T_{\m{ext}}^\ep,P_{\m{ext}}^\ep) \to (T_{\m{ext}}^0,P_{\m{ext}}^0)$ as $\ep \to 0$, and that in the compressible case $H_{\m{ext},\pm}^\ep \to H_{\m{ext},\pm}^0$ as $\ep \to 0$.

\subsubsection{Incompressible problem}

We now consider the problem \eqref{NS_inc_uni}, assuming we have a solution tuple $(\rho^\ep, u^\ep, p^\ep,\eta^\ep)$ for $0 < \ep < \ep_\ast$.  In order to derive a coherent limit, we will also assume that the physical parameters scale with $\ep$ via  
\begin{equation}
 \mu = \mu_0,  \alpha = \ep^2 \alpha_0, \beta = \beta_0,  \text{ and } \lambda = \ep \lambda_0,
\end{equation}
where the parameters with $0$ subscript are independent of $\ep$.  We assume that $(\rho^\ep, u^\ep, p^\ep,\eta^\ep) \to (\rho^0, u^0, p^0,\eta^0)$  as $\ep \to 0$.  Sending $\ep \to 0$ in \eqref{NS_inc_uni} then yields the limiting system
\begin{equation}\label{NS_inc_limit_REGIME_II}
    \begin{cases}
    \diverge_\tau u^0_\tau + \p_n u^0_n = 0 & \text{in } \Gamma_\Sigma[\eta^0], \\[0.5em]
    \p_t \rho^0 + g_E(u^0_\tau, \nab_\tau \rho^0) + u^0_n \p_n \rho^0 = 0 & \text{in } \Gamma_\Sigma[\eta^0], \\[0.5em]
    
    \rho^0 \big( \p_t u^0_\tau + (D_\tau u^0_\tau) u^0_\tau + u^0_n \p_n u^0_\tau + 2P_{E^\tau}(Au^0_\tau) \big) + \nab_\tau p^0 \\
    \hspace{2em} + \rho^0 \nab_\tau (z \m{g}^0_{\mathcal{B}} + \varphi^0_A) - \mu_0 \diverge_\tau ( \mathring{\sg}_\tau u^0_\tau ) + \beta_0 \nab_\tau (\p_n u^0_n) - \alpha_0 \p_n^2 u^0_\tau = 0 & \text{in } \Gamma_\Sigma[\eta^0], \\[0.5em]

    \p_n p^0 + \rho^0 \m{g}^0_{\mathcal{B}}  - 2\beta_0 \p_n^2 u^0_n = 0 & \text{in } \Gamma_\Sigma[\eta^0], \\[0.5em]

    \p_t \eta^0 + g_E(u^0_\tau, \nab_\tau \eta^0) = u^0_n & \text{on } \p^+ \Gamma_\Sigma[\eta^0], \\[0.5em]

    \Big( p^0 P_{E^\tau} - \mu_0 \big( \sg_\tau u^0_\tau + (\p_n u^0_n) P_{E^\tau} \big) + \beta_0(\p_n u^0_n) P_{E^\tau} \Big) \nab_\tau \eta^0 + \alpha_0 \p_n u^0_\tau \\
    \hspace{2em} = P_{\m{ext}}^0 \nab_\tau \eta^0 + P_{E^\tau} (T_{\m{ext}}^0 \nu_\Sigma) & \text{on } \p^+ \Gamma_\Sigma[\eta^0], \\[0.5em]

    p^0 - 2\beta_0 \p_n u^0_n = P_{\m{ext}}^0 & \text{on } \p^+ \Gamma_\Sigma[\eta^0], \\[0.5em]

    \alpha_0 \p_n u^0_\tau = \lambda_0 u^0_\tau & \text{on } \Sigma \times\{0\}, \\[0.5em]

    u^0_n = 0 & \text{on } \Sigma \times\{0\}.
    \end{cases}
\end{equation}

\begin{remark} 
The normal momentum equation in \eqref{NS_inc_limit_REGIME_II} implies that $\p_n (p^0 - 2\beta_0 \p_n u^0_n) = -\rho^0 \m{g}^0_{\mathcal{B}}$. Integrating this vertically over $(z,\eta^0)$ and employing the normal dynamic boundary condition yields the identity $p^0 - 2\beta_0 \p_n u^0_n = P_{\m{ext}}^0 + \m{g}^0_{\mathcal{B}} \int_z^{\eta^0} \rho^0$ in $\Gamma_\Sigma[\eta^0]$. We may substitute this into the tangential momentum and dynamic boundary equations, thereby eliminating $p^0$ from the system. In particular, the pressure gradient term in the tangential momentum equation evaluates to $\nab_\tau p^0 = \nab_\tau P_{\m{ext}}^0 + 2\beta_0 \nab_\tau (\p_n u^0_n) + \nab_\tau  (\m{g}^0_{\mathcal{B}}\int_z^{\eta^0} \rho^0)$.   In this asymptotic regime this provides a crucial coupling of the velocity $u^0$ to the free surface $\eta^0$ that was lacking in Regime I.
\end{remark}

Using Lemma \ref{reynolds_transport} and Proposition \ref{horizontal_divergence}, we find that the limiting system \eqref{NS_inc_limit_REGIME_II} obeys the energy-dissipation-power balance 
\begin{equation}\label{ED_inc_limit_REGIME_II}
 \frac{d}{dt} \mathcal{E}^0_{\m{inc}} + \mathcal{D}^0_{\m{inc}} = \mathcal{P}^0_{\m{inc}},
\end{equation}
where the total leading-order energy is
\begin{equation}
 \mathcal{E}^0_{\m{inc}} = \int_{\Gamma_\Sigma[\eta^0]} \rho^0 \left( \frac{1}{2}\abs{u^0_\tau}_E^2 + z \m{g}^0_{\mathcal{B}} + \varphi^0_A \right) ,
\end{equation}
the limiting viscous dissipation rate is 
\begin{equation}
 \mathcal{D}^0_{\m{inc}} = \int_{\Gamma_\Sigma[\eta^0]} \left( \frac{\mu_0}{2} \abs{\mathring{\sg}_\tau u^0_\tau}_E^2 + \alpha_0 \abs{\p_n u^0_\tau}_E^2 + 3\beta_0 (\p_n u^0_n)^2 \right)  
 + \int_{\Sigma \times \{0\}} \lambda_0 \abs{u^0_\tau}_E^2,
\end{equation}
and the mechanical power is
\begin{equation}
\mathcal{P}^0_{\m{inc}} = \int_{\p^+ \Gamma_\Sigma[\eta^0]}
\left[ g_E(\nu_\Sigma,\nu_{\eta^0}^E) g_E\left( u_\tau^0, P_{E^\tau}(T_{\m{ext}}^0\nu_\Sigma)
\right)
-
P_{\m{ext}}^0 g_E(u^0,\nu_{\eta^0}^E)
\right].
\end{equation}

\subsubsection{Compressible problem}

We now consider the problem \eqref{NS_comp_uni}, assuming we have a solution tuple $(\rho^\ep,\theta^\ep, u^\ep, \eta^\ep)$ for $0 < \ep < \ep_\ast$.  In order to derive a coherent limit, we will also assume that the physical parameters scale with $\ep$ via  
\begin{equation}
 \mu = \mu_0,  \alpha = \ep^2 \alpha_0, \beta_\tau = \beta_{\tau,0}, \beta_n = \beta_{n,0}, \gamma_\tau = \gamma_{\tau,0}, \gamma_n = \gamma_{n,0}, \lambda = \ep \lambda_0, \kappa_\tau = \kappa_{\tau,0}, \text{ and } \kappa_n = \ep^2 \kappa_{n,0},
\end{equation}
where the parameters with $0$ subscript are independent of $\ep$.  We assume that $(\rho^\ep, \theta^\ep, u^\ep, \eta^\ep) \to (\rho^0,\theta^0, u^0,\eta^0)$ as $\ep \to 0$. Sending $\ep \to 0$ in \eqref{NS_comp_uni} then yields the limiting system
\begin{equation}\label{NS_comp_limit_REGIME_II}
    \begin{cases}
    \p_t \rho^0 + \diverge_\tau (\rho^0 u^0_\tau) + \p_n (\rho^0 u^0_n) = 0 & \text{in } \Gamma_\Sigma[\eta^0], \\[0.5em]
    
    \rho^0 \big( \p_t u^0_\tau + (D_\tau u^0_\tau) u^0_\tau + u^0_n \p_n u^0_\tau + 2P_{E^\tau}(Au^0_\tau) \big) + \nab_\tau P(\rho^0, \theta^0) \\
    \hspace{2em} + \rho^0 \nab_\tau (z \m{g}^0_{\mathcal{B}} + \varphi^0_A) - \mu_0 \diverge_\tau ( \mathring{\sg}_\tau u^0_\tau ) \\
    \hspace{2em} - \nab_\tau \big( 2\beta_{\tau,0} \diverge_\tau u^0_\tau + 2\gamma_{\tau,0} \p_n u^0_n \big) - \alpha_0 \p_n^2 u^0_\tau = 0 & \text{in } \Gamma_\Sigma[\eta^0], \\[0.5em]

    \p_n P(\rho^0, \theta^0) + \rho^0 \m{g}^0_{\mathcal{B}}  - \p_n \big( 2\beta_{n,0} \diverge_\tau u^0_\tau + 2\gamma_{n,0} \p_n u^0_n \big) = 0 & \text{in } \Gamma_\Sigma[\eta^0], \\[0.5em]

    \rho^0 c_v(\rho^0, \theta^0) \big( \p_t \theta^0 + g_E(u^0_\tau, \nab_\tau \theta^0) + u^0_n \p_n \theta^0 \big) \\
    \hspace{2em} - \kappa_{\tau,0} \diverge_\tau (\nab_\tau \theta^0) - \kappa_{n,0} \p_n^2 \theta^0 = -(\rho^0)^2 \theta^0 \p_\rho\p_\theta \Psi(\rho^0, \theta^0) \big( \diverge_\tau u^0_\tau + \p_n u^0_n \big) & \text{in } \Gamma_\Sigma[\eta^0], \\[0.5em]

    \p_t \eta^0 + g_E(u^0_\tau, \nab_\tau \eta^0) = u^0_n & \text{on } \p^+ \Gamma_\Sigma[\eta^0], \\[0.5em]

    \Big( P(\rho^0, \theta^0) P_{E^\tau} - \mu_0 \mathring{\sg}_\tau u^0_\tau - \big( 2\beta_{\tau,0} \diverge_\tau u^0_\tau + 2\gamma_{\tau,0} \p_n u^0_n \big) P_{E^\tau} \Big) \nab_\tau \eta^0 \\
    \hspace{2em} + \alpha_0 \p_n u^0_\tau = P_{E^\tau} (T_{\m{ext}}^0 \nu_\Sigma) + P_{\m{ext}}^0 \nab_\tau \eta^0 & \text{on } \p^+ \Gamma_\Sigma[\eta^0], \\[0.5em]

    P(\rho^0, \theta^0) - 2\beta_{n,0} \diverge_\tau u^0_\tau - 2\gamma_{n,0} \p_n u^0_n = P_{\m{ext}}^0 & \text{on } \p^+ \Gamma_\Sigma[\eta^0], \\[0.5em]

    \kappa_{n,0} \p_n \theta^0 - \kappa_{\tau,0} g_E(\nab_\tau \theta^0, \nab_\tau \eta^0) = H_{\m{ext},+}^0 & \text{on } \p^+ \Gamma_\Sigma[\eta^0], \\[0.5em]

    \alpha_0 \p_n u^0_\tau = \lambda_0 u^0_\tau & \text{on } \Sigma \times\{0\}, \\[0.5em]

    u^0_n = 0 & \text{on } \Sigma \times\{0\}, \\[0.5em]

    -\kappa_{n,0} \p_n \theta^0 = H_{\m{ext},-}^0 & \text{on } \Sigma \times\{0\}.
    \end{cases}
\end{equation}

\begin{remark} 
As in the incompressible case, integrating the normal momentum equation vertically over $(z,\eta^0)$ and applying the normal dynamic boundary condition yields the hydrostatic balance within $\Gamma_\Sigma[\eta^0]$:
\begin{equation}
 P(\rho^0, \theta^0) - 2\beta_{n,0} \diverge_\tau u^0_\tau - 2\gamma_{n,0} \p_n u^0_n = P_{\m{ext}}^0 + \m{g}^0_{\mathcal{B}} \int_z^{\eta^0} \rho^0 .
\end{equation}
Substituting this into the tangential momentum and dynamic boundary equations eliminates the thermodynamic pressure gradient $\nab_\tau P(\rho^0, \theta^0)$.  Again, this equation provides a crucial coupling of $u^0$ and $\eta^0$.
\end{remark}

Using Lemma \ref{reynolds_transport} and Proposition \ref{horizontal_divergence}, we find that the limiting system \eqref{NS_comp_limit_REGIME_II} obeys the energy-dissipation-power-heating balance 
\begin{equation}\label{ED_comp_limit_REGIME_II}
 \frac{d}{dt} \mathcal{E}^0_{\m{cmp}} + \mathcal{D}^0_{\m{cmp}} = \mathcal{P}^0_{\m{cmp}} + \mathcal{H}^0_{\m{cmp}},
\end{equation}
where the total leading-order energy is
\begin{equation}
 \mathcal{E}^0_{\m{cmp}} = \int_{\Gamma_\Sigma[\eta^0]} \rho^0 \left( \frac{1}{2}\abs{u^0_\tau}_E^2 + e(\rho^0, \theta^0) + z \m{g}^0_{\mathcal{B}} + \varphi^0_A \right),
\end{equation}
the limiting viscous  dissipation rate isolates the dissipation:
\begin{multline}
 \mathcal{D}^0_{\m{cmp}} =  \int_{\Sigma \times \{0\}} \lambda_0 \abs{u^0_\tau}_E^2 
 \\
 +\int_{\Gamma_\Sigma[\eta^0]} \Bigg( \frac{\mu_0}{2} \abs{\mathring{\sg}_\tau u^0_\tau}_E^2 + \alpha_0 \abs{\p_n u^0_\tau}_E^2 + 2\beta_{\tau,0} (\diverge_\tau u^0_\tau)^2 
 + 2(\gamma_{\tau,0} + \beta_{n,0})(\diverge_\tau u^0_\tau)(\p_n u^0_n) + 2\gamma_{n,0} (\p_n u^0_n)^2  \Bigg),
\end{multline}
and the mechanical power and heating are given by $\mathcal{P}^0_{\m{cmp}} = \mathcal{P}^0_{\m{inc}}$ and 
\begin{equation}
 \mathcal{H}^0_{\m{cmp}} = \int_{\p^+ \Gamma_\Sigma[\eta^0]} g_E(\nu_\Sigma,\nu_{\eta^0}^E)
 H_{\m{ext},+}^0  + \int_{\Sigma \times \{0\}} H_{\m{ext},-}^0.
\end{equation}

\subsection{Stationary configurations}

We now consider the question of the existence of stationary (time-independent) solutions to \eqref{NS_inc_limit_REGIME_II} and \eqref{NS_comp_limit_REGIME_II} with all viscosity parameters, thermal conductivities, and $\lambda_0$ taken to be positive, and in the absence of external sources of power and heat, i.e. $T_{\m{ext}}^0=0$, $P_{\m{ext}}^0=0$, and $H_{\m{ext},\pm}^0=0$.

In both the incompressible and compressible cases it will be useful to introduce the effective geopotential $\Phi : \Sigma \times \R \to \R$ given by $\Phi(m,z) = z \m{g}^0_{\mathcal{B}}(m) + \varphi^0_A(m)$.  Note that since $\m{g}^0_\mathcal{B} >0$,  the equation $\Phi(m,z) = C$ for some given constant $C \in \R$ can be solved explicitly via 
\begin{equation}
 z = \frac{C- \varphi^0_A(m)}{\m{g}^0_\mathcal{B}(m)}.
\end{equation}
We deduce from this that the level-sets of $\Phi$ are globally defined graphs over $\Sigma$, and hence connected sets.

\subsubsection{Incompressible problem}

Suppose a solution to \eqref{NS_inc_limit_REGIME_II} exists that does not depend on time.  Then the energy-dissipation relation \eqref{ED_inc_limit_REGIME_II} requires that $\mathcal{D}^0_{\m{inc}}=0$, from which we deduce that $u^0=0$. The momentum equations then reduce to
\begin{equation}
 \nab_\tau p^0 = -\rho^0 \nab_\tau (z \m{g}^0_{\mathcal{B}} + \varphi^0_A)  \text{ and } \p_n p^0 = -\rho^0 \m{g}^0_{\mathcal{B}}.
\end{equation}
We may rewrite the previous identity in terms of $\Phi$ as
\begin{equation}\label{stat_soln_inc_reg_II}
d p^0 = -\rho^0 d \Phi. 
\end{equation}
Define the graph map $\iota : \Sigma \to \p^+\Gamma_{\Sigma}[\eta^0]$ via $\iota(m) = (m,\eta^0(m))$.  Since $u^0=0$ the boundary conditions imply  that $p^0 \circ \iota =0$, and hence \eqref{stat_soln_inc_reg_II} allows us to compute
\begin{equation}
 0 = d(p^0 \circ \iota) = \iota^\ast(d p^0) = - \iota^\ast(\rho^0 d \Phi) = - (\rho^0\circ \iota)     d(\Phi \circ \iota).
\end{equation}
Assuming that $\rho^0 >0$, we conclude that $d(\Phi \circ \iota) =0$, but since $\Sigma$ is connected this implies that $\Phi \circ \iota =C$ for some constant $C\in \R$.  In other words, $C = \Phi(m,\eta^0(m)) = \eta^0(m) \m{g}^0_{\mathcal{B}}(m) + \varphi^0_A(m)$ for $m \in \Sigma$, which we may rewrite as
\begin{equation}\label{stat_soln_inc_reg_II_eta_form}
 \eta^0(m) = \frac{C - \varphi^0_A(m)}{\m{g}^0_{\mathcal{B}}(m)} = \frac{C + \hal \abs{Am}^2}{\m{g}^0_{\mathcal{B}}(m)} \text{ for } m \in \Sigma.
\end{equation}
Since we must have that $\eta^0 >0$, we must choose the constant $C$ such that $C > \max\limits_{\Sigma} \varphi^0_A$, though the precise choice of $C$ can also be made by fixing a fluid volume.  Thus, the free surface is a level-set of the effective geopotential $\Phi$.

\subsubsection{Compressible problem}

Now suppose a solution to \eqref{NS_comp_limit_REGIME_II} exists that does not depend on time. As in the incompressible case, we deduce from $\mathcal{D}^0_{\m{cmp}}=0$ that $u^0=0$.  This and the $\theta^0$ equation then imply  that $\theta^0$ is a constant.  We then rewrite the momentum equations as 
\begin{equation}\label{stat_soln_comp_reg_II}
 \nab^E P(\rho^0, \theta^0) = -\rho^0 \nab^E \Phi.
\end{equation}
Arguing as in the incompressible case, but using the boundary condition $P(\rho^0,\theta^0) \vert_{z=\eta^0} =0$, we deduce that $\rho^0$ is a function of $\Phi$ and that 
\begin{equation}
 \eta^0(m) = \frac{C - \varphi^0_A(m)}{\m{g}^0_{\mathcal{B}}(m)}  \text{ for } m \in \Sigma,
\end{equation}
where $C >0$ is a constant such that $\eta^0 >0$.  

In fact, we can compute $\rho^0$ somewhat more precisely.  Introducing the specific enthalpy 
\begin{equation}
h(\rho) = \int_1^\rho s^{-1} \p_s P(s, \theta^0) ds, 
\end{equation}
which satisfies $\nab^E h(\rho^0) = (\rho^0)^{-1} \nab^E P(\rho^0, \theta^0)$, the momentum balance \eqref{stat_soln_comp_reg_II} simplifies to $\nab^E h(\rho^0) = -\nab^E \Phi$.  Hence, there is a constant $C_0 \in \R$ such that $h(\rho^0) + \Phi = C_0$, and upon inverting $h$ we conclude that 
\begin{equation}
 \rho^0(m,z) =  h^{-1}(C_0 - z \m{g}^0_{\mathcal{B}}(m) - \varphi^0_A(m)).
\end{equation}
Moreover, the two constants and the enthalpy determine the boundary density via $\rho^0 \vert_{z = \eta^0} = h^{-1}(C_0 - C)$.

\section{Asymptotic regime III: large gravity, large geometry}\label{sec_regime_III}

In this section we investigate the third of our asymptotic regimes.  In this regime we assume that the planetary body expands homothetically like $1/\ep$ with a density distribution that scales the gravitational potential like $1/\ep^2$.  This then makes the gravitational and centrifugal forces scale like $1/\ep$.  To derive a coherent limit as $\ep \to 0$ we have to pick a reference point $m_0\in \Sigma$ and reformulate the systems  \eqref{NS_inc_uni} and \eqref{NS_comp_uni} in $T_{m_0} \Sigma \times  \R$.  Assuming that $\Sigma$ is an equipotential for the geopotential, we derive a version of the primitive system with $f$-plane approximation.

\subsection{Reformulation}

We assume that we are given a reference body $\mathcal{B}$ with surface $\Sigma$, satisfying all of the assumptions from Section \ref{sec_planetary_fluid}.  For $0 < \ep < 1$ we then consider the expanded, rescaled body $\mathcal{B}^\ep = \ep^{-1} \mathcal{B}$ with its rescaled surface $\Sigma^\ep = \ep^{-1} \Sigma$.  We will then employ the reformulations \eqref{NS_inc_uni} and \eqref{NS_comp_uni} within the sets $\Gamma_{\Sigma^\ep}[\eta^\ep]$ for $\eta^\ep : \Sigma^\ep \times [0,\infty) \to (0,\infty)$.

\subsubsection{Gravity and constant geopotential assumption}

We assume the reference body has a density function $\rho_{\mathcal{B}} : \mathcal{B} \to (0,\infty)$ and define its rescaled density $\rho_{\mathcal{B}^\ep} : \mathcal{B}^\ep \to (0,\infty)$ via $\rho_{\mathcal{B}^\ep}(x) = \rho_{\mathcal{B}}(\ep x)$.  Writing $\varphi_{\mathcal{B}^\ep}$ for the gravitational potential generated by $\mathcal{B}^\ep$, we then compute 
\begin{equation}
 \varphi_{\mathcal{B}^\ep}(x) = -G \int_{\mathcal{B}^\ep} \frac{\rho_{\mathcal{B}^\ep}(y)}{\abs{x-y}} dy = -\frac{G}{\ep^3} \int_{\mathcal{B}} \frac{\rho_{\mathcal{B}}(y)}{\abs{x-\ep^{-1}y}} dy = \frac{1}{\ep^2} \varphi_{\mathcal{B}}(\ep x),
\end{equation}
where $\varphi_{\mathcal{B}}$ is the gravitational potential generated by $\mathcal{B}$.  On the other hand, we trivially have $\varphi_A(x) = \ep^{-2} \varphi_A(\ep x)$ for all $x \in \R^3$.  Thus, if we define $\Phi : \R^3 \to \R$ via $\Phi = \varphi_{\mathcal{B}} + \varphi_A$ and $\Phi^\ep = \varphi_{\mathcal{B}^\ep} + \varphi_A$, then $\Phi^\ep(x) = \ep^{-2} \Phi(\ep x)$.

Consider a point $m \in \Sigma$ and $\ep^{-1} m \in \Sigma^\ep$.  Then a Taylor expansion shows that
\begin{equation}\label{Phiep_expansion}
 \Phi^\ep(\ep^{-1} m + \ep z \nu_{\Sigma^\ep}(\ep^{-1} m))  = \ep^{-2} \Phi(m + \ep^2 z \nu_{\Sigma}( m)) = \ep^{-2} \Phi(m) + z \nab \Phi(m)\cdot \nu_{\Sigma}(m) + O(\ep^2).
\end{equation}
In order to obtain a coherent limit in this asymptotic regime we must assume that the term $\ep^{-2} \Phi(m)$ is annihilated by differential operators, i.e. that $\Phi$ is constant on $\Sigma$.  In other words, we will assume that $\Sigma$ is an equipotential for the total geopotential $\Phi$, which in turn means that $\Sigma^\ep$ is an equipotential for $\Phi^\ep$.

Equation \eqref{Phiep_expansion} suggests that the quantity $\nab \Phi(m)\cdot \nu_{\Sigma}(m)$ will play an important role in the $\ep \to 0$ limit.  This is indeed the case, and so it is instructive to examine the sign of this term.  In principle, this can be arbitrary, but under certain assumptions on the mass density relative to the rotation rate we can appeal to Hopf's lemma to again guarantee positivity.

\begin{lem}\label{effective_gravity_positivity}
Suppose that $\rho_{\mathcal{B}}$ and $A$ satisfy the bound
\begin{equation}\label{mass_shedding_bound}
 4 \pi G \inf_{x \in \mathcal{B}} \rho_{\mathcal{B}}(x) > \tr(A A^T) = 2\abs{\omega}^2.
\end{equation}
If $\Sigma = \p\mathcal{B}$ is a level-set of the total geopotential $\Phi = \varphi_{\mathcal{B}} + \varphi_A$, then  $\nab \Phi \cdot \nu_\Sigma > 0$ on  $\Sigma$.
\end{lem}
\begin{proof}
Within the set $\mathcal{B}$ we use \eqref{mass_shedding_bound} to compute 
\begin{equation}
 \Delta \Phi(x) = 4 \pi G \rho_{\mathcal{B}}(x) - 2\abs{\omega}^2 >0
\end{equation}
to learn that $\Phi$ is subharmonic in $\mathcal{B}$.  The weak maximum principle then implies that $\Phi$ attains its  maximum over $\overline{\mathcal{B}}$ on $\Sigma = \p \mathcal{B}$.  However, since $\Sigma$ is a level-set of $\Phi$, this maximum is attained at all points of $\Sigma$.  Hopf's lemma then guarantees that  $\nab \Phi \cdot \nu_\Sigma > 0$ on $\Sigma$.
\end{proof}

\begin{remark}\label{gravity_sign_flip}
In general, the normal derivative $\nab \Phi \cdot \nu_\Sigma$ may change sign on a level-set of $\Phi$.   Indeed, consider a perfectly spherical body $\mathcal{B}=B(0,1)$ and $\Sigma= \p B(0,1) = \mathbb{S}^2$.  Fix a parameter  $0 <a<2/15$  and suppose $\mathcal{B}$ has density and angular velocity
\begin{equation}
 \rho_{\mathcal{B}}(x)=\frac{35x_3^2+2-15a}{20\pi G} >0  \text{ and } \omega=\sqrt{\frac25}\,e_3.
\end{equation}
Elementary computations show that  $\m{m}_{\mathcal{B}}=(3/5-a)/G >0$, $\m{c}_{\mathcal{B}}=0$, and $e_3$ is an eigenvector of the inertia tensor $\m{I}_\mathcal{B}$.  The associated total geopotential is given, for $\abs{x} \ge 1$, by
\begin{equation}
 \Phi(x) =\frac{a-3/5}{\abs{x}}  +\frac{\abs{x}^2-3x_3^2}{15\abs{x}^5}  -\frac{x_1^2+x_2^2}{5}, 
\end{equation}
which implies, since $\nu_\Sigma(m)=m$, that 
\begin{equation}
 \Phi\vert_\Sigma=a-\frac{11}{15}  \text{ and }   \nab\Phi(m)\cdot\nu_\Sigma(m)=m_3^2-a
  \text{ for } m\in\Sigma.
\end{equation}
Thus, $\Sigma$ is an equipotential and $\nab \Phi(m) \cdot \nu_\Sigma(m) <0$ if and only if  $\abs{m_3}<\sqrt{a}$, which corresponds to an equatorial belt.  
\end{remark}

\subsubsection{Tangent space parameterization}

Fix a point $m_0 \in \Sigma$, write $n = \nu_{\Sigma}(m_0)$, and pick $L_0 >0$ less than the injectivity radius at $m_0$.  In particular, this means that $\exp_{m_0} : B_{m_0}(0,L_0)  \to \Sigma$ is a smooth diffeomorphism onto its image, where here $B_{m_0}(0,R) \subset T_{m_0} \Sigma$ is the open ball of radius $R$ with respect to norm $\norm{\cdot}_{m_0}$ induced by the Riemannian metric on $\Sigma$.  Note that $\exp_{\ep^{-1} m_0} : T_{\ep^{-1} m_0} \Sigma^\ep \to \Sigma^\ep$ satisfies $\exp_{\ep^{-1} m_0}(v) = \ep^{-1} \exp_{m_0}(\ep v)$, which in particular means that the injectivity radius of $\Sigma^\ep$ at $\ep^{-1} m_0$ is larger than $\ep^{-1} L_0$.  In turn, this means that the map $q_\ep : 
B_{m_0}(0,\ep^{-1} L_0) \to \Sigma^\ep$ defined by $q_\ep(v) = \ep^{-1} \exp_{m_0}(\ep v)$ is a smooth diffeomorphism onto its image.  Although $B_{m_0}(0,\ep^{-1} L_0)$ is defined via the fixed metric on $\Sigma$, it will be convenient to endow it with the pullback metric $G^\ep = q_\ep^\ast g_{\Sigma^\ep}$.  Then $q_\ep$ is an isometric embedding as well.

Now, given any point $x \in \R^3$ we may uniquely write $x = x_\tau + x_n n$ with $x_\tau \in T_{m_0}\Sigma$.  Given $\bar{\eta} : B_{m_0}(0,\ep^{-1} L_0)  \times [0,\infty) \to (0,\infty)$, we define 
\begin{equation}
 \mathcal{T}^\ep_{m_0}[\bar{\eta}] = \{x = x_\tau + x_n n \in \R^3 \st \norm{x_\tau}_{m_0} < \ep^{-1} L_0 \text{ and } 0 < x_n < \bar{\eta}(x_\tau,t) \},
\end{equation}
\begin{equation}
    \p^+ \mathcal{T}^\ep_{m_0}[\bar{\eta}] = \left\{ x = x_\tau + x_n n \in \R^3 \st \norm{x_\tau}_{m_0} < \ep^{-1} L_0 \text{ and } x_n = \bar{\eta}(x_\tau,t) \right\},
\end{equation}
and 
\begin{equation}
    \p^- \mathcal{T}^\ep_{m_0}[\bar{\eta}] = \left\{ x = x_\tau + x_n n \in \R^3 \st \norm{x_\tau}_{m_0} < \ep^{-1} L_0 \text{ and } x_n = 0 \right\},
\end{equation}
and endow these with the metric $G^\ep \oplus g_{\R n}$ induced by the inclusion in $B_{m_0}(0,\ep^{-1} L_0) \times \R n$.  Assuming $\bar{\eta} = \eta^\ep \circ q_\ep$, this allows us to define $Q_\ep :  \mathcal{T}^\ep_{m_0}[\bar{\eta}] \to \Gamma_{\Sigma^\ep}[\eta^\ep]$ via $Q_\ep(x) = (q_\ep(x_\tau), x_n)$, which is a diffeomorphism onto its image and an isometric embedding as well.  The product metric induces a covariant derivative on $\mathcal{T}^\ep_{m_0}[\bar{\eta}]$ that naturally splits into a horizontal covariant derivative, which we denote by $\nab^{G^\ep}$, and a normal derivative $\p_n = \nab^{G^\ep \oplus g_{\R n}}_n$. 

The pullback $Q_\ep^\ast E^\tau$ is then isometrically isomorphic to the trivial bundle $\mathcal{T}^\ep_{m_0}[\bar{\eta}] \times T_{m_0} \Sigma$.  Indeed, the map $\mathcal{J} :  \mathcal{T}^\ep_{m_0}[\bar{\eta}] \times T_{m_0} \Sigma \to Q_\ep^\ast E^\tau$ defined by $\mathcal{J}(x,v) = (x, Dq_\ep(x_\tau) v)$ is an isometric isomorphism.  This is a crucial fact, as the reformulations \eqref{NS_inc_uni} and \eqref{NS_comp_uni} are given entirely in terms of scalars and sections of $E^\tau$.

It will be convenient to define the maps $\bar{\mathcal{S}}_{\Sigma^\ep}, \bar{\mathcal{M}}_\ep : \mathcal{T}^\ep_{m_0}[\bar{\eta}] \to \L(T_{m_0} \Sigma)$ via 
\begin{equation}
    \bar{\mathcal{S}}_{\Sigma^\ep}(x) = (Dq_\ep(x_\tau))^{-1} \mathcal{S}_{\Sigma^\ep}(q_\ep(x_\tau)) Dq_\ep(x_\tau)
\text{ and }  \bar{\mathcal{M}}_\ep(x) = \big(I_{T_{m_0}\Sigma} - \ep x_n \bar{\mathcal{S}}_{\Sigma^\ep}(x)\big)^{-1}. 
\end{equation}
Note that $\bar{\mathcal{S}}_{\Sigma^\ep}$ is the shape operator on $B_{m_0}(0,\ep^{-1} L_0)$ relative to the metric $G^\ep$, extended as a constant in the normal direction.  These then allow us to define a collection of rescaled differential operators acting on $F : \mathcal{T}^\ep_{m_0}[\bar{\eta}] \to \R$,  $V : \mathcal{T}^\ep_{m_0}[\bar{\eta}] \to T_{m_0} \Sigma$, and $L : \mathcal{T}^\ep_{m_0}[\bar{\eta}] \to \L(T_{m_0} \Sigma)$ as follows.
\begin{enumerate}
    \item The tangential gradient of $F$ is $\overline{\nab}_\tau^\ep F = \bar{\mathcal{M}}_\ep \nab^{G^\ep} F :  \mathcal{T}^\ep_{m_0}[\bar{\eta}] \to T_{m_0} \Sigma$.
    \item The tangential covariant derivative is $\overline{D}_\tau^\ep V :  \mathcal{T}^\ep_{m_0}[\bar{\eta}] \to \L(T_{m_0} \Sigma)$ defined by its action via  $(\overline{D}_\tau^\ep V)X = \nab^{G^\ep}_{\bar{\mathcal{M}}_\ep X} V$.
    \item The tangential divergence is $\overline{\diverge}_\tau^\ep V = \operatorname{tr}_{G^\ep}(\overline{D}_\tau^\ep V) :  \mathcal{T}^\ep_{m_0}[\bar{\eta}] \to \R$.
    \item The tangential symmetrized derivative is $\overline{\sg}_\tau^\ep V = \overline{D}_\tau^\ep V + (\overline{D}_\tau^\ep V)^{\star} : \mathcal{T}^\ep_{m_0}[\bar{\eta}] \to \L(T_{m_0} \Sigma)$, where $\star$ denotes the metric adjoint with respect to the $G^\ep$ inner product.
    \item The tangential trace-free symmetrized derivative is $\overline{\mathring{\sg}}_\tau^\ep V = \overline{\sg}_\tau^\ep V - (\overline{\diverge}_\tau^\ep V) I_{T_{m_0}\Sigma} : \mathcal{T}^\ep_{m_0}[\bar{\eta}] \to \L(T_{m_0} \Sigma)$.
    \item The divergence $\overline{\diverge}_\tau^\ep L: \mathcal{T}^\ep_{m_0}[\bar{\eta}] \to T_{m_0} \Sigma$ is defined by 
    \begin{equation}
     \overline{\diverge}_\tau^\ep L = \sum_{i=1}^2 (\nab^{G^\ep}_{\bar{\mathcal{M}}_\ep e_i} L) e_i = \sum_{i=1}^2 \left[ \nab^{G^\ep}_{\bar{\mathcal{M}}_\ep e_i} (L e_i) - L(\nab^{G^\ep}_{\bar{\mathcal{M}}_\ep e_i} e_i) \right],
    \end{equation}
    where $\{e_1, e_2\}$ is any local frame of $\mathcal{T}^\ep_{m_0}[\bar{\eta}] \times T_{m_0}\Sigma$ that is pointwise orthonormal with respect to $G^\ep$.
\end{enumerate}
Of course, the point of introducing these is that they are related to the operators we defined in $\Gamma_{\Sigma^\ep}[\eta^\ep]$.  Indeed, suppose $f : \Gamma_{\Sigma^\ep}[\eta^\ep] \to \R$, $v \in \Sec(E^\tau)$, and $\ell \in \Sec(\L(E^\tau))$  and write $F :  \mathcal{T}^\ep_{m_0}[\bar{\eta}] \to \R$, $V :  \mathcal{T}^\ep_{m_0}[\bar{\eta}] \to T_{m_0} \Sigma$, and $L :\mathcal{T}^\ep_{m_0}[\bar{\eta}] \to \L(T_{m_0} \Sigma)$ via 
\begin{equation}
    F  = f \circ Q_\ep,      V = \mathcal{J}^{-1} Q_\ep^\ast v = \mathcal{J}^{-1} (v \circ Q_\ep)  =  (Dq_\ep)^{-1} (v \circ Q_\ep),  \text{ and } L = \mathcal{J}^{-1} \circ (\ell \circ Q_\ep) \circ \mathcal{J}.
\end{equation}
Then 
\begin{equation}
    (\nab_\tau^\ep f) \circ Q_\ep   = \mathcal{J}\circ ( \overline{\nab}_\tau^\ep F ) \text{ and } (\p_n f) \circ Q_\ep = \p_n F,
\end{equation}
\begin{equation}
    (D_\tau^\ep v) \circ  Q_\ep  = \mathcal{J} \circ (\overline{D}_\tau^\ep V)  \circ \mathcal{J}^{-1}, \quad 
    (\diverge_\tau^\ep v) \circ Q_\ep  = \overline{\diverge}_\tau^\ep V, \text{ and }
    (\mathring{\sg}_\tau^\ep v) \circ Q_\ep  = \mathcal{J} \circ (\overline{\mathring{\sg}}_\tau^\ep V) \circ \mathcal{J}^{-1},
\end{equation}
and 
\begin{equation}
 (\diverge^\ep_\tau \ell) \circ Q_\ep = \mathcal{J} \circ (\overline{\diverge}_\tau^\ep L), \; (\ell v) \circ Q_\ep = \mathcal{J}(L V), \text{ and } \tr(\ell) \circ Q_\ep = \tr_{G^\ep}(L).
\end{equation}
Furthermore, the metric inner product, normal derivatives, and endomorphism operations pull back naturally: for $w \in \Sec(E^\tau)$ with pullback $W \in \mathcal{T}^\ep_{m_0}[\bar{\eta}] \to T_{m_0} \Sigma$, we have
\begin{equation}
    g_E(v, w) \circ Q_\ep = G^\ep(V, W) \text{ and } (\p_n v) \circ Q_\ep = \mathcal{J}(\p_n V).
\end{equation}
Recall that $\mathcal{S}^\ep_{\Sigma^\ep} = \ep \mathcal{M}_\ep \mathcal{S}_{\Sigma^\ep}$.  We then define  $\bar{\mathcal{S}}_{\Sigma^\ep}^\ep = \ep \bar{\mathcal{M}}_\ep \bar{\mathcal{S}}_{\Sigma^\ep}$ so that 
\begin{equation}
 \mathcal{S}^\ep_{\Sigma^\ep} \circ Q_\ep = \mathcal{J} \circ \bar{\mathcal{S}}_{\Sigma^\ep}^\ep \circ \mathcal{J}^{-1}.
\end{equation}

Finally, we describe the various forcing terms that act on the fluids, as pulled back into the coordinate system.  We define the pulled-back total geopotential $\bar{\Phi}^\ep : \mathcal{T}^\ep_{m_0}[\bar{\eta}] \to \R$ via $\bar{\Phi}^\ep = \Phi^\ep \circ \m{N}_\ep  \circ Q_\ep$ with the understanding that $\m{N}_\ep : \Sigma^\ep \times \R \to \R^3$ via $\m{N}_\ep(m,z) = m + \ep z \nu_{\Sigma^\ep}(m)$.  Letting $\mathcal{N}_\ep = \nu_{\Sigma^\ep} - \ep \nab_\tau^\ep \eta^\ep \in \Sec(E)$, we define $\overline{T}_{\m{ext}, \tau}^\ep : \p^+ \mathcal{T}^\ep_{m_0}[\bar{\eta}] \to T_{m_0}\Sigma$ and $\overline{T}_{\m{ext}, n}^\ep : \p^+ \mathcal{T}^\ep_{m_0}[\bar{\eta}] \to \R$ as
\begin{equation}
    \overline{T}_{\m{ext}, \tau}^\ep = \mathcal{J}^{-1} \Big( P_{E^\tau} (T_{\m{ext}}^\ep \mathcal{N}_\ep ) \circ Q_\ep \Big) \quad \text{and} \quad \overline{T}_{\m{ext}, n}^\ep = g_E \big( \nu_{\Sigma^\ep}, T_{\m{ext}}^\ep \mathcal{N}_\ep \big) \circ Q_\ep.
\end{equation}
It will also be useful to define a trio of Coriolis terms.  For a tangential vector field $V : \mathcal{T}^\ep_{m_0}[\bar{\eta}] \to T_{m_0}\Sigma$, the tangential Coriolis operator $\overline{C}_\tau^\ep(V) : \mathcal{T}^\ep_{m_0}[\bar{\eta}] \to T_{m_0}\Sigma$, the cross-coupling normal-to-tangential Coriolis vector $\overline{C}_{\tau,n}^\ep : \mathcal{T}^\ep_{m_0}[\bar{\eta}] \to T_{m_0}\Sigma$, and the tangential-to-normal Coriolis operator $\overline{C}_n^\ep(V) : \mathcal{T}^\ep_{m_0}[\bar{\eta}] \to \R$ are given by
\begin{equation}
    \overline{C}_\tau^\ep(V) = 2 \mathcal{J}^{-1} \Big( P_{E^\tau} \big( A (\mathcal{J} V) \big) \Big), \quad 
    \overline{C}_{\tau,n}^\ep = 2 \mathcal{J}^{-1} \Big( P_{E^\tau} \big( A (\nu_{\Sigma^\ep} \circ Q_\ep) \big) \Big), 
\end{equation}
and 
\begin{equation}
    \overline{C}_n^\ep(V) = 2 g_E \big( \nu_{\Sigma^\ep} \circ Q_\ep, A (\mathcal{J} V) \big).
\end{equation}

\subsubsection{Incompressible equations reformulated in $\mathcal{T}^\ep_{m_0}[\bar{\eta}^\ep]$}

We now consider the problem \eqref{NS_inc_uni}, assuming we have a solution tuple $(\rho^\ep, u^\ep, p^\ep,\eta^\ep)$ for $0 < \ep < \ep_\ast$.  We then define $\bar{\eta}^\ep = \eta^\ep \circ q_\ep$,  $\bar{\rho}^\ep = \rho^\ep \circ Q_\ep$, $\bar{p}^\ep = p^\ep \circ Q_\ep$, $\bar{u}_n^\ep = u_n^\ep \circ Q_\ep$,  and $\bar{u}_\tau^\ep = \mathcal{J}^{-1} Q_\ep^\ast u^\ep_\tau$.  As in the other regimes, we assume that
\begin{equation}
 \mu = \mu_0,  \alpha = \ep^2 \alpha_0, \beta = \beta_0,  \text{ and } \lambda = \ep \lambda_0,
\end{equation}
where the parameters with $0$ subscript are independent of $\ep$.  
We also introduce the notation 
\begin{equation}\label{prelimit_notation_fix}
 \overline{\Theta}^\ep = \overline{\diverge}_\tau^\ep \bar{u}_\tau^\ep - \bar{u}_n^\ep \tr_{G^\ep}(\bar{\mathcal{S}}_{\Sigma^\ep}^\ep) \text{ and } \overline{\mathring{\sg}}_\tau^\ep \bar{u}^\ep = \overline{\sg}_\tau^\ep \bar{u}_\tau^\ep - 2\bar{u}_n^\ep \bar{\mathcal{S}}_{\Sigma^\ep}^\ep - \overline{\Theta}^\ep I_{T_{m_0}\Sigma}.
\end{equation}
Rewriting \eqref{NS_inc_uni} in  $\mathcal{T}^\ep_{m_0}[\bar{\eta}^\ep]$ yields the system
\begin{equation}\label{NS_inc_prelimit_regime_III}
    \begin{cases}
    \overline{\diverge}_\tau^\ep \bar{u}_\tau^\ep - \bar{u}^\ep_n \tr_{G^\ep}(\bar{\mathcal{S}}_{\Sigma^\ep}^\ep) + \p_n \bar{u}^\ep_n = 0 & \text{in } \mathcal{T}^\ep_{m_0}[\bar{\eta}^\ep], \\[0.5em]
    \p_t \bar{\rho}^\ep + G^\ep(\bar{u}_\tau^\ep, \overline{\nab}_\tau^\ep \bar{\rho}^\ep) + \bar{u}^\ep_n \p_n \bar{\rho}^\ep = 0 & \text{in } \mathcal{T}^\ep_{m_0}[\bar{\eta}^\ep], \\[0.5em]
    
    \bar{\rho}^\ep \big( \p_t \bar{u}_\tau^\ep + (\overline{D}_\tau^\ep \bar{u}_\tau^\ep) \bar{u}_\tau^\ep + \bar{u}^\ep_n \p_n \bar{u}_\tau^\ep - \bar{u}^\ep_n \bar{\mathcal{S}}_{\Sigma^\ep}^\ep \bar{u}_\tau^\ep + \overline{C}_\tau^\ep(\bar{u}_\tau^\ep) + \ep \bar{u}^\ep_n \overline{C}_{\tau,n}^\ep \big) + \overline{\nab}_\tau^\ep \bar{p}^\ep \\
    \hspace{2em} + \bar{\rho}^\ep \overline{\nab}_\tau^\ep \overline{\Phi}^\ep - \mu_0 \overline{\diverge}_\tau^\ep \big( \overline{\mathring{\sg}}_\tau^\ep \bar{u}^\ep \big) + \beta_0 \overline{\nab}_\tau^\ep (\p_n \bar{u}^\ep_n) \\
    \hspace{2em} - \alpha_0 \p_n \left( \p_n \bar{u}_\tau^\ep + \bar{\mathcal{S}}_{\Sigma^\ep}^\ep \bar{u}_\tau^\ep + \ep^2 \overline{\nab}_\tau^\ep \bar{u}^\ep_n \right) \\
    \hspace{2em} +  \alpha_0 \big( \bar{\mathcal{S}}_{\Sigma^\ep}^\ep + \tr_{G^\ep}(\bar{\mathcal{S}}_{\Sigma^\ep}^\ep) I_{T_{m_0}\Sigma} \big) \left( \p_n \bar{u}_\tau^\ep + \bar{\mathcal{S}}_{\Sigma^\ep}^\ep \bar{u}_\tau^\ep + \ep^2 \overline{\nab}_\tau^\ep \bar{u}^\ep_n \right) = 0 & \text{in } \mathcal{T}^\ep_{m_0}[\bar{\eta}^\ep], \\[0.5em]

    \bar{\rho}^\ep \big( \ep^2 (\p_t \bar{u}^\ep_n + G^\ep(\bar{u}_\tau^\ep, \overline{\nab}_\tau^\ep \bar{u}^\ep_n) + \bar{u}^\ep_n \p_n \bar{u}^\ep_n) + G^\ep( \bar{\mathcal{S}}_{\Sigma^\ep}^\ep \bar{u}_\tau^\ep, \bar{u}_\tau^\ep ) + \ep \overline{C}_n^\ep(\bar{u}_\tau^\ep) \big) \\
    \hspace{2em} + \p_n \bar{p}^\ep + \bar{\rho}^\ep \p_n \overline{\Phi}^\ep  - 2\beta_0 \p_n^2 \bar{u}^\ep_n - \ep^2 \alpha_0 \overline{\diverge}_\tau^\ep \left( \p_n \bar{u}_\tau^\ep + \bar{\mathcal{S}}_{\Sigma^\ep}^\ep \bar{u}_\tau^\ep + \ep^2 \overline{\nab}_\tau^\ep \bar{u}^\ep_n \right) \\
    \hspace{2em} - \mu_0 \tr_{G^\ep}(\overline{\mathring{\sg}}_\tau^\ep \bar{u}^\ep \bar{\mathcal{S}}_{\Sigma^\ep}^\ep) + 3\beta_0 (\p_n \bar{u}^\ep_n) \tr_{G^\ep}(\bar{\mathcal{S}}_{\Sigma^\ep}^\ep) = 0 & \text{in } \mathcal{T}^\ep_{m_0}[\bar{\eta}^\ep], \\[0.5em]

    \p_t \bar{\eta}^\ep + G^\ep(\bar{u}_\tau^\ep, \overline{\nab}_\tau^\ep \bar{\eta}^\ep) = \bar{u}^\ep_n & \text{on } \p^+ \mathcal{T}^\ep_{m_0}[\bar{\eta}^\ep], \\[0.5em]
    \Big( \bar{p}^\ep I_{T_{m_0}\Sigma} - \mu_0 \overline{\mathring{\sg}}_\tau^\ep \bar{u}^\ep + \beta_0(\p_n \bar{u}^\ep_n) I_{T_{m_0}\Sigma} \Big) \overline{\nab}_\tau^\ep \bar{\eta}^\ep \\
    \hspace{2em} + \alpha_0 \left( \p_n \bar{u}_\tau^\ep + \bar{\mathcal{S}}_{\Sigma^\ep}^\ep \bar{u}_\tau^\ep + \ep^2 \overline{\nab}_\tau^\ep \bar{u}^\ep_n \right) = \overline{P}_{\m{ext}}^\ep \overline{\nab}_\tau^\ep \bar{\eta}^\ep + \overline{T}_{\m{ext}, \tau}^\ep & \text{on } \p^+ \mathcal{T}^\ep_{m_0}[\bar{\eta}^\ep], \\[0.5em]
    \bar{p}^\ep - 2\beta_0 \p_n \bar{u}^\ep_n + \ep^2 \alpha_0 G^\ep \big( \p_n \bar{u}_\tau^\ep + \bar{\mathcal{S}}_{\Sigma^\ep}^\ep \bar{u}_\tau^\ep + \ep^2 \overline{\nab}_\tau^\ep \bar{u}^\ep_n, \overline{\nab}_\tau^\ep \bar{\eta}^\ep \big) = \overline{P}_{\m{ext}}^\ep - \ep \overline{T}_{\m{ext}, n}^\ep & \text{on } \p^+ \mathcal{T}^\ep_{m_0}[\bar{\eta}^\ep], \\[0.5em]
    
\alpha_0 \left( \p_n \bar{u}_\tau^\ep + \bar{\mathcal{S}}_{\Sigma^\ep}^\ep \bar{u}_\tau^\ep + \ep^2 \overline{\nab}_\tau^\ep \bar{u}^\ep_n \right) = \lambda_0 \bar{u}_\tau^\ep & \text{on }  \p^- \mathcal{T}^\ep_{m_0}[\bar{\eta}^\ep], \\[0.5em]
    \bar{u}^\ep_n = 0 & \text{on }  \p^- \mathcal{T}^\ep_{m_0}[\bar{\eta}^\ep].    
    \end{cases}
\end{equation}

\subsubsection{Compressible equations reformulated in $\mathcal{T}^\ep_{m_0}[\bar{\eta}^\ep]$}

We now consider the problem \eqref{NS_comp_uni}, assuming we have a solution tuple $(\rho^\ep, \theta^\ep, u^\ep, \eta^\ep)$ for $0 < \ep < \ep_\ast$.  We then define $\bar{\eta}^\ep = \eta^\ep \circ q_\ep$, $\bar{\rho}^\ep = \rho^\ep \circ Q_\ep$, $\bar{\theta}^\ep = \theta^\ep \circ Q_\ep$, $\bar{u}_n^\ep = u_n^\ep \circ Q_\ep$,  and $\bar{u}_\tau^\ep = \mathcal{J}^{-1} Q_\ep^\ast u^\ep_\tau$.  As in the other regimes, we assume that
\begin{equation}
 \mu = \mu_0,  \alpha = \ep^2 \alpha_0, \beta_\tau = \beta_{\tau,0}, \beta_n = \beta_{n,0}, \gamma_\tau = \gamma_{\tau,0}, \gamma_n = \gamma_{n,0}, \lambda = \ep \lambda_0, \kappa_\tau = \kappa_{\tau,0}, \text{ and } \kappa_n = \ep^2 \kappa_{n,0},
\end{equation}
where the parameters with $0$ subscript are independent of $\ep$.  We continue to employ the notation from \eqref{prelimit_notation_fix}.  Rewriting \eqref{NS_comp_uni} in  $\mathcal{T}^\ep_{m_0}[\bar{\eta}^\ep]$ yields the system
\begin{equation}\label{NS_comp_prelimit_regime_III}
    \begin{cases}
    \p_t \bar{\rho}^\ep + \overline{\diverge}_\tau^\ep (\bar{\rho}^\ep \bar{u}_\tau^\ep) - \bar{\rho}^\ep \bar{u}^\ep_n \tr_{G^\ep}(\bar{\mathcal{S}}_{\Sigma^\ep}^\ep) + \p_n (\bar{\rho}^\ep \bar{u}^\ep_n) = 0 & \text{in } \mathcal{T}^\ep_{m_0}[\bar{\eta}^\ep], \\[0.5em]
    
    \bar{\rho}^\ep \big( \p_t \bar{u}_\tau^\ep + (\overline{D}_\tau^\ep \bar{u}_\tau^\ep) \bar{u}_\tau^\ep + \bar{u}^\ep_n \p_n \bar{u}_\tau^\ep - \bar{u}^\ep_n \bar{\mathcal{S}}_{\Sigma^\ep}^\ep \bar{u}_\tau^\ep + \overline{C}_\tau^\ep(\bar{u}_\tau^\ep) + \ep \bar{u}^\ep_n \overline{C}_{\tau,n}^\ep \big) \\
    \hspace{2em} + \overline{\nab}_\tau^\ep P(\bar{\rho}^\ep, \bar{\theta}^\ep) + \bar{\rho}^\ep \overline{\nab}_\tau^\ep \overline{\Phi}^\ep - \mu_0 \overline{\diverge}_\tau^\ep \big( \overline{\mathring{\sg}}_\tau^\ep \bar{u}^\ep \big) \\
    \hspace{2em} - \overline{\nab}_\tau^\ep \big( 2\beta_{\tau,0} \overline{\Theta}^\ep + 2\gamma_{\tau,0} \p_n \bar{u}^\ep_n \big) - \alpha_0 \p_n \left( \p_n \bar{u}_\tau^\ep + \bar{\mathcal{S}}_{\Sigma^\ep}^\ep \bar{u}_\tau^\ep + \ep^2 \overline{\nab}_\tau^\ep \bar{u}^\ep_n \right) \\
    \hspace{2em} +  \alpha_0 \big( \bar{\mathcal{S}}_{\Sigma^\ep}^\ep + \tr_{G^\ep}(\bar{\mathcal{S}}_{\Sigma^\ep}^\ep) I_{T_{m_0}\Sigma} \big) \left( \p_n \bar{u}_\tau^\ep + \bar{\mathcal{S}}_{\Sigma^\ep}^\ep \bar{u}_\tau^\ep + \ep^2 \overline{\nab}_\tau^\ep \bar{u}^\ep_n \right) = 0 & \text{in } \mathcal{T}^\ep_{m_0}[\bar{\eta}^\ep], \\[0.5em]

    \bar{\rho}^\ep \big( \ep^2 (\p_t \bar{u}^\ep_n + G^\ep(\bar{u}_\tau^\ep, \overline{\nab}_\tau^\ep \bar{u}^\ep_n) + \bar{u}^\ep_n \p_n \bar{u}^\ep_n) + G^\ep(\bar{\mathcal{S}}_{\Sigma^\ep}^\ep \bar{u}_\tau^\ep, \bar{u}_\tau^\ep) + \ep \overline{C}_n^\ep(\bar{u}_\tau^\ep) \big) \\
    \hspace{2em} + \p_n P(\bar{\rho}^\ep, \bar{\theta}^\ep) + \bar{\rho}^\ep \p_n \overline{\Phi}^\ep - \p_n \big( 2\beta_{n,0} \overline{\Theta}^\ep + 2\gamma_{n,0} \p_n \bar{u}^\ep_n \big) \\
    \hspace{2em} - \ep^2 \alpha_0 \overline{\diverge}_\tau^\ep \left( \p_n \bar{u}_\tau^\ep + \bar{\mathcal{S}}_{\Sigma^\ep}^\ep \bar{u}_\tau^\ep + \ep^2 \overline{\nab}_\tau^\ep \bar{u}^\ep_n \right) \\
    \hspace{2em} - \mu_0 \tr_{G^\ep}(\overline{\mathring{\sg}}_\tau^\ep \bar{u}^\ep \bar{\mathcal{S}}_{\Sigma^\ep}^\ep) - 2(\beta_{\tau,0} - \beta_{n,0}) \overline{\Theta}^\ep \tr_{G^\ep}(\bar{\mathcal{S}}_{\Sigma^\ep}^\ep) \\
    \hspace{2em}  - 2(\gamma_{\tau,0} - \gamma_{n,0}) (\p_n \bar{u}^\ep_n) \tr_{G^\ep}(\bar{\mathcal{S}}_{\Sigma^\ep}^\ep) = 0 & \text{in } \mathcal{T}^\ep_{m_0}[\bar{\eta}^\ep], \\[0.5em]

    \bar{\rho}^\ep c_v(\bar{\rho}^\ep, \bar{\theta}^\ep) \big( \p_t \bar{\theta}^\ep + G^\ep(\bar{u}_\tau^\ep, \overline{\nab}_\tau^\ep \bar{\theta}^\ep) + \bar{u}^\ep_n \p_n \bar{\theta}^\ep \big) \\
    \hspace{2em} - \kappa_{\tau,0} \overline{\diverge}_\tau^\ep (\overline{\nab}_\tau^\ep \bar{\theta}^\ep) - \kappa_{n,0} \p_n^2 \bar{\theta}^\ep +  \kappa_{n,0} \tr_{G^\ep}(\bar{\mathcal{S}}_{\Sigma^\ep}^\ep) \p_n \bar{\theta}^\ep \\
    \hspace{2em} = -(\bar{\rho}^\ep)^2 \bar{\theta}^\ep \p_\rho\p_\theta \Psi(\bar{\rho}^\ep, \bar{\theta}^\ep) \big( \overline{\Theta}^\ep + \p_n \bar{u}^\ep_n \big) & \text{in } \mathcal{T}^\ep_{m_0}[\bar{\eta}^\ep], \\[0.5em]

    \p_t \bar{\eta}^\ep + G^\ep(\bar{u}_\tau^\ep, \overline{\nab}_\tau^\ep \bar{\eta}^\ep) = \bar{u}^\ep_n & \text{on } \p^+ \mathcal{T}^\ep_{m_0}[\bar{\eta}^\ep], \\[0.5em]
    \Big( P(\bar{\rho}^\ep, \bar{\theta}^\ep) I_{T_{m_0}\Sigma} - \mu_0 \overline{\mathring{\sg}}_\tau^\ep \bar{u}^\ep - \big( 2\beta_{\tau,0} \overline{\Theta}^\ep + 2\gamma_{\tau,0} \p_n \bar{u}^\ep_n \big) I_{T_{m_0}\Sigma} \Big) \overline{\nab}_\tau^\ep \bar{\eta}^\ep \\
    \hspace{2em} + \alpha_0 \left( \p_n \bar{u}_\tau^\ep + \bar{\mathcal{S}}_{\Sigma^\ep}^\ep \bar{u}_\tau^\ep + \ep^2 \overline{\nab}_\tau^\ep \bar{u}^\ep_n \right) = \overline{P}_{\m{ext}}^\ep \overline{\nab}_\tau^\ep \bar{\eta}^\ep + \overline{T}_{\m{ext}, \tau}^\ep & \text{on } \p^+ \mathcal{T}^\ep_{m_0}[\bar{\eta}^\ep], \\[0.5em]
    P(\bar{\rho}^\ep, \bar{\theta}^\ep) - 2\beta_{n,0} \overline{\Theta}^\ep - 2\gamma_{n,0} \p_n \bar{u}^\ep_n \\
    \hspace{2em}    + \ep^2 \alpha_0 G^\ep\big( \p_n \bar{u}_\tau^\ep + \bar{\mathcal{S}}_{\Sigma^\ep}^\ep \bar{u}_\tau^\ep + \ep^2 \overline{\nab}_\tau^\ep \bar{u}^\ep_n, \overline{\nab}_\tau^\ep \bar{\eta}^\ep \big) = \overline{P}_{\m{ext}}^\ep - \ep \overline{T}_{\m{ext}, n}^\ep & \text{on } \p^+ \mathcal{T}^\ep_{m_0}[\bar{\eta}^\ep], \\[0.5em]
    \kappa_{n,0} \p_n \bar{\theta}^\ep - \kappa_{\tau,0} G^\ep(\overline{\nab}_\tau^\ep \bar{\theta}^\ep, \overline{\nab}_\tau^\ep \bar{\eta}^\ep) = \overline{H}_{\m{ext},+}^\ep \sqrt{1+\ep^2\abs{\overline{\nab}_\tau^\ep \bar{\eta}^\ep}_{G^\ep}^2} & \text{on } \p^+ \mathcal{T}^\ep_{m_0}[\bar{\eta}^\ep], \\[0.5em]
    \alpha_0 \left( \p_n \bar{u}_\tau^\ep + \bar{\mathcal{S}}_{\Sigma^\ep}^\ep \bar{u}_\tau^\ep + \ep^2 \overline{\nab}_\tau^\ep \bar{u}^\ep_n \right) = \lambda_0 \bar{u}_\tau^\ep & \text{on } \p^- \mathcal{T}^\ep_{m_0}[\bar{\eta}^\ep], \\[0.5em]
    \bar{u}^\ep_n = 0 & \text{on } \p^- \mathcal{T}^\ep_{m_0}[\bar{\eta}^\ep], \\[0.5em]
    -\kappa_{n,0} \p_n \bar{\theta}^\ep = \overline{H}_{\m{ext},-}^\ep & \text{on } \p^- \mathcal{T}^\ep_{m_0}[\bar{\eta}^\ep].
    \end{cases}
\end{equation}

\subsection{Limiting equations}

We now aim to compute the formal asymptotic limits of \eqref{NS_inc_prelimit_regime_III} and \eqref{NS_comp_prelimit_regime_III} as $\ep \to 0$.  In this limit the ball $B_{m_0}(0,\ep^{-1} L_0)$ expands to exhaust $T_{m_0} \Sigma$, and our limiting systems will thus be posed in horizontally unbounded slab-like domains
\begin{equation}
    \mathcal{T}^0_{m_0}[\eta^0] = \big\{ x_\tau + x_n n \in T_{m_0}\Sigma \oplus \R n \st 0 < x_n < \eta^0(x_\tau, t) \big\}
\end{equation}
for a limiting function $\eta^0 : T_{m_0} \Sigma \times [0,\infty) \to (0,\infty)$.  In this limit we have the metric convergence $G^\ep \to g_{m_0} = \delta_{\R^2}$, and we will write the limiting inner-product simply as the Euclidean dot product.  Additionally, $\bar{\mathcal{S}}_{\Sigma^\ep}^\ep \to 0$,  $\bar{\mathcal{M}}_\ep \to I_{T_{m_0}\Sigma}$, and $\nab^{G^\ep} \to  \nab_\tau$ on $T_{m_0}\Sigma$, where the latter is the usual flat covariant derivative in $T_{m_0} \Sigma \simeq \R^2$.  In turn, we have $\overline{\nab}_\tau^\ep   \to \nab_\tau$, $\overline{D}_\tau^\ep \to D_\tau$, $\overline{\diverge}_\tau^\ep   \to \diverge_\tau$, and $\overline{\mathring{\sg}}_\tau^\ep  \to \mathring{\sg}_\tau$. Handling the geopotential and the Coriolis terms is somewhat more delicate and is handled in the following lemmas.

\begin{lem}\label{geopotential_limit}
Define $\m{g}^0 = \nab \Phi(m_0) \cdot \nu_\Sigma(m_0) = \p_n \Phi(m_0)\in \R$. Then 
\begin{equation}
 \lim_{\ep \to 0} \p_n \overline{\Phi}^\ep  = \m{g}^0 \quad \text{and} \quad \lim_{\ep \to 0} \overline{\nab}_\tau^\ep \overline{\Phi}^\ep = 0 \text{ in } \mathcal{T}^0_{m_0}[\eta^0].
\end{equation}
\end{lem}
\begin{proof}
Let $x \in  \mathcal{T}^0_{m_0}[\eta^0]$ and write $m^\ep = \exp_{m_0}(\ep x_\tau) \in \Sigma$, noting that $m^\ep \to \exp_{m_0}(0) = m_0$ as $\ep \to 0$.  Then 
\begin{equation}
 \overline{\Phi}^\ep(x) = \ep^{-2} \Phi\big( m^\ep + \ep^2 x_n \nu_\Sigma(m^\ep) \big)=  \ep^{-2} \Phi(m^\ep) + x_n \nab \Phi(m^\ep) \cdot \nu_\Sigma(m^\ep) + O(\ep^2)
\end{equation}
and 
\begin{equation}
 \p_n \overline{\Phi}^\ep(x) = \nab \Phi(m^\ep + \ep^2 x_n \nu_\Sigma(m^\ep)) \cdot \nu_\Sigma(m^\ep)   \to \m{g}^0 \text{ as } \ep \to 0.
\end{equation}
On the other hand,  $\overline{\nab}_\tau^\ep \overline{\Phi}^\ep = \bar{\mathcal{M}}_\ep \nab^{G^\ep} \overline{\Phi}^\ep$, and 
\begin{equation}
 \nab^{G^\ep} \overline{\Phi}^\ep(x) = \nab^{G^\ep} \big( x_n \nab \Phi(m^\ep) \cdot \nu_\Sigma(m^\ep) \big) + O(\ep^2) = O(\ep)
\end{equation}
due to the $\ep$ in the argument of $\exp_{m_0}$ in the definition of $m^\ep$.  Thus, $\overline{\nab}_\tau^\ep \overline{\Phi}^\ep \to 0$ as $\ep \to 0$.
\end{proof}

\begin{lem}\label{lem:coriolis_limit}
Suppose $V^\ep : \mathcal{T}^\ep_{m_0}[\eta^\ep] \to T_{m_0}\Sigma$ and $V^\ep \to V^0  : \mathcal{T}^0_{m_0}[\eta^0] \to  T_{m_0}\Sigma$. Define $f_0 = 2\omega \cdot n$, where $\omega \in \R^3$ is related to $A \in \R^{3 \times 3}$ via  $Ax = \omega \times x$.  Define $(V^0)^\perp = n \times V^0$. Then 
\begin{equation}
 \lim_{\ep \to 0} \overline{C}_\tau^\ep(V^\ep) = f_0 (V^0)^\perp.
\end{equation}
\end{lem}
\begin{proof}
Recall that $\overline{C}_\tau^\ep(V^\ep) = 2 \mathcal{J}^{-1} \Big( P_{E^\tau} \big( A (\mathcal{J} V^\ep) \big) \Big)$. Since $\mathcal{J}$ and $\mathcal{J}^{-1}$ both converge to $I_{T_{m_0}\Sigma}$ as $\ep \to 0$, we have that 
\begin{equation}
 \lim_{\ep \to 0} \overline{C}_\tau^\ep(V^\ep) = 2 I_{T_{m_0}\Sigma} \Big( P_{T_{m_0}\Sigma} \big( A (I_{T_{m_0}\Sigma} V^0) \big) \Big) = 2 P_{T_{m_0}\Sigma} ( A V^0 ) = 2 P_{T_{m_0}\Sigma}(\omega \times V^0).
\end{equation}
To evaluate the right side we write $\omega = \omega_\tau + \omega_n n$ and compute
\begin{equation}
 \omega \times V^0 = \omega_\tau \times V^0 + \omega_n (n \times V^0) \text{ and } P_{T_{m_0}\Sigma}(\omega \times V^0) = \omega_n (n \times V^0) = \omega_n (V^0)^\perp.
\end{equation}
The result follows.
\end{proof}

Note that Lemma \ref{geopotential_limit} defines $\m{g}^0 \in \R$ but does not state a sign condition.  We saw in Lemma \ref{effective_gravity_positivity} that there are sufficient conditions for $\m{g}^0 >0$, while Remark \ref{gravity_sign_flip} showed that this condition may fail in general.  In deriving the limits we will simply assume that $\m{g}^0 >0$ for the sake of physical consistency.

\subsubsection{Incompressible problem}

We assume that  $(\bar{\rho}^\ep, \bar{u}^\ep, \bar{p}^\ep, \bar{\eta}^\ep) \to (\rho^0, u^0, p^0,\eta^0)$  as $\ep \to 0$.  We also assume that $P_{\m{ext}}^\ep \to P_{\m{ext}}^0$ and $T_{\m{ext}}^\ep \to T_{\m{ext}}^0$ as $\ep \to 0$.  Sending $\ep \to 0$ in \eqref{NS_inc_prelimit_regime_III} yields the limiting system
\begin{equation}\label{NS_inc_limit_REGIME_III}
    \begin{cases}
    \diverge_\tau u^0_\tau + \p_n u^0_n = 0 & \text{in } \mathcal{T}^0_{m_0}[\eta^0], \\[0.5em]
    \p_t \rho^0 + u^0_\tau \cdot \nab_\tau \rho^0 + u^0_n \p_n \rho^0 = 0 & \text{in } \mathcal{T}^0_{m_0}[\eta^0], \\[0.5em]
    \rho^0 \big( \p_t u^0_\tau + (D_\tau u^0_\tau) u^0_\tau + u^0_n \p_n u^0_\tau + f_0 (u^0_\tau)^\perp \big) + \nab_\tau p^0 \\
    \hspace{2em} - \mu_0 \diverge_\tau ( \mathring{\sg}_\tau u^0_\tau ) + \beta_0 \nab_\tau (\p_n u^0_n) - \alpha_0 \p_n^2 u^0_\tau = 0 & \text{in } \mathcal{T}^0_{m_0}[\eta^0], \\[0.5em]
    \p_n p^0 + \rho^0 \m{g}^0 - 2\beta_0 \p_n^2 u^0_n = 0 & \text{in } \mathcal{T}^0_{m_0}[\eta^0], \\[0.5em]
    \p_t \eta^0 + u^0_\tau \cdot \nab_\tau \eta^0 = u^0_n & \text{on } \p^+ \mathcal{T}^0_{m_0}[\eta^0], \\[0.5em]
    \Big( p^0 I_{T_{m_0}\Sigma} - \mu_0 \mathring{\sg}_\tau u^0_\tau + \beta_0(\p_n u^0_n) I_{T_{m_0}\Sigma} \Big) \nab_\tau \eta^0 + \alpha_0 \p_n u^0_\tau = P_{\m{ext}}^0 \nab_\tau \eta^0 +  \Pi (T_{\m{ext}}^0 n) & \text{on } \p^+ \mathcal{T}^0_{m_0}[\eta^0], \\[0.5em]
    p^0 - 2\beta_0 \p_n u^0_n = P_{\m{ext}}^0 & \text{on } \p^+ \mathcal{T}^0_{m_0}[\eta^0], \\[0.5em]
    \alpha_0 \p_n u^0_\tau = \lambda_0 u^0_\tau, \quad u^0_n = 0 & \text{on } \p^- \mathcal{T}^0_{m_0}[\eta^0].
    \end{cases}
\end{equation}

\begin{remark} 
The normal momentum equation in \eqref{NS_inc_limit_REGIME_III} implies that $\p_n (p^0 - 2\beta_0 \p_n u^0_n) = -\rho^0 \m{g}^0$. Integrating this vertically and employing the normal dynamic boundary condition yields the identity $p^0 - 2\beta_0 \p_n u^0_n = P_{\m{ext}}^0 + \m{g}^0 \int_{x_n}^{\eta^0} \rho^0$ throughout $\mathcal{T}^0_{m_0}[\eta^0]$. We may substitute this into the tangential momentum and dynamic boundary equations, thereby eliminating  $p^0$ from the system. In particular, the pressure gradient term in the tangential momentum equation evaluates to $\nab_\tau p^0 = \nab_\tau P_{\m{ext}}^0 + 2\beta_0 \nab_\tau (\p_n u^0_n) + \nab_\tau  (\m{g}^0 \int_{x_n}^{\eta^0} \rho^0)$. As in Regime II, this establishes a crucial dynamic coupling between the velocity field $u^0$ and the free surface $\eta^0$.  
\end{remark}

Using the standard Reynolds transport theorem in the Euclidean space $\mathcal{T}^0_{m_0}[\eta^0]$, we may derive the energy-dissipation-power balance for  \eqref{NS_inc_limit_REGIME_III}:
\begin{equation}\label{ED_inc_limit_REGIME_III}
 \frac{d}{dt} \mathcal{E}^0_{\m{inc}} + \mathcal{D}^0_{\m{inc}} = \mathcal{P}^0_{\m{inc}},
\end{equation}
where the total leading-order energy is
\begin{equation}
 \mathcal{E}^0_{\m{inc}} = \int_{\mathcal{T}^0_{m_0}[\eta^0]} \rho^0 \left( \frac{1}{2}\abs{u^0_\tau}^2 + \m{g}^0 x_n \right),
\end{equation}
the limiting viscous dissipation rate is 
\begin{equation}
 \mathcal{D}^0_{\m{inc}} = \int_{\mathcal{T}^0_{m_0}[\eta^0]} \left( \frac{\mu_0}{2} \abs{\mathring{\sg}_\tau u^0_\tau}^2 + \alpha_0 \abs{\p_n u^0_\tau}^2 + 3\beta_0 (\p_n u^0_n)^2 \right)  
 + \int_{\p^- \mathcal{T}^0_{m_0}[\eta^0]} \lambda_0 \abs{u^0_\tau}^2,
\end{equation}
and the mechanical power evaluates on the free surface as
\begin{equation}
 \mathcal{P}^0_{\m{inc}} = \int_{\p^+\mathcal{T}^0_{m_0}[\eta^0]}  \left[  (n\cdot\nu_{\eta^0})\, u_\tau^0\cdot\Pi(T_{\m{ext}}^0 n)  -  P_{\m{ext}}^0\,u^0\cdot\nu_{\eta^0} \right].
\end{equation}

\subsubsection{Compressible problem}

We assume that  $(\bar{\rho}^\ep, \bar{\theta}^\ep, \bar{u}^\ep,  \bar{\eta}^\ep) \to (\rho^0,\theta^0, u^0, \eta^0)$  as $\ep \to 0$.  We also assume that $P_{\m{ext}}^\ep \to P_{\m{ext}}^0$, $H_{\m{ext},\pm}^\ep \to H_{\m{ext},\pm}^0$, and $T_{\m{ext}}^\ep \to T_{\m{ext}}^0$ as $\ep \to 0$.  Sending $\ep \to 0$ in \eqref{NS_comp_prelimit_regime_III} yields the limiting system
\begin{equation}\label{NS_comp_limit_REGIME_III}
    \begin{cases}
    \p_t \rho^0 + \diverge_\tau (\rho^0 u^0_\tau) + \p_n (\rho^0 u^0_n) = 0 & \text{in } \mathcal{T}^0_{m_0}[\eta^0], \\[0.5em]

    \rho^0 \big( \p_t u^0_\tau + (D_\tau u^0_\tau) u^0_\tau + u^0_n \p_n u^0_\tau + f_0 (u^0_\tau)^\perp \big) + \nab_\tau P(\rho^0, \theta^0) \\
    \hspace{2em} - \mu_0 \diverge_\tau ( \mathring{\sg}_\tau u^0_\tau ) - \nab_\tau \big( 2\beta_{\tau,0} \diverge_\tau u^0_\tau + 2\gamma_{\tau,0} \p_n u^0_n \big) - \alpha_0 \p_n^2 u^0_\tau = 0 & \text{in } \mathcal{T}^0_{m_0}[\eta^0], \\[0.5em]

    \p_n P(\rho^0, \theta^0) + \rho^0 \m{g}^0  - \p_n \big( 2\beta_{n,0} \diverge_\tau u^0_\tau + 2\gamma_{n,0} \p_n u^0_n \big) = 0 & \text{in } \mathcal{T}^0_{m_0}[\eta^0], \\[0.5em]

    \rho^0 c_v(\rho^0, \theta^0) \big( \p_t \theta^0 + u^0_\tau \cdot \nab_\tau \theta^0 + u^0_n \p_n \theta^0 \big) \\
    \hspace{2em} - \kappa_{\tau,0} \Delta_\tau \theta^0 - \kappa_{n,0} \p_n^2 \theta^0 = -(\rho^0)^2 \theta^0 \p_\rho\p_\theta \Psi(\rho^0, \theta^0) \big( \diverge_\tau u^0_\tau + \p_n u^0_n \big) & \text{in } \mathcal{T}^0_{m_0}[\eta^0], \\[0.5em]

    \p_t \eta^0 + u^0_\tau \cdot \nab_\tau \eta^0 = u^0_n & \text{on } \p^+ \mathcal{T}^0_{m_0}[\eta^0], \\[0.5em]

    \Big( P(\rho^0, \theta^0) I_{T_{m_0}\Sigma} - \mu_0 \mathring{\sg}_\tau u^0_\tau - \big( 2\beta_{\tau,0} \diverge_\tau u^0_\tau + 2\gamma_{\tau,0} \p_n u^0_n \big) I_{T_{m_0}\Sigma} \Big) \nab_\tau \eta^0 \\
    \hspace{2em} + \alpha_0 \p_n u^0_\tau = P_{\m{ext}}^0 \nab_\tau \eta^0 + \Pi(T_{\m{ext}}^0 n) & \text{on } \p^+ \mathcal{T}^0_{m_0}[\eta^0], \\[0.5em]

    P(\rho^0, \theta^0) - 2\beta_{n,0} \diverge_\tau u^0_\tau - 2\gamma_{n,0} \p_n u^0_n = P_{\m{ext}}^0 & \text{on } \p^+ \mathcal{T}^0_{m_0}[\eta^0], \\[0.5em]

    \kappa_{n,0} \p_n \theta^0 - \kappa_{\tau,0} \nab_\tau \theta^0 \cdot \nab_\tau \eta^0 = H_{\m{ext},+}^0 & \text{on } \p^+ \mathcal{T}^0_{m_0}[\eta^0], \\[0.5em]

    \alpha_0 \p_n u^0_\tau = \lambda_0 u^0_\tau, \quad u^0_n = 0, \quad -\kappa_{n,0} \p_n \theta^0 = H_{\m{ext},-}^0 & \text{on } \p^- \mathcal{T}^0_{m_0}[\eta^0].
    \end{cases}
\end{equation}

\begin{remark} 
As in the incompressible case, integrating the normal momentum equation vertically  and applying the normal dynamic boundary condition yields the hydrostatic balance within $\mathcal{T}^0_{m_0}[\eta^0]$:
\begin{equation}
 P(\rho^0, \theta^0) - 2\beta_{n,0} \diverge_\tau u^0_\tau - 2\gamma_{n,0} \p_n u^0_n = P_{\m{ext}}^0 + \m{g}^0 \int_{x_n}^{\eta^0} \rho^0 .
\end{equation}
Substituting this into the tangential momentum and dynamic boundary equations eliminates the thermodynamic pressure gradient $\nab_\tau P(\rho^0, \theta^0)$. Once again, this hydrostatic relation provides a crucial coupling between the velocity $u^0$ and the free surface $\eta^0$.
\end{remark}

Similarly, the compressible limiting system \eqref{NS_comp_limit_REGIME_III} obeys the corresponding energy-dissipation-power-heating balance
\begin{equation}\label{ED_comp_limit_REGIME_III}
 \frac{d}{dt} \mathcal{E}^0_{\m{cmp}} + \mathcal{D}^0_{\m{cmp}} = \mathcal{P}^0_{\m{cmp}} + \mathcal{H}^0_{\m{cmp}},
\end{equation}
where the total leading-order energy is
\begin{equation}
 \mathcal{E}^0_{\m{cmp}} = \int_{\mathcal{T}^0_{m_0}[\eta^0]} \rho^0 \left( \frac{1}{2}\abs{u^0_\tau}^2 + e(\rho^0, \theta^0) + \m{g}^0 x_n \right),
\end{equation}
the limiting viscous  dissipation rate isolates the positive-definite modes:
\begin{multline}\label{cmp_regime_III_diss}
 \mathcal{D}^0_{\m{cmp}} =  \int_{\p^- \mathcal{T}^0_{m_0}[\eta^0]} \lambda_0 \abs{u^0_\tau}^2 
 +\int_{\mathcal{T}^0_{m_0}[\eta^0]} \Bigg( \frac{\mu_0}{2} \abs{\mathring{\sg}_\tau u^0_\tau}^2 + \alpha_0 \abs{\p_n u^0_\tau}^2 + 2\beta_{\tau,0} (\diverge_\tau u^0_\tau)^2 \\
 + 2(\gamma_{\tau,0} + \beta_{n,0})(\diverge_\tau u^0_\tau)(\p_n u^0_n) + 2\gamma_{n,0} (\p_n u^0_n)^2  \Bigg),
\end{multline}
and the mechanical power and heating are given by $\mathcal{P}^0_{\m{cmp}} = \mathcal{P}^0_{\m{inc}}$ and 
\begin{equation}
 \mathcal{H}^0_{\m{cmp}} = \int_{\p^+ \mathcal{T}^0_{m_0}[\eta^0]} (n \cdot \nu_{\eta^0})  H_{\m{ext},+}^0  + \int_{\p^- \mathcal{T}^0_{m_0}[\eta^0]} H_{\m{ext},-}^0.
\end{equation}

\subsection{Stationary configurations}

We now consider the question of the existence of stationary solutions to \eqref{NS_inc_limit_REGIME_III} and \eqref{NS_comp_limit_REGIME_III} with all viscosity parameters, thermal conductivities, and $\lambda_0$ taken to be positive, and in the absence of external sources of power and heat, i.e. $T_{\m{ext}}^0=0$, $P_{\m{ext}}^0=0$, and $H_{\m{ext},\pm}^0=0$.

\subsubsection{Incompressible problem}

Suppose a solution to \eqref{NS_inc_limit_REGIME_III} exists that does not depend on time and satisfies the energy-dissipation relation \eqref{ED_inc_limit_REGIME_III}; the latter requires that $\mathcal{D}^0_{\m{inc}}=0$, and from this we may deduce that $u^0=0$.  Then the momentum equations in \eqref{NS_inc_limit_REGIME_III} reduce to  hydrostatic balance:
\begin{equation}
 \nab_\tau p^0 = 0  \text{ and } \p_n p^0 = -\rho^0 \m{g}^0.
\end{equation}
The first of these dictates that $p^0$ depends only on $x_n$.  The dynamic normal boundary condition implies that $p^0(\eta^0(x_\tau)) = 0$ for all $x_\tau$, which requires the free surface to be flat, i.e. $\eta^0= H$ for some constant $H > 0$.  The remaining momentum equation implies that $\rho^0$ also only depends on $x_n$ and is related to $p^0$ via 
\begin{equation}
 p^0(x_n) = \m{g}^0 \int_{x_n}^H \rho^0.
\end{equation}

\subsubsection{Compressible problem}

Now suppose a time-independent solution to \eqref{NS_comp_limit_REGIME_III} exists and satisfies \eqref{ED_comp_limit_REGIME_III}.  The relation \eqref{ED_comp_limit_REGIME_III} dictates that $\mathcal{D}^0_{\m{cmp}} = 0$, and we deduce from this that $u^0=0$.  This and the $\theta^0$ equation then imply that $\theta^0$ is constant. The momentum balance equations then reduce to
\begin{equation}\label{stat_soln_comp_reg_III}
 \nab_\tau P(\rho^0, \theta^0) = 0 \text{ and } \p_n P(\rho^0, \theta^0) = -\rho^0 \m{g}^0.
\end{equation}
Assuming the barotropic pressure is strictly increasing with respect to density, we deduce that $\rho^0$ depends only on $x_n$, and in turn that $\eta^0 = H$ for a constant $H >0$.   We then introduce the specific enthalpy
\begin{equation}
 h(\rho) = \int_1^\rho s^{-1} \p_s P(s, \theta^0) ds
\end{equation}
in order to integrate the remaining momentum equation:
\begin{equation}
 h(\rho^0(x_n)) = C_0 - \m{g}^0 x_n
\end{equation}
for a constant $C_0 \in \R$.  This yields the density profile
\begin{equation}
 \rho^0(x_n) = h^{-1}(C_0 - \m{g}^0 x_n),
\end{equation}
and its value at the surface determined by $P(\rho^0(H), \theta^0) = 0$, which yields the identity $C_0 = h(\rho^0(H)) + \m{g}^0 H$.

\section{The Boussinesq approximation}\label{sec_low_mach}
 
The Boussinesq equations are approximations of the full compressible Navier-Stokes system that are frequently used in the modeling of planetary fluids (see, for instance, \cite{vallis_2017}).  This approximation filters out acoustic effects by way of a low Mach number limit.  Since acoustic effects are also present in the compressible anisotropic primitive system \eqref{NS_comp_limit_REGIME_III}, it is worth carrying out the corresponding approximation.  We do this now, emphasizing that the price paid for the Boussinesq approximation is the loss of a free boundary problem.  Indeed, we will see that it requires the free surface to be constant and results in equations formulated in a static vertical box $\mathcal{T}^0_{m_0}[H]$ for some $H >0$.

To formally achieve the Boussinesq approximation we introduce the Mach number $0 < \delta \ll 1$ and assume that we have a solution tuple $(\rho^\delta, \theta^\delta,u^\delta,\eta^\delta)$ to \eqref{NS_comp_limit_REGIME_III} (replacing the superscript $0$ with $\delta$ to indicate dependence on $\delta$) with a pressure law that is $\delta$-dependent.  More precisely, we assume that the free energy law $\Psi^\delta$ splits into ``stiff'' and ``soft'' components via
\begin{equation}
 \Psi^\delta(\rho, \theta) = \frac{1}{\delta^2} \Psi_{\m{stiff}}(\rho, \theta) + \Psi_{\m{soft}}(\rho, \theta),
\end{equation}
which then provides a similar splitting for the pressure law and specific heat:
\begin{equation}\label{Stiff_EOS}
 P^\delta(\rho, \theta) = \frac{1}{\delta^2} P_{\m{stiff}}(\rho, \theta) + P_{\m{soft}}(\rho, \theta) \text{ and } c_v^\delta(\rho,\theta) = \frac{1}{\delta^2} c_{v,\m{stiff}}(\rho,\theta) +  c_{v,\m{soft}}(\rho,\theta).
\end{equation}
In turn, the squared sound speed $\p_\rho P^\delta(\rho,\theta)$, the specific heat $c_v^\delta(\rho,\theta) = -\theta \p_\theta^2 \Psi^\delta(\rho,\theta)$,  and the thermal derivative $\p_\theta P^\delta(\rho,\theta)$  all scale like $\delta^{-2}$.  In order for thermal diffusion to persist, we must also assume the scaling $\kappa_{z}^\delta = \delta^{-2} \hat{\kappa}_{z}$ for $z \in \{\tau,n\}$.  The gravitational term must also scale with $\delta$, and we write this with $\m{g}^\delta = \delta^{-1} \hat{\m{g}}$.   For the sake of brevity in what follows, given $u = u_\tau + u_n n$ we will write 
\begin{equation}
 V_{\tau\tau}(u) = 2\beta_{\tau,0} \diverge_\tau u_\tau + 2\gamma_{\tau,0} \p_n u_n \quad \text{and} \quad V_{nn}(u) = 2\beta_{n,0} \diverge_\tau u_\tau + 2\gamma_{n,0} \p_n u_n.
\end{equation}

We then assume a formal expansion in $\delta$: 
\begin{multline}\label{bouss_1}
 \rho^\delta = \rho_0 + \delta \rho_1 + \delta^2 \rho_2, \; \theta^\delta = \theta_0 + \delta \theta_1 + \delta^2 \theta_2, \; \eta^\delta = \eta_0 + \delta \eta_1, \; u^\delta = u_0 + \delta u_{ 1}, \\  P_{\m{ext}}^\delta = \delta^{-2} P_{\m{stiff}}(\rho_0,\theta_0) +  P_{\m{ext}}^{(0)}, \; T_{\m{ext}}^\delta = T_{\m{ext}}, \; H_{\m{ext},\pm}^\delta = \delta^{-1} H_{\m{ext},\pm},
\end{multline}
where $\rho_0 , \theta_0 >0$ are constants.  Plugging into \eqref{Stiff_EOS} and Taylor expanding yields 
\begin{equation}
 P^\delta(\rho^\delta, \theta^\delta) = \delta^{-2} P_{\m{stiff}}(\rho_0, \theta_0) + \delta^{-1} \big( c_0^2 \rho_1 + \gamma_0 \theta_1 \big) + P_0 + O(\delta),
\end{equation}
where $c_0^2 = \p_\rho P_{\m{stiff}}(\rho_0, \theta_0) >0$,  $\gamma_0 = \p_\theta P_{\m{stiff}}(\rho_0, \theta_0)$, and the $O(1)$ contribution is 
\begin{equation}
 P_0 = P_{\m{soft}}(\rho_0, \theta_0) + c_0^2 \rho_2 + \gamma_0 \theta_2 + \hal D^2 P_{\m{stiff}}(\rho_0,\theta_0)  (\rho_1,\theta_1) \cdot (\rho_1,\theta_1).
\end{equation}

We then proceed by plugging the expansion \eqref{bouss_1} into \eqref{NS_comp_limit_REGIME_III} and collecting by powers of $\delta$.  No terms survive at $O(\delta^{-2})$ since $P_{\m{stiff}}(\rho_0,\theta_0)$ is constant and matches the $O(\delta^{-2})$ term from $P_{\m{ext}}^\delta$.   At $O(\delta^{-1})$, the normal momentum equation requires $\p_n(c_0^2 \rho_1 + \gamma_0 \theta_1) + \rho_0 \hat{\m{g}} = 0$; integrating this in the domain defined by the leading-order surface $\eta_0$ and using the dynamic boundary condition then shows that  $c_0^2 \rho_1 + \gamma_0 \theta_1 = \rho_0 \hat{\m{g}} (\eta_0 - x_n)$.  The $O(\delta^{-1})$ tangential momentum equation requires the horizontal gradient of the left side of this equation to vanish, which then implies that $\nab_\tau \eta_0 = 0$.  At $O(1)$ the density equation requires incompressibility, $\diverge_\tau u_{0,\tau} + \p_n u_{0,n} = 0$, which yields  the integrated form of the kinematic condition,  $\p_t \eta_0 = -\diverge_\tau \int_{0}^{\eta_0} u_{0,\tau}$.  If we insist $u_0$ has a finite dissipation \eqref{cmp_regime_III_diss}, then the previous equality implies that $\p_t \eta_0 =0$, and we conclude that $\eta_0 = H >0$ is a fixed constant.  The free boundary problem then collapses into the rigid slab  $\mathcal{T}^0_{m_0}[H]$, and we may then solve for $\rho_1$:
\begin{equation}\label{rho_1_boussinesq}
 \rho_1 = \frac{1}{c_0^2}\Big( \rho_0 \hat{\m{g}}(H - x_n) - \gamma_0 \theta_1 \Big).
\end{equation}

At $O(1)$, the normal momentum balance reads $\p_n P_0 + \rho_1 \hat{\m{g}} = \p_n V_{nn}(u_0)$, but if we plug in \eqref{rho_1_boussinesq} and set 
\begin{equation}
 p = P_0 - \frac{\rho_0 \hat{\m{g}}^2}{2 c_0^2}(H - x_n)^2 - V_{nn}(u_0),
\end{equation}
then we may rewrite as $\p_n p = c_0^{-2} \hat{\m{g}} \gamma_0 \theta_1$.   We then plug in the identities $\nab_\tau P_0 = \nab_\tau p + \nab_\tau V_{nn}(u_0)$ and $\p_n u_{0,n} = - \diverge_\tau u_{0,\tau}$ into the $O(1)$ tangential momentum equation and regroup the viscous terms to get $\nab_\tau ( V_{\tau\tau}(u_0) - V_{nn}(u_0) ) = \nab_\tau ( \nu_0 \diverge_\tau u_{0,\tau} )$ with $\nu_0 = 2(\beta_{\tau,0} - \gamma_{\tau,0} - \beta_{n,0} + \gamma_{n,0})$.  Crucially, note that \eqref{reparam_tensor_comp_0} and Cauchy's inequality imply that 
\begin{equation}
 \beta_{\tau,0} + \gamma_{n,0} \ge 2 \sqrt{\beta_{\tau,0} \gamma_{n,0}} \ge \gamma_{\tau,0} + \beta_{n,0}
\end{equation}
and hence $\nu_0 \ge 0$.  At $O(1)$ the dynamic boundary condition allows us to solve for $\eta_1 = \frac{1}{\rho_0 \hat{\m{g}}} ( p- P_{\mathrm{ext}}^{(0)})$.

The $O(\delta^{-2})$ terms vanish in the heat evolution equation from  \eqref{NS_comp_limit_REGIME_III}, and the $O(\delta^{-1})$ part reads 
\begin{equation}\label{theta_1_boussinesq}
\rho_0 c_{v,\m{stiff}} (\p_t \theta_1 + u_0 \cdot \nab \theta_1) - \hat{\kappa}_{\tau} \Delta_\tau \theta_1 - \hat{\kappa}_{n} \p_n^2 \theta_1 = - \theta_0 \gamma_0 (\diverge_\tau u_{1,\tau} + \p_n u_{1,n}) 
\end{equation}
for $c_{v,\m{stiff}} = -\theta_0 \p_{\theta\theta}^2 \Psi_{\m{stiff}}(\rho_0, \theta_0)$.   The $O(\delta)$ part of the continuity equation reads
\begin{equation}
 \p_t \rho_1 + \diverge_\tau(\rho_0 u_{1,\tau} + \rho_1 u_{0,\tau}) + \p_n(\rho_0 u_{1,n} + \rho_1 u_{0,n}) = 0.
\end{equation}
Combining this with the identity  $\diverge_\tau u_{0,\tau} + \p_n u_{0,n} = 0$ and \eqref{rho_1_boussinesq} then implies that 
\begin{multline}
 -\theta_0 \gamma_0 (\diverge_\tau u_{1,\tau} + \p_n u_{1,n}) = \frac{\theta_0 \gamma_0}{\rho_0} ( \p_t \rho_1 + u_{0,\tau} \cdot \nab_\tau \rho_1 + u_{0,n} \p_n \rho_1 ) \\
=- \theta_0 \gamma_0 \frac{\hat{\m{g}}}{c_0^2} u_{0,n} - \frac{\theta_0 \gamma_0^2}{\rho_0 c_0^2} (\p_t \theta_1 + u_{0,\tau} \cdot \nab_\tau \theta_1 + u_{0,n} \p_n \theta_1),
\end{multline}
which may then be substituted into the right side of \eqref{theta_1_boussinesq}.

We now summarize the equations derived in this manner, relabeling $u = u_0$ and $\theta = \theta_1$, and setting  $c_p = c_{v,\m{stiff}} + \frac{\theta_0 \gamma_0^2}{\rho_0^2 c_0^2}$.  The Boussinesq approximation resulting from \eqref{NS_comp_limit_REGIME_III} is then
\begin{equation}\label{Boussinesq_limit}
 \begin{cases}
 \diverge_\tau u_\tau + \p_n u_n = 0 & \text{in } \mathcal{T}^0_{m_0}[H], \\[0.5em]
 \rho_0 c_p ( \p_t \theta + u_\tau \cdot \nab_\tau \theta + u_n \p_n \theta ) - \hat{\kappa}_{\tau} \Delta_\tau \theta - \hat{\kappa}_{n} \p_n^2 \theta = - \theta_0 \gamma_0 \frac{\hat{\m{g}}}{c_0^2} u_n & \text{in } \mathcal{T}^0_{m_0}[H], \\[0.5em]
 \rho_0 \big( \p_t u_\tau + (D_\tau u_\tau) u_\tau + u_n \p_n u_\tau + f_0 (u_\tau)^\perp \big) + \nab_\tau p \\
 \hspace{2em} - \mu_0 \diverge_\tau(\mathring{\sg}_\tau u_\tau) - \alpha_0 \p_n^2 u_\tau - \nu_0 \nab_\tau(\diverge_\tau u_\tau) = 0 & \text{in } \mathcal{T}^0_{m_0}[H], \\[0.5em]
 \p_n p = \frac{\hat{\m{g}} \gamma_0}{c_0^2} \theta & \text{in } \mathcal{T}^0_{m_0}[H], \\[0.5em]
 u_n = 0, \quad \alpha_0 \p_n u_\tau = \Pi(T_{\m{ext}} n), \quad \hat{\kappa}_{n} \p_n \theta = H_{\m{ext},+} & \text{on } \p^+ \mathcal{T}^0_{m_0}[H], \\[0.5em]
 u_n = 0, \quad \alpha_0 \p_n u_\tau = \lambda_0 u_\tau, \quad -\hat{\kappa}_{n} \p_n \theta = H_{\m{ext},-} & \text{on } \p^- \mathcal{T}^0_{m_0}[H].
 \end{cases}
\end{equation}
In Section 2, we established that an intrinsically incompressible fluid has three viscosity parameters ($\mu, \alpha, \beta$), whereas a compressible fluid requires six ($\mu, \alpha, \beta_\tau, \beta_n, \gamma_\tau, \gamma_n$).  It is worth noting that the Boussinesq limit collapses these six back to three ($\mu_0,\alpha_0,\nu_0$) with the $\nu_0$ viscosity term assuming the role of the incompressible $\beta_0$ viscosity.

Using the standard Reynolds transport theorem in $\mathcal{T}^0_{m_0}[H]$, we find that the Boussinesq system \eqref{Boussinesq_limit} obeys the energy-dissipation-power-heating balance
\begin{equation}\label{ED_boussinesq}
 \frac{d}{dt} \mathcal{E}_{\m{Bous}} + \mathcal{D}_{\m{Bous}} = \mathcal{P}_{\m{Bous}} + \mathcal{H}_{\m{Bous}},
\end{equation}
where the energy is
\begin{equation}
 \mathcal{E}_{\m{Bous}} = \int_{\mathcal{T}^0_{m_0}[H]} \rho_0 \left( \frac{1}{2}\abs{u_\tau}^2 + \frac{c_p}{2\theta_0} \theta^2 \right),
\end{equation}
the dissipation is
\begin{multline}
 \mathcal{D}_{\m{Bous}} =  \int_{\p^- \mathcal{T}^0_{m_0}[H]} \lambda_0 \abs{u_\tau}^2 + \int_{\mathcal{T}^0_{m_0}[H]} \frac{1}{\theta_0} \left( \hat{\kappa}_\tau \abs{\nab_\tau \theta}^2 + \hat{\kappa}_n (\p_n \theta)^2 \right) \\
 + \int_{\mathcal{T}^0_{m_0}[H]} \left( \frac{\mu_0}{2} \abs{\mathring{\sg}_\tau u_\tau}^2 + \alpha_0 \abs{\p_n u_\tau}^2 + \nu_0 (\diverge_\tau u_\tau)^2 \right),
\end{multline}
and the mechanical power and heating terms are
\begin{equation}
 \mathcal{P}_{\m{Bous}} = \int_{\p^+ \mathcal{T}^0_{m_0}[H]} u_\tau \cdot \Pi(T_{\m{ext}} n) \quad \text{and} \quad
 \mathcal{H}_{\m{Bous}} = \int_{\p^+ \mathcal{T}^0_{m_0}[H]} \frac{\theta}{\theta_0} H_{\m{ext},+}  + \int_{\p^- \mathcal{T}^0_{m_0}[H]} \frac{\theta}{\theta_0} H_{\m{ext},-}.
\end{equation}

\section*{Acknowledgments}
 
The author would like to thank Emmanuel Dormy, Matthias Hieber, Christophe Lacave, and Geoff Vallis for the stimulating and informative discussions at the Institut Henri Poincar\'e, where this work was initiated during the thematic trimester program \emph{Mathematical Developments in Geophysical Fluid Dynamics}.  Many thanks also to the IHP and its staff for the hospitality.  The author acknowledges the use of AI tools in the writing of this paper: they were used for generating the tikz code for the figures, checking the calculations, and proofreading the prose.


\end{document}